\documentclass[10pt,oneside,a4paper,reqno]{amsart}

\usepackage[utf8]{inputenc}
\usepackage[T1]{fontenc}
\usepackage[english]{babel}

\usepackage{lmodern}
\usepackage{newtxtext}

\usepackage[
  a4paper,
  left=1.5cm,
  right=2.9cm,
  top=2.8cm,
  bottom=1.6cm,
  headheight=15pt,
  headsep=1.0cm,
  footskip=1.2cm
]{geometry}

\usepackage{amsmath,amssymb,amsthm}
\usepackage{bm}

\usepackage[dvipsnames,svgnames]{xcolor}
\definecolor{academicblue}{HTML}{1A365D}
\definecolor{winfull}{HTML}{7B2D3A}
\definecolor{wintrade}{HTML}{C99AA2}
\definecolor{hlred}{HTML}{9B2C2C}
\definecolor{rowgray}{gray}{0.95}

\usepackage{tikz}
\usetikzlibrary{arrows.meta,calc}

\usepackage{enumerate}
\usepackage{needspace}
\usepackage{flafter}
\usepackage{etoolbox}
\usepackage{lineno}

\usepackage{hyperref}
\hypersetup{
  colorlinks=true,
  citecolor=hlred,
  linkcolor=hlred,
  urlcolor=hlred,
  breaklinks=true,
  pdftitle={Axial symmetry of Dirichlet-minimizing Q-tensors in a ball},
  pdfauthor={Giovanni Di Fratta, Valeriy Slastikov, Arghir Zarnescu},
  pdfsubject={Variational calibration and circle averages for unit-length harmonic tensors},
  pdfkeywords={harmonic maps, axial symmetry, Dirichlet energy, Q-tensors, computer-assisted proof}
}

\makeatletter
\patchcmd{\@tocline}{\hfil\hbox to\@pnumwidth}{%
  \nobreak\hskip .45em\leaders\hbox{\normalfont\kern .20em.\kern .20em}\hfill
  \nobreak\hskip .35em\hbox to\@pnumwidth}{}{%
  \PackageError{contents}{AMS contents format unavailable}{}}
\def\l@section{\@tocline{1}{1.2pt}{0pt}{0pt}{\bfseries}}
\def\l@subsection{\@tocline{2}{0pt}{1.65em}{0pt}{}}
\makeatother

\theoremstyle{plain}
\newtheorem{theorem}{Theorem}
\newtheorem{mainresult}{Theorem}

\newtheorem{maincorollary}{Corollary}[mainresult]
\newtheorem{proposition}{Proposition}
\newtheorem{lemma}[theorem]{Lemma}
\newtheorem{corollary}[theorem]{Corollary}

\theoremstyle{definition}
\newtheorem{definition}{Definition}
\newtheorem{example}{Example}

\theoremstyle{remark}
\newtheorem{remark}{Remark}

\theoremstyle{plain}

\newcommand{\R}{\mathbb R}
\newcommand{\C}{\mathbb C}
\newcommand{\T}{\mathbb T}
\newcommand{\Szero}{\mathcal S_0}
\newcommand{\form}{\mathcal D}

\newcommand{\proj}{\operatorname{proj}}
\newcommand{\tr}{\operatorname{tr}}
\newcommand{\re}{\operatorname{Re}}

\newcommand{\dd}{\,\mathrm d}
\newcommand{\dm}{\,\rho\,\mathrm d\rho\,\mathrm dz}
\newcommand{\dD}{\nabla_D}
\newcommand{\ax}{\mathrm{ax}}
\newcommand{\rel}{\mathrm{rel}}

\title[Axial symmetry of minimizing \(Q\)-tensors]{Axial symmetry of Dirichlet-minimizing\\ \(Q\)-tensors in a ball}

\author{Giovanni Di Fratta}
\address{Giovanni Di Fratta: Dipartimento di Matematica e Applicazioni ``R. Caccioppoli'', Universit\`a degli Studi di Napoli ``Federico II'', Via Cintia, 80126 Napoli, Italy.}
\email{giovanni.difratta@unina.it}

\author{Valeriy V. Slastikov}
\address{Valeriy V. Slastikov: School of Mathematics, University of Bristol, Bristol BS8 1TW, United Kingdom.}
\email{valeriy.slastikov@bristol.ac.uk}

\author{Arghir D. Zarnescu}
\address{Arghir D. Zarnescu: BCAM, Basque Center for Applied Mathematics, Mazarredo 14, E48009 Bilbao, Bizkaia, Spain; IKERBASQUE, Basque Foundation for Science, Maria Diaz de Haro 3, 48013 Bilbao, Bizkaia, Spain; Simion Stoilow Institute of Mathematics of the Romanian Academy, P.O. Box 1-764, 014700 Bucharest, Romania.}
\email{azarnescu@bcamath.org}
\keywords{Minimizing harmonic maps, axial symmetry, Dirichlet energy, $Q$-tensors, computer-assisted proof}
\subjclass[2020]{Primary 58E20, 49K20; Secondary 35J50, 76A15}
\date{}
\begin{document}

\begin{abstract}
We study global minimizers of the Dirichlet energy on a three-dimensional ball among unit-norm symmetric traceless $3\times 3$ tensors subject to radial uniaxial boundary data. Although the variational problem is $SO(3)$-invariant, full rotational equivariance breaks: we prove that every minimizer is axially symmetric and that all minimizers lie in a single orbit under simultaneous rotations of the domain and the tensor values. Our proof selects a candidate axis through a weighted integral of the field and, in the associated frame, uses an explicit axial comparison map to obtain a coercive quadratic form on differences of minimizers. Combined with the pointwise orthogonality between the difference and the midpoint of two unit tensors, this coercivity forces every minimizer to agree with its rotations about the selected axis. The finitely many polynomial and integral inequalities required for the comparison map are verified in exact rational arithmetic. Alongside this result, we establish an independent, purely analytic criterion in terms of averages on horizontal circles, which shows in particular that invariance of a minimizer under a single rotation of order three already forces full axial symmetry about the same axis.
\end{abstract}
\maketitle

\begin{center}
\begin{minipage}{0.8\textwidth}
\footnotesize
\setlength{\parskip}{0pt}
\tableofcontents
\end{minipage}
\end{center}

\section{Introduction}\label{sec:intro}

Whether minimizers of a symmetric variational problem inherit the symmetry of the data is a classical question in the calculus of variations. For Dirichlet-minimizing harmonic maps from the three-dimensional unit ball into $\mathbb{S}^2$ with radial boundary values $x\mapsto x/|x|$, the boundary map has degree one and therefore admits no continuous extension to the ball. Brezis, Coron, and Lieb proved that the singular radial map $x\mapsto x/|x|$ is the unique Dirichlet minimizer~\cite[Theorem~7.1]{BCL}: full rotational symmetry is preserved, at the price of a point singularity at the origin.

When we pass from unit vectors to the tensor order parameters of nematic liquid crystals, the picture changes substantially. Assigning to each radial direction its uniaxial alignment tensor replaces the target $\mathbb{S}^2$ by the four-sphere $\mathbb{S}^4$ of unit symmetric traceless $3\times 3$ matrices, corresponding to the fixed-norm Landau--de Gennes model known as the \emph{Lyuksyutov regime}~\cite{Lyu78}. In this higher-dimensional target, the topological obstruction disappears and the radial boundary datum admits smooth extensions. In fact, every unrestricted Dirichlet minimizer is smooth up to the boundary. Smoothness, however, rules out full rotational symmetry: a continuous $SO(3)$-equivariant tensor field would have to take at the center of the ball a symmetric traceless matrix commuting with every rotation, which can only be the zero matrix, contradicting the unit-norm constraint.

Since full rotational symmetry must break, we ask how much symmetry survives. In our first main result (Theorem~\ref{thm:original}), we prove that in the Lyuksyutov regime~\cite{Lyu78}, every global minimizer of the Dirichlet energy on a ball with radial uniaxial boundary data is axially symmetric, and that restricting to fields invariant under rotations about a prescribed axis---or even under a single rotation through $2\pi/3$---does not increase the minimum energy. Moreover, we show that all global minimizers belong to a single orbit under simultaneous rotations of the ball and the tensor values (Corollary~\ref{cor:orbit}). Thus the $SO(3)$ symmetry of the problem breaks down to the subgroup of rotations about an axis selected by the minimizer, so minimizers form a two-dimensional family rather than isolated points. Combining axial symmetry with the topology of the boundary data also allows us to show that every unrestricted minimizer exhibits toroidal biaxiality level sets surrounding an oblate circle around its symmetry axis (Corollary~\ref{cor:toroidal-levels}).

Proving global axial symmetry without imposing any a priori symmetry on the admissible class is delicate, and our proof of Theorem~\ref{thm:original} relies on computer assistance. We identify the symmetry axis from a weighted integral of the minimizer and compare the field against an explicit axial reference map, reducing the proof to a finite collection of explicit polynomial and integral inequalities (Proposition~\ref{prop:certificate}) verified in exact rational arithmetic. In addition, we prove a second, completely analytic result (Theorem~\ref{thm:circle}) based on averages over horizontal circles. We show that any admissible field whose transverse circle mean vanishes can be replaced by an axial competitor without increasing the energy, and that equality at the axial minimum forces the field itself to be axial. As a consequence, invariance of an unrestricted minimizer under a single threefold rotation implies full axial symmetry about the same axis, independently of Proposition~\ref{prop:certificate}.

\subsection{The Dirichlet problem for unit tensors}\label{subsec:intro-setting}

Throughout the paper, we denote by $\bm{e}_1,\bm{e}_2,\bm{e}_3$ the standard basis of $\R^3$ and by $I$ the $3\times 3$ identity matrix. For $R>0$, we write $B_R=\{x\in\R^3:|x|<R\}$ for the open ball of radius $R$, set $B=B_1$, and denote its boundary by $\mathbb{S}^2=\partial B$. Our fields take values in the five-dimensional Euclidean space of symmetric traceless $3\times 3$ matrices,
\begin{equation}\label{eq:state-space}
  \Szero=\{A\in\R^{3\times3}:A^T=A,\ \tr A=0\},
\end{equation}
endowed with the Frobenius inner product $A:B=\tr(AB)$ and norm $|A|=(A:A)^{1/2}$, and specifically in its unit sphere $\mathbb{S}^4=\{A\in\Szero:|A|=1\}$.

In the Landau--de Gennes continuum theory of nematic liquid crystals~\cite{dGP93,MN14,Ball17}, a tensor $Q(x)\in\Szero$ describes the local orientational alignment of rod-like molecules. If $\mu_x$ is the probability measure on $\mathbb{S}^2$ giving the distribution of molecular directions near $x$, its traceless second moment is $\int_{\mathbb{S}^2}(n\otimes n-I/3)\dd\mu_x(n)$. Since $n$ and $-n$ produce the same matrix $n\otimes n$, this representation respects the head-to-tail symmetry of nematic molecules, whose orientations correspond to unoriented lines rather than vectors. When $\mu_x$ is concentrated on a single line $\R n$, normalizing to unit Frobenius norm gives the tensor
\begin{equation}\label{eq:datum}
  g:\mathbb{S}^2\longrightarrow \mathbb{S}^4,\qquad g(n)=\sqrt{3/2}\,(n\otimes n-I/3),
\end{equation}
which has simple eigenvalue $2/\sqrt6$ along $\R n$ and repeated eigenvalue $-1/\sqrt6$ on $n^\perp$. More generally, a unit tensor $Q\in\mathbb{S}^4$ is called \emph{uniaxial} if two of its eigenvalues coincide. Together, the zero-trace and unit-norm constraints force any uniaxial state to be either $g(n)$ (\emph{prolate}) or $-g(n)$ (\emph{oblate}) for some $n\in\mathbb{S}^2$. When all three eigenvalues are distinct, $Q$ is called \emph{biaxial}.

For any $A\in\mathbb{S}^4$, we have $\tr A=0$ and $\tr(A^2)=|A|^2=1$, so its characteristic polynomial simplifies to $s^3-\tfrac12 s-\tfrac13\tr(A^3)$. The unordered eigenvalues of $A$ are therefore determined by a single scalar invariant, the \emph{signed biaxiality}
\[
  \beta(A)=\sqrt6\,\tr(A^3)\in[-1,1].
\]
It equals $1$ precisely on prolate states, $-1$ precisely on oblate states, and $0$ on \emph{maximally biaxial} states, whose eigenvalues are $(1/\sqrt2,0,-1/\sqrt2)$. Because any two symmetric matrices with the same spectrum share an oriented orthonormal eigenbasis up to rotation, the level sets of $\beta$ are precisely the orbits of $SO(3)$ acting on $\mathbb{S}^4$ by conjugation; see Figure~\ref{fig:intro-geometry}(a).

In the Lyuksyutov regime~\cite{Lyu78}, we freeze the magnitude of orientational order to $|Q|=1$, while allowing both the eigenframes and the eigenvalues to vary across the droplet; in particular, biaxial states may form in the interior without forcing the norm to vanish. We consider the one-constant elastic (Dirichlet) energy and prescribe on $\partial B_R$ the prolate tensor aligned with the outward unit normal, known as \emph{homeotropic anchoring}. The admissible class and energy functional are thus
\begin{subequations}\label{eq:originalclass}
\begin{align}
  \mathcal A_R&=\{Q\in H^1(B_R;\Szero): |Q|=1\ \text{a.e.},\quad
  \operatorname{Tr} Q=g(\,\cdot\,/R)\text{ on }\partial B_R\},\\
  E_R(Q)&=\int_{B_R}|\nabla Q|^2\dd x,\qquad Q\in\mathcal A_R,
\end{align}
\end{subequations}
where $\operatorname{Tr}$ denotes the Sobolev trace. Fixed-norm Landau--de Gennes models often include an additional bulk potential favoring uniaxial states~\cite{DMP1,DMP2}; in~\eqref{eq:originalclass} we omit any bulk term, so all states on $\mathbb{S}^4$ carry the same pointwise cost. (In Section~\ref{sec:gap} we also evaluate the Dirichlet integral $E_R$ on fields of variable norm.) Rescaling the domain maps $\mathcal A_R$ onto $\mathcal A_1$ and scales the energy linearly, $E_R(Q)=R\,E_1(Q(R\,\cdot))$, which allows us to carry out our analysis on the unit ball $B$.

\subsection{Main results}\label{subsec:intro-results}

The boundary datum~\eqref{eq:datum} is equivariant under spatial rotations, in the sense that $g(Gn)=Gg(n)G^T$ for all $G\in SO(3)$ and $n\in\mathbb{S}^2$. Rotating both the spatial variable and the tensor values simultaneously therefore preserves $\mathcal A_R$ and $E_R$; in particular, every rotation of a minimizer is again a minimizer.

\begin{definition}[Axial symmetry]\label{def:axial}
For $R>0$, $Q\in H^1(B_R;\Szero)$ and $G\in SO(3)$, set $(G\cdot Q)(x)=GQ(G^Tx)G^T$ for almost every $x\in B_R$. We say that $Q$ is \emph{axial about $\bm{e}\in\mathbb{S}^2$} if $G\cdot Q=Q$ almost everywhere on $B_R$ for every rotation $G\in SO(3)$ satisfying $G\bm{e}=\bm{e}$.
\end{definition}

On the unit ball $B$, we write $E=E_1$ and denote its infimum on $\mathcal A_1$ by $m$. Fixing $\bm{e}_3$ as a reference axis, we let $m_{C_3}$ be the infimum of $E$ over fields in $\mathcal A_1$ invariant under the simultaneous rotation through $2\pi/3$ about $\bm{e}_3$, and $m_{\ax}$ the infimum over fields in $\mathcal A_1$ that are axial about $\bm{e}_3$. By inclusion we clearly have $m\leqslant m_{C_3}\leqslant m_{\ax}$; equality of all three follows as soon as we know that every unrestricted minimizer possesses an axis of symmetry.

\begin{mainresult}[Axial symmetry on a ball]\label{thm:original}
For every $R>0$ the following assertions hold.
\begin{enumerate}
\renewcommand{\theenumi}{\roman{enumi}}\renewcommand{\labelenumi}{\textup{(\theenumi)}}
\item \label{main:exist}The functional $E_R$ attains its minimum on $\mathcal A_R$.
\item \label{main:sym}For every global minimizer $Q\in\mathcal A_R$ there exists
$\bm{e}=\bm{e}(Q)\in\mathbb{S}^2$ such that, for every $G\in SO(3)$ with
$G\bm{e}=\bm{e}$,
\begin{equation}\label{eq:main-equiv}
  Q(Gx)=GQ(x)G^T\qquad\text{for almost every }x\in B_R.
\end{equation}
\item \label{main:values}For each prescribed axis $\bm{e}\in\mathbb{S}^2$, both the class fixed
by the simultaneous rotation through $2\pi/3$ about $\bm{e}$ and the class axial about $\bm{e}$
attain the unrestricted minimum $R\,m$. In particular, $m=m_{C_3}=m_{\ax}$.
\end{enumerate}
\end{mainresult}

In part~\textup{(\ref{main:sym})}, the symmetry axis may depend on the minimizer $Q$. Part~\textup{(\ref{main:values})} then follows immediately by rotating any global minimizer so that its axis aligns with the prescribed direction $\bm{e}$. The comparison argument we use to establish part~\textup{(\ref{main:sym})} yields uniqueness up to rotation as well: once any two minimizers are rotated into suitable frames with their axes along $\bm{e}_3$, they coincide identically, so all global minimizers form a single $SO(3)$-orbit (Corollary~\ref{cor:orbit}).

Axial symmetry also controls the geometry of the sets of constant biaxiality. Dipasquale, Millot, and Pisante obtained toroidal regular level sets for smooth equivariant minimizers under suitable boundary and degree hypotheses~\cite[Theorem~1.4(1)]{DMP2}. In our setting, Theorem~\ref{thm:original} supplies the equivariance for every unrestricted minimizer.

\begin{maincorollary}[Toroidal biaxiality levels]\label{cor:toroidal-levels}
Let $R>0$ and let $Q\in\mathcal A_R$ be a global minimizer with symmetry axis $\R\bm{e}$. For
its smooth representative define $\beta_Q:\overline{B_R}\to[-1,1]$ by
$\beta_Q(x)=\sqrt6\,\tr(Q(x)^3)$. The oblate locus $\{x\in B_R:\beta_Q(x)=-1\}$ contains a
circle of positive radius about $\R\bm{e}$. For every regular value $b\in(-1,1)$ of $\beta_Q$,
the level $\beta_Q^{-1}(b)$ is a nonempty finite disjoint union of smooth embedded tori of
revolution about the same axis.
\end{maincorollary}

We prove Corollary~\ref{cor:toroidal-levels} in Section~\ref{subsec:tori} by combining two ingredients. If no oblate state were attained, the eigenline of the largest eigenvalue would define a continuous line field on $\overline{B_R}$ extending the outward boundary normal; lifting this line field to a continuous unit vector field would contradict the nonzero degree of $x\mapsto x/R$ on $\partial B_R$. Once an interior oblate point off the axis is known to exist, axial symmetry ensures that every regular intermediate level is the surface of revolution generated by finitely many closed meridional curves.

\begin{remark}[The maximally biaxial locus]\label{rem:maximal-biaxiality}
For the explicit smooth extension $Q_{\mathrm{ex}}$ constructed in Section~\ref{subsec:intro-hedgehog} below, the zero level of $\beta$ is a single embedded torus bounding a solid torus with an oblate circle in its interior. For a minimizer, Corollary~\ref{cor:toroidal-levels} guarantees the existence of an oblate circle and the toroidal structure of all regular levels. A finer analysis of the maximally biaxial locus yields the stronger statement that $\{\beta_Q=0\}$ is a single smooth torus of revolution bounding the solid torus $\overline{\{\beta_Q<0\}}$, with an oblate circle in its interior; we omit the proof of this additional property here.
\end{remark}

Our second main result adopts a purely analytic viewpoint, fixing the axis $\bm{e}_3$ in advance. If a tensor field is axial about $\bm{e}_3$, its average in fixed Cartesian coordinates over any horizontal circle commutes with all rotations about $\bm{e}_3$, and hence lies in the one-dimensional subspace spanned by $E_0=g(\bm{e}_3)$. To measure the component orthogonal to this line, we denote by $R_\theta$ the rotation through $\theta\in\T=\R/(2\pi\mathbb{Z})$ about $\bm{e}_3$, and set
\begin{equation}\label{eq:action}
  (\mathcal T_\theta Q)(x)=R_\theta Q(R_\theta^T x)R_\theta^T.
\end{equation}
In cylindrical coordinates $x=(\rho\cos\phi,\rho\sin\phi,z)$, each pair $(\rho,z)$ labels a horizontal circle. We define the meridional half-disk $D$ and the \emph{transverse Cartesian circle mean} $h_Q$ by
\begin{subequations}\label{eq:intro-mean}
\begin{align}
  D&=\{(\rho,z)\in\R^2:\rho>0,\ \rho^2+z^2<1\}, \qquad \phi\in\T,\\
  h_Q(\rho,z)&=\proj_{E_0^\perp}\int_0^{2\pi}
  Q(\rho\cos\phi,\rho\sin\phi,z)\,\frac{\mathrm{d}\phi}{2\pi}
  \quad ((\rho,z)\in D\text{ a.e.}),
\end{align}
\end{subequations}
where $\proj_{E_0^\perp}$ is the orthogonal projection in $\Szero$ onto $E_0^\perp$. Notice that invariance under the single rotation $\mathcal T_{2\pi/3}$ already forces $h_Q=0$, because the symmetric traceless matrices commuting with $R_{2\pi/3}$ are still precisely the scalar multiples of $E_0$.

\begin{mainresult}[A criterion on horizontal circles]\label{thm:circle}
Suppose $Q\in\mathcal A_1$ and $h_Q=0$ almost everywhere on $D$.
There exists $Q^\sharp\in\mathcal A_1$, axial about $\bm{e}_3$, with $E(Q^\sharp)\leqslant E(Q)$.
If $E(Q)=m_{\ax}$, then $Q$ itself is axial about $\bm{e}_3$. In particular an unrestricted
minimizer satisfying $h_Q=0$, or fixed by $\mathcal T_{2\pi/3}$, is axial about this axis.
\end{mainresult}

Theorem~\ref{thm:circle} combines two conclusions of different nature. First, whenever $h_Q=0$, we can replace \emph{any} admissible field by an axial one without raising the energy; in particular, this directly implies $m_{C_3}=m_{\ax}$ without invoking Proposition~\ref{prop:certificate}. Second, if the original field attains the axial minimum $m_{\ax}$, equality in the comparison forces $Q$ itself to be axial (and for an unrestricted minimizer with $h_Q=0$, the first conclusion already yields $E(Q)=m=m_{\ax}$). In Section~\ref{sec:frame}, we establish the energy bound in Lemma~\ref{thm:fold} and the rigidity statement in Lemma~\ref{thm:rigidity}, completing the \hyperref[proof:circle]{proof of Theorem~\ref*{thm:circle}}.

\subsection{The radial hedgehog and a smooth axial extension}\label{subsec:intro-hedgehog}

To see concretely how symmetry affects the core of a droplet, it is instructive to compare two explicit extensions of the boundary datum $g$. The first is the \emph{radial hedgehog} $Q(x)=g(x/|x|)$, which is in fact the unique $SO(3)$-equivariant competitor in $\mathcal A_1$ even within the Sobolev class. To verify this, let $Q\in\mathcal A_1$ be $SO(3)$-equivariant and average $GQ(rG^Tn)G^T$ over $G\in SO(3)$ with respect to normalized Haar measure. By Fubini's theorem, for almost every $r\in(0,1)$ this average coincides almost everywhere on $\mathbb{S}^2$ with $Q(r\,\cdot\,)$, while Haar invariance gives an everywhere equivariant representative on that sphere. At $r\bm{e}_3$ its value must lie in $\R E_0$, the fixed subspace of rotations about $\bm{e}_3$; rotating to an arbitrary $n\in\mathbb{S}^2$ then yields $Q(rn)=a(r)g(n)$. Here $a(r)$ equals the spherical average of $Q(rn):g(n)$, so $a\in H^1((\delta,1))$ for every $0<\delta<1$. Since $|a(r)|=1$ almost everywhere and $a(1)=1$ in the trace sense, continuity on $(\delta,1]$ forces $a\equiv 1$.

Despite its point singularity at the origin, the radial hedgehog has finite Dirichlet energy. Differentiating $g$ along any unit tangent direction on $\mathbb{S}^2$ yields a tensor of squared norm $3$; summing over two orthogonal tangent directions and accounting for the radial factor gives $|\nabla Q(x)|^2=6/|x|^2$ for $x\ne 0$, and hence $E(Q)=24\pi$. Since the entries of $g$ are spherical harmonics of degree two, we have $-\Delta_{\mathbb{S}^2}g=6g$, so the hedgehog solves the harmonic map equation away from the origin. On the other hand, the smooth axial comparison map $Q_*$ we construct in Appendix~\ref{app:cert} satisfies $E(Q_*)<46\pi/3<24\pi$ by~\eqref{eq:profile-tests}, confirming that energy minimization rules out the fully equivariant hedgehog.

We can also write down a simple smooth axial extension in closed form by prescribing $E_0$ at the origin. Consider the harmonic quadratic polynomial
\begin{equation}\label{eq:harmonic-lift}
  H_g:\R^3\longrightarrow\Szero,\qquad H_g(x)=\sqrt{3/2}\,(x\otimes x-|x|^2 I/3),
\end{equation}
which agrees with $g$ on $\mathbb{S}^2$ and vanishes at the origin. Adding $(1-X)E_0$, where $X=|x|^2$, sets the value at the origin to $E_0$ without changing the boundary trace. Writing $H_g(x)=Xg(x/|x|)$ for $x\ne 0$ and noting that $E_0:g(n)=(3n_3^2-1)/2\geqslant-1/2$, we find that for $0<|x|\leqslant 1$,
\begin{equation}\label{eq:escape-denominator}
  \begin{aligned}
    |(1-X)E_0+H_g(x)|^2
    &=(1-X)^2+2X(1-X)E_0:g(x/|x|)+X^2\\
    &\geqslant1-3X(1-X)\geqslant\tfrac14 .
  \end{aligned}
\end{equation}
At $x=0$ the numerator has unit norm, so normalizing produces a smooth admissible map
\begin{equation}\label{eq:intro-example}
  Q_{\mathrm{ex}}(x)=\frac{(1-|x|^2)E_0+H_g(x)}{|(1-|x|^2)E_0+H_g(x)|},
  \qquad x\in\overline B .
\end{equation}
A rotation fixes $Q_{\mathrm{ex}}$ if and only if it maps $\bm{e}_3$ to $\pm\bm{e}_3$, as follows by evaluating at the origin for necessity and using the equivariance of $H_g$ for sufficiency. At $x=\bm{e}_1/\sqrt3$, its eigenvalues are $(1/\sqrt2,0,-1/\sqrt2)$, so $Q_{\mathrm{ex}}$ already attains a maximally biaxial state.

The toroidal biaxiality structure of $Q_{\mathrm{ex}}$ can be computed explicitly from a $2\times 2$ matrix. Before normalization, the numerator in~\eqref{eq:intro-example} equals $\sqrt{3/2}\,(M-I/3)$, where $M=x\otimes x+(1-X)\bm{e}_3\otimes\bm{e}_3$. The azimuthal vector $(-\sin\phi,\cos\phi,0)$ lies in $\ker M$, while on the meridional plane spanned by the orthonormal pair $(\cos\phi,\sin\phi,0)$ and $\bm{e}_3$, the restriction of $M$ is represented by $\bigl(\begin{smallmatrix}\rho^2&\rho z\\ \rho z&1-\rho^2\end{smallmatrix}\bigr)$. This $2\times 2$ matrix has trace $1$ and determinant $\Lambda(\rho,z)=\rho^2(1-\rho^2-z^2)\in[0,\tfrac14]$, whence $\tr(M^2)=1-2\Lambda$ and $\tr(M^3)=1-3\Lambda$. Substituting these identities into the normalized cubic trace gives
\begin{equation}\label{eq:example-levels}
  \beta(Q_{\mathrm{ex}}(x))=
  \frac{1-\tfrac92\Lambda}{(1-3\Lambda)^{3/2}},
  \qquad 0\leqslant\Lambda\leqslant\tfrac14 .
\end{equation}
As $\Lambda$ increases from $0$ to $1/4$, the right-hand side decreases strictly from $1$ to $-1$ (with derivative $-\tfrac{27}{4}\Lambda(1-3\Lambda)^{-5/2}$) and vanishes at $\Lambda=2/9$. The biaxiality levels of $Q_{\mathrm{ex}}$ therefore match the level sets of $\Lambda$ in the meridional half-disk $D$: we have $\Lambda=0$ ($\beta=1$) on the axis and on $\partial B$, whereas the maximum $\Lambda=1/4$ ($\beta=-1$) is attained uniquely at $(\rho,z)=(1/\sqrt2,0)$, sweeping out an oblate circle upon revolution.

\begin{figure}[htbp]
\centering
\begin{minipage}[b]{0.44\linewidth}
\centering
\begin{tikzpicture}[font=\footnotesize,line cap=round,line join=round,>=Stealth]
 \def\rr{1.15}
 \foreach \a in {-30,90,210}{
   \fill[academicblue!10] (0,0)--(\a:\rr) arc[start angle=\a,end angle=\a+60,radius=\rr]--cycle;}
 \draw[thin,black!75] (0,0) circle[radius=\rr];
 \foreach \a in {0,120,240}{\fill[academicblue] (\a:\rr) circle[radius=2.2pt];}
 \foreach \a in {60,180,300}{
   \begin{scope}[shift={(\a:\rr)}]\fill[winfull] (-.048,-.048) rectangle (.048,.048);\end{scope}}
 \foreach \a in {30,90,150,210,270,330}{\draw[fill=white,thin] (\a:\rr) circle[radius=1.8pt];}
 \node[right,font=\scriptsize] at (0:{\rr+0.06}) {$g(\bm{e}_3)$};
 \node[above right,font=\scriptsize] at (60:{\rr}) {$-g(\bm{e}_2)$};
 \node[above left,font=\scriptsize] at (120:{\rr}) {$g(\bm{e}_1)$};
 \node[left,font=\scriptsize] at (180:{\rr+0.06}) {$-g(\bm{e}_3)$};
 \node[below left,font=\scriptsize] at (240:{\rr}) {$g(\bm{e}_2)$};
 \node[below right,font=\scriptsize] at (300:{\rr}) {$-g(\bm{e}_1)$};
 \node[font=\scriptsize,align=center,black!70] at (0,0) {diagonal\\ unit tensors};
\end{tikzpicture}\\[4pt]
{\footnotesize (a) Diagonal unit tensors}
\end{minipage}\hfill
\begin{minipage}[b]{0.54\linewidth}
\centering
\begin{tikzpicture}[font=\footnotesize,line cap=round,line join=round,>=Stealth,x=1.85cm,y=1.85cm]
 \fill[black!4] (0,-1) arc[start angle=-90,end angle=90,radius=1] -- cycle;
 \draw[thin,black!75] (0,-1) arc[start angle=-90,end angle=90,radius=1];
 \draw[->,thin,black!70] (0,-1.08)--(0,1.16) node[above,black] {$z$};
 \draw[->,thin,black!70] (0,0)--(1.15,0) node[right,black] {$\rho$};
 \foreach \c/\sty in {0.149282/densely dashed,0.191326/dashed,0.238960/dashed,0.248088/densely dashed}{
   \draw[academicblue!75,thin,\sty,samples=111,smooth,domain=0:360,variable=\u]
     plot ({sqrt((1+sqrt(1-4*\c)*cos(\u))/2)},{sqrt(1-4*\c)*sin(\u)/(2*sqrt((1+sqrt(1-4*\c)*cos(\u))/2))});}
 \draw[winfull,line width=1.1pt,samples=111,smooth,domain=0:360,variable=\u]
   plot ({sqrt((1+cos(\u)/3)/2)},{sin(\u)/(6*sqrt((1+cos(\u)/3)/2))});
 \fill[black] ({1/sqrt(2)},0) circle[radius=1.5pt];
 \node[left,align=right,font=\scriptsize] at (-0.03,0.55) {$\beta=1$\\ on the axis};
 \node[above right,font=\scriptsize] at (45:1.0) {$\beta=1$ on $\partial B$};
 \draw[->,black!60,thin] (1.06,0.45) -- (0.88,0.12);
 \node[right,align=left,font=\scriptsize] at (1.04,0.52) {tori,\\ $-1<\beta<1$};
 \draw[->,black!60,thin] (1.06,-0.45) -- (0.73,-0.02);
 \node[right,align=left,font=\scriptsize] at (1.04,-0.54) {oblate circle,\\ $\beta=-1$};
\end{tikzpicture}\\[4pt]
{\footnotesize (b) Meridional section of $Q_{\mathrm{ex}}$}
\end{minipage}
\caption{(a) The unit tensors that are diagonal in the standard basis form a circle
$A(\theta)=\cos\theta\,g(\bm{e}_3)+\sin\theta\,E_2$, where
$E_2=\operatorname{diag}(1,-1,0)/\sqrt2$, with signed biaxiality
$\beta(A(\theta))=\cos(3\theta)$; every $A\in\mathbb{S}^4$ is conjugate to a point on this
circle. Filled circles denote prolate tensors $g(\bm{e}_i)$ ($\beta=1$), filled squares denote
oblate tensors $-g(\bm{e}_i)$ ($\beta=-1$), open circles denote maximally biaxial tensors
($\beta=0$), and the shaded sectors indicate $\beta>0$. (b) Meridional half-disk $D$ showing the
exact levels $\beta=0.8,\,0.5,\,0,\,-0.5,\,-0.9$ of~\eqref{eq:example-levels} from outside in.
The heavy curve ($\beta=0$, $\Lambda=2/9$) revolves into the maximally biaxial torus of
$Q_{\mathrm{ex}}$, and the dot ($\beta=-1$, $\Lambda=1/4$) revolves into its oblate
circle.}\label{fig:intro-geometry}
\end{figure}
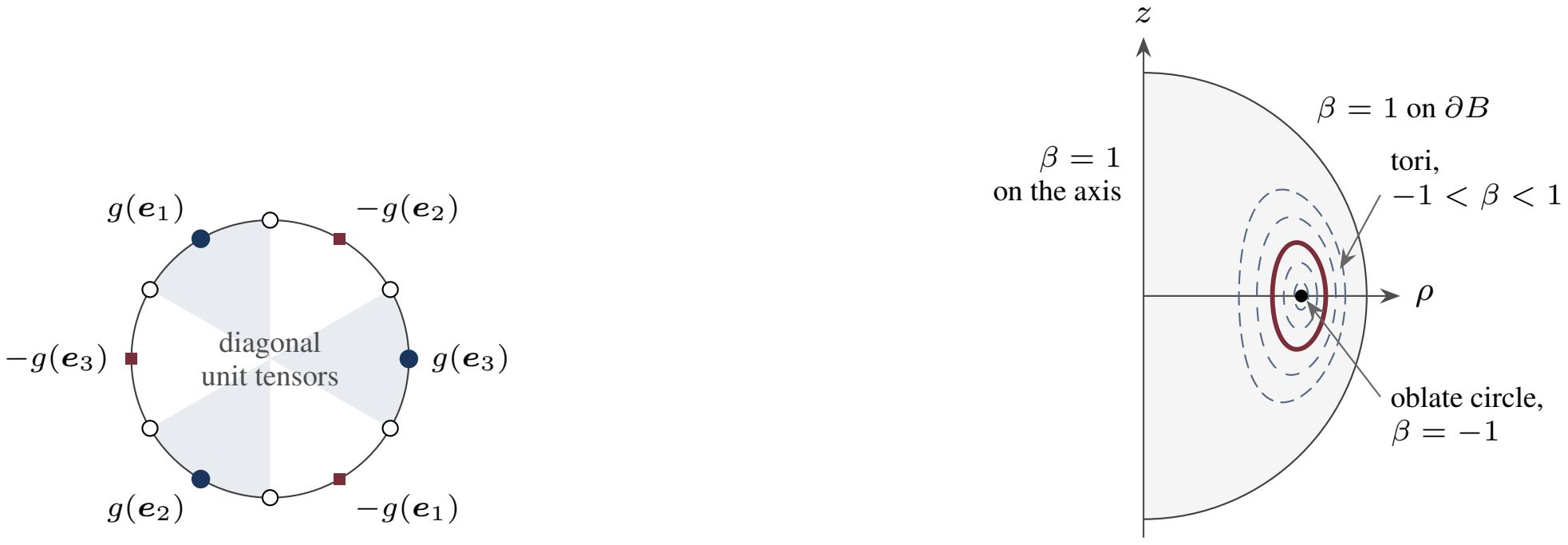

For every $0<c<1/4$, the level set $\{\Lambda=c\}$ consists of the two branches $z=\pm\sqrt{1-\rho^2-c/\rho^2}$, with $\rho^2$ ranging between the two roots of $t(1-t)=c$. Because $\partial_\rho\Lambda=2\rho(1-2\rho^2)\ne 0$ at both endpoints on $z=0$, the two branches join smoothly into a single simple closed curve away from the axis, whose revolution about $\R\bm{e}_3$ is an embedded torus. Figure~\ref{fig:intro-geometry}(b) illustrates several meridional sections, including the maximally biaxial level $c=2/9$.

\subsection{Context and related work}\label{subsec:intro-literature}
In three dimensions, the regularity of minimizing harmonic maps depends critically on the dimension of the target sphere~\cite{SU82,SU84}. For $\mathbb{S}^2$, a boundary map of nonzero degree admits no continuous extension to the ball; the identity boundary datum produces the unique singular minimizer characterized in~\cite[Theorem~7.1]{BCL}, while Almgren and Lieb investigated the number and distribution of singularities for more general traces~\cite{AL88}. Related problems for liquid-crystal director fields include the partial regularity theory of Hardt, Kinderlehrer, and Lin~\cite{HKL86} and the relaxed-energy analysis of Hardt, Lin, and Poon in the axially symmetric class~\cite{HLP92}. For the target $\mathbb{S}^4$, by contrast, the regularity theory of Schoen and Uhlenbeck yields smoothness both in the interior and up to the boundary for smooth boundary data~\cite{SU84,SU83}, and interior real analyticity then follows from Morrey's theorem for analytic elliptic systems~\cite[Theorem~6.7.6]{Morrey}.

Classical uniqueness and stability theorems for harmonic maps, such as those of Hildebrandt, Kaul, and Widman~\cite{HKW77} and J\"ager and Kaul~\cite{JK79}, rely on confining the image to a geodesic ball lying strictly inside a hemisphere. Such results do not apply to our problem: the boundary datum $g(\mathbb{S}^2)$ is not contained in any closed hemisphere of $\mathbb{S}^4$. Indeed, for any putative pole $A\in\mathbb{S}^4$, we have $g(n):A=\sqrt{3/2}\,n^T A n$ by~\eqref{eq:datum}, and since $A$ is nonzero and traceless, this quadratic form changes sign on $\mathbb{S}^2$.

The expectation that point defects can escape through biaxiality in their core motivated the tensor models studied by Schopohl and Sluckin~\cite{SS87}, Penzenstadler and Trebin~\cite{PT89}, and Sonnet, Kilian, and Hess~\cite{SKH95}. For droplets with radial anchoring, Gartland and Mkaddem analyzed the instability of the radial hedgehog~\cite{GM99} and computed axially symmetric equilibria~\cite{MG00}. In models incorporating a bulk potential, the radial hedgehog profile was studied by Majumdar~\cite{Maj12} and Lamy~\cite{Lam13}, while its stability in suitable temperature regimes was established by Ignat, Nguyen, Slastikov, and Zarnescu~\cite[Theorem~1.2]{INSZ15}. In the low-temperature setting, uniaxial minimizers were investigated by Henao and Majumdar~\cite{HM12} and the uniaxial versus biaxial structure of equilibria by Henao, Majumdar, and Pisante~\cite{HMP17}.

Other asymptotic and geometric regimes lead to complementary variational problems. In the small-elasticity limit, Majumdar and Zarnescu connected $Q$-tensor minimizers to Oseen--Frank director fields~\cite{MZ10}, while Ball and Zarnescu examined the orientability issues involved in lifting uniaxial tensor fields to unit vector fields~\cite{BZ11}. Exterior problems around a spherical colloid were studied by Alama, Bronsard, and Lamy~\cite{ABL16}. Closest to our work are the analyses of fixed-norm functionals in the Lyuksyutov regime by Dipasquale, Millot, and Pisante~\cite{DMP1}, including their topological characterization of axially equivariant minimizers~\cite{DMP2}. The question we address here is whether minimizing the pure Dirichlet energy on a ball selects that equivariance automatically, without imposing it a priori.

For scalar elliptic equations, symmetry of solutions is classically deduced from the maximum principle via the moving-plane method of Gidas, Ni, and Nirenberg~\cite{GNN79}, whereas variational symmetry results for radially invariant functionals were obtained by Lopes~\cite{Lop96}. In Ginzburg--Landau theory, Mironescu established radial symmetry of local minimizers in the plane~\cite{Mir96}, Millot and Pisante classified nonconstant entire local minimizers in three dimensions under a linear energy-growth bound~\cite[Theorem~1.4]{MP10}, and Ignat, Nguyen, Slastikov, and Zarnescu proved uniqueness and symmetry for a class of Ginzburg--Landau problems with suitable boundary conditions~\cite{INSZ20}. For the rotational action considered here, Palais's principle of symmetric criticality~\cite{Pal79} ensures that critical points within the axial class remain critical points of the unconstrained functional. In Theorem~\ref{thm:original}, we establish the converse for global minimizers: axial symmetry is forced by unrestricted minimization.

\subsection{Outline of the proofs}\label{subsec:intro-outline}

To compare two minimizers, we first place each of them in a canonical coordinate frame. The weighted moment $M_Q$ introduced in~\eqref{eq:weight} is a symmetric traceless matrix that transforms by conjugation under simultaneous rotations of $Q$. Rotating the frame so that an eigenvector for the largest eigenvalue of $M_Q$ points along $\bm{e}_3$ and diagonalizing the remaining block places $Q$ in an ordered principal frame; for a global minimizer, we show that the largest eigenvalue is simple, so this construction intrinsically identifies an unoriented line. Lemma~\ref{lem:cal-input} then provides two quantitative estimates. First, in an ordered principal frame, every minimizer lies within distance $1/100$ of the same explicit axial comparison map $Q_*$ in the Dirichlet norm. Second, a penalized quadratic form evaluated at $Q_*$ is coercive on all zero-trace fields whose weighted moment has vanishing $(1,3)$ and $(2,3)$ entries---precisely the conditions satisfied by the difference of two minimizers in their principal frames.

Our comparison argument exploits the elementary geometry of chords of the sphere $\mathbb{S}^4$. If $Q$ and $Q'$ are two minimizers, their difference $Z=Q'-Q$ is pointwise orthogonal to their midpoint $S=(Q+Q')/2$:
\begin{equation}\label{eq:intro-midpoint}
  2S:Z=|Q'|^2-|Q|^2=0 .
\end{equation}
Hence $Q_*:Z=(Q_*-S):Z$, which allows us to control the normal penalty term in the coercive form directly from the proximity of $S$ to $Q_*$. For the remaining terms, combining the harmonic map equation with the equality $E(Q')=E(Q)$ yields the exact identity~\eqref{eq:rotenergy} at $Q$. Replacing $|\nabla Q|^2$ by $|\nabla Q_*|^2$ incurs an error that we bound using the uniform gradient estimate of Lemma~\ref{lem:ball-gradient} together with the $L^4$ inequality~\eqref{eq:four-norm}, which we derive from Talenti's sharp four-dimensional Sobolev inequality~\cite{Talenti}. Collecting these estimates shows that the total error is strictly smaller than the coercivity constant unless $Z=0$.

We apply this comparison in two ways. Comparing a minimizer $Q$ in its principal frame with any rotation $\mathcal T_\theta Q$ about $\bm{e}_3$ preserves both the distance bound to the axial map $Q_*$ and the vanishing of the $(1,3)$ and $(2,3)$ moment entries, forcing $\mathcal T_\theta Q=Q$ for every $\theta$. Applying the same estimate to two independently chosen minimizers in their respective principal frames then yields uniqueness up to simultaneous rotations.

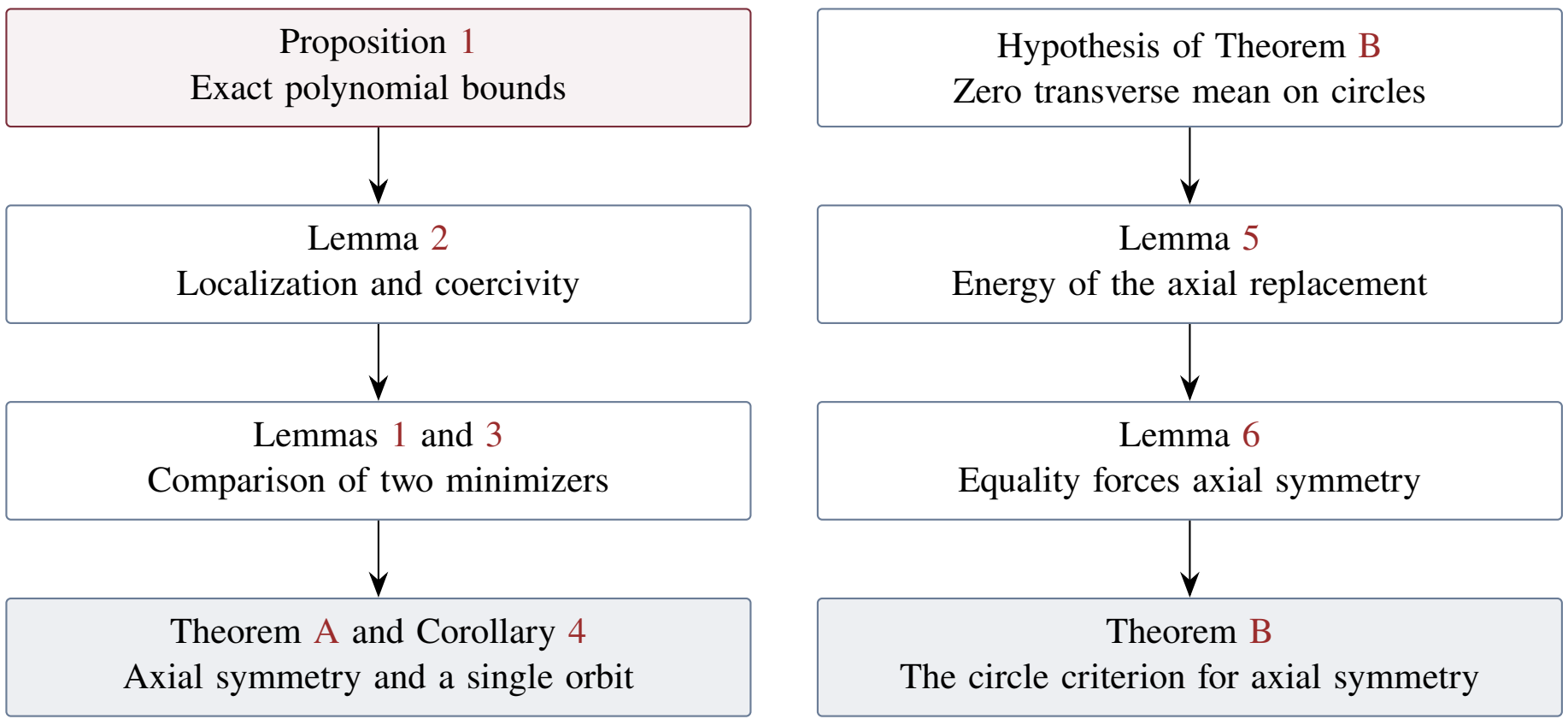
\begin{figure}[htbp]\centering
\begin{tikzpicture}[font=\footnotesize,arr/.style={-{Stealth[length=2mm]},thin},
 box/.style={draw=academicblue!65,rounded corners=1pt,align=center,text width=5.55cm,minimum height=.91cm,inner sep=3pt},
 res/.style={box,fill=academicblue!8}]
 \node[box,draw=winfull,fill=winfull!6] (p) at (0,0) {Proposition~\ref{prop:certificate}\\Exact polynomial bounds};
 \node[box] (a) at (0,-1.52) {Lemma~\ref{lem:cal-input}\\Localization and coercivity};
 \node[box] (g) at (0,-3.04) {Lemmas~\ref{lem:ball-gradient} and~\ref{lem:comparison}\\Comparison of two minimizers};
 \node[res] (ta) at (0,-4.56) {Theorem~\ref{thm:original} and Corollary~\ref{cor:orbit}\\Axial symmetry and a single orbit};
 \node[box] (h) at (6.28,0) {Hypothesis of Theorem~\ref{thm:circle}\\Zero transverse mean on circles};
 \node[box] (f) at (6.28,-1.52) {Lemma~\ref{thm:fold}\\Energy of the axial replacement};
 \node[box] (e) at (6.28,-3.04) {Lemma~\ref{thm:rigidity}\\Equality forces axial symmetry};
 \node[res] (tb) at (6.28,-4.56) {Theorem~\ref{thm:circle}\\The circle criterion for axial symmetry};
 \foreach \s/\t in {p/a,a/g,g/ta,h/f,f/e,e/tb}{\draw[arr] (\s.south)--(\t.north);}
\end{tikzpicture}
\caption{The left column follows the selected axis of an unrestricted minimizer. Its first box
is the sole input requiring symbolic computation. The right column starts with an arbitrary
field satisfying a condition on its circle means.}\label{fig:intro-roadmap}
\end{figure}

To prove Theorem~\ref{thm:circle}, we instead compare fields one horizontal circle at a time, adapting a method developed for vector-valued maps between surfaces of revolution~\cite{DFSZ}. Expressing $Q$ in a frame that rotates with the azimuthal angle turns axial symmetry into independence of the angle. In this moving frame, two transverse Fourier modes carry zero angular energy because they correspond to constant Cartesian tensors; their coefficients are precisely the two complex components of the transverse circle mean $h_Q$. When $h_Q=0$, every remaining angular fluctuation incurs a positive angular cost. In Lemma~\ref{thm:fold}, we collect the total squared amplitude of these fluctuations into a single component of an axial profile while preserving both unit length and the boundary trace, without increasing the energy. In Lemma~\ref{thm:rigidity}, we combine the resulting equality conditions with the weak Harnack inequality~\cite[Theorem~8.18]{GT} and the boundary datum to prove that equality at the axial minimum forces the original field to be axial. Figure~\ref{fig:intro-roadmap} summarizes the logical structure of the two proofs.

To certify pointwise polynomial inequalities on a simplex, we expand in the Bernstein basis, whose basis functions are nonnegative and sum to one~\cite{Far12}. P\'olya's positive-representation theorem~\cite{Pol28} and the quantitative degree bounds of Powers and Reznick~\cite{PR01} provide the general theoretical backdrop for this method; in our case, all degrees and rational coefficients are completely explicit, and in Appendix~\ref{app:cert} we verify every inequality of Proposition~\ref{prop:certificate} in exact integer arithmetic after clearing denominators.

Computer-assisted proofs have a well-established role in analysis and geometry, including Lanford's proof of the Feigenbaum conjectures~\cite{Lan82}, Tucker's proof of the existence of the Lorenz attractor~\cite{Tuc99}, and Hales's proof of the Kepler conjecture~\cite{Hal05}. For elliptic partial differential equations, Plum developed rigorous enclosure methods for solutions~\cite{Plum01}, which Breuer, McKenna, and Plum used to prove multiplicity results~\cite{BMP03}; broader surveys of validated numerics for PDEs and rigorous floating-point verification may be found in Nakao, Plum, and Watanabe~\cite{NPW19}, G\'omez-Serrano~\cite{GS19}, and Rump~\cite{Rump10}.

\subsection{Organization of the paper}\label{subsec:intro-organization}

In Sections~\ref{sec:prelim} and~\ref{sec:input}, we establish the energy-difference identity, the uniform gradient bound, and the quantitative localization and coercivity estimates entering our comparison argument. In Section~\ref{sec:mainproof}, we combine these ingredients to prove Theorem~\ref{thm:original}, Corollary~\ref{cor:orbit}, and Corollary~\ref{cor:toroidal-levels}. Section~\ref{sec:calproof} derives the localization and coercivity estimates from Proposition~\ref{prop:certificate}, whose polynomial and integral bounds are verified in exact rational arithmetic in Appendix~\ref{app:cert}; Appendix~\ref{app:polygon} records the vertex estimates used to localize the weighted moment. In Section~\ref{sec:frame}, we prove Theorem~\ref{thm:circle} independently of Proposition~\ref{prop:certificate}. Finally, in Section~\ref{sec:gap}, we relax the pointwise unit-length constraint and examine which aspects of our circle-comparison method survive under weaker moment assumptions.

\begin{remark}[Computer assistance and open problems]\label{rem:open-problems}
As noted above, our proof of Theorem~\ref{thm:original} is computer-assisted, relying on the finite list of explicit polynomial and integral inequalities collected in Proposition~\ref{prop:certificate}. Although all coefficients and bounds are recorded explicitly in Appendices~\ref{app:cert} and~\ref{app:polygon} and can be checked independently in exact rational arithmetic using any standard computer algebra system, eliminating computer assistance altogether lies beyond our present methods. Two natural and challenging questions therefore remain open:
\begin{enumerate}
\renewcommand{\theenumi}{\roman{enumi}}\renewcommand{\labelenumi}{\textup{(\theenumi)}}
\item \emph{A purely analytic proof.} Establish Theorem~\ref{thm:original} completely without computer assistance, avoiding both the explicit comparison map $Q_*$ and the rational certificates of Proposition~\ref{prop:certificate}.
\item \emph{The full Landau--de Gennes functional.} Extend the axial symmetry of global minimizers from the fixed-norm Lyuksyutov regime~\cite{Lyu78} to the full Landau--de Gennes energy with a bulk potential, where both the biaxiality and the norm $|Q|$ are free to vary.
\end{enumerate}
\end{remark}

\section{Minimizers and the harmonic map equation}\label{sec:prelim}

All the estimates below are on the unit ball $B$. Indeed, if $Q$ is admissible on $B_R$, then
$y\mapsto Q(Ry)$ is admissible on $B$ with the same angular boundary values. Dilation is
invertible, commutes with simultaneous rotations, and scales the energy by
\begin{equation}\label{eq:dilate}
  E_R(Q)=R\,E(Q(R\,\cdot)).
\end{equation}
Thus the radius plays no role in the symmetry question. We write $\|\cdot\|_p$ for the $L^p(B)$
norm, using the Euclidean or Frobenius norm on values.

The equation for a minimizer will give an identity for the difference between two minimizers. To
use the identity in Section~\ref{sec:mainproof}, we need two estimates with explicit constants.
The first bounds the $L^4$ norm of the difference by its Dirichlet norm. The second bounds the
gradient of a minimizer up to the boundary once we know its Dirichlet distance from a smooth
comparison map.

\subsection{Existence and regularity of minimizers}\label{sec:smoothness}
The extension in \eqref{eq:escape-denominator} has finite energy, so the infimum over $\mathcal
A_1$ is finite. Let $(Q_k)$ be a minimizing sequence. Its Dirichlet energies are bounded and
$\|Q_k\|_2^2=|B|$ because $|Q_k|=1$ almost everywhere. After passage to a subsequence, $Q_k$
converges weakly in $H^1(B;\Szero)$, strongly in $L^2(B;\Szero)$ and almost everywhere to a map
$Q$. The almost-everywhere limit still has unit length. The trace of the weak $H^1$ limit is
$g$, since the trace operator is bounded and linear. Thus $Q\in\mathcal A_1$, and weak lower
semicontinuity of the Dirichlet integral gives $E(Q)=\inf_{\mathcal A_1}E$. By
\eqref{eq:dilate}, the infimum is attained on every $B_R$, as asserted in
Theorem~\ref{thm:original}\textup{(\ref{main:exist})}.

The unit-length constraint forces the Laplacian of $Q$ to be normal to the target. More
precisely, every minimizer in $\mathcal A_1$ solves
\begin{equation}\label{eq:QEL}
  -\Delta Q=UQ,\qquad U=|\nabla Q|^2.
\end{equation}
To see how the multiplier arises, fix $\Phi\in C_c^\infty(B;\Szero)$ and normalize the variation
pointwise. For $|t|\,\|\Phi\|_\infty<1$, the map $Q_t=(Q+t\Phi)/|Q+t\Phi|$ has trace $g$, and
its velocity at $t=0$ is
\begin{equation}\label{eq:normalized-variation}
  \left.\frac{\dd}{\dd t}\right|_{t=0} Q_t=\Phi-(Q:\Phi)Q,
\end{equation}
the projection of $\Phi$ onto $Q^\perp=T_Q\mathbb{S}^4$. Differentiating $|Q|^2=1$ gives
$Q:\partial_iQ=0$ almost everywhere. In the first variation the normal part of $\Phi$ therefore
contributes
\begin{equation}\label{eq:unit-differentiation}
  \partial_i Q:\partial_i\big((Q:\Phi)Q\big)
  =(Q:\Phi)|\partial_i Q|^2+\partial_i(Q:\Phi)(Q:\partial_i Q)
  =(Q:\Phi)|\partial_i Q|^2.
\end{equation}
Since $Q$ minimizes the energy, its first variation along $Q_t$ vanishes. Summing
\eqref{eq:unit-differentiation} over $i$ gives
\begin{equation}\label{eq:weak-el}
  \int_B\nabla Q:\nabla\Phi\dd x=\int_B |\nabla Q|^2(Q:\Phi)\dd x .
\end{equation}
Here $\nabla A:\nabla B=\sum_{i=1}^3\partial_i A:\partial_i B$. Identity~\eqref{eq:weak-el} is
the distributional form of \eqref{eq:QEL}.

A competitor with the same trace as $Q$ on a ball compactly contained in $B$ can be joined to
$Q$ outside that ball. Hence $Q$ minimizes locally. For the three-dimensional domain and target
$\mathbb{S}^4$, the sphere regularity theorem of Schoen and Uhlenbeck gives interior
smoothness~\cite[Theorem~2.7]{SU84}. Their boundary regularity theorem applies in a collar of
$\partial B$ because the sphere and the datum $g$ are smooth~\cite[Theorem~2.7]{SU83}. Elliptic
bootstrapping in \eqref{eq:QEL} now gives $Q\in C^\infty(\overline B;\mathbb{S}^4)$. The system
has polynomial nonlinearity in $Q$ and its first derivatives, so analytic elliptic regularity
also gives $Q\in C^\omega(B;\mathbb{S}^4)$~\cite[Theorem~6.7.6]{Morrey}.

The value at the center illustrates the distinction between full rotational symmetry and axial
symmetry. If $G\cdot Q=Q$ for every $G\in SO(3)$, continuity and
Definition~\ref{def:axial} imply $GQ(0)G^T=Q(0)$ for every $G$. Then $\bm{n}^TQ(0)\bm{n}$ is
constant on $\mathbb{S}^2$. The only symmetric matrices with this property are scalar matrices,
and the only traceless scalar matrix is zero. This contradicts $|Q(0)|=1$. For rotations about a
line $\R\bm{e}$, the invariant tensors are instead the scalar multiples of $g(\bm{e})$. A unit
tensor fixed by these rotations must be $g(\bm{e})$ or $-g(\bm{e})$, and its simple eigenspace
is precisely that line.

\subsection{The energy difference and a Sobolev estimate}

Let $Q,Q'\in\mathcal A_1$ be minimizers, and write $Z=Q'-Q$. The common trace gives $Z\in
H^1_0(B;\Szero)$. The common pointwise length also fixes the normal component of $Z$ exactly,
since expanding $|Q+Z|^2=|Q|^2$ gives $2Q:Z=-|Z|^2$. In the energy difference, use $Z$ as a test
field in \eqref{eq:weak-el}. This is allowed by density since $Q$ is smooth up to the boundary.
The two maps have equal energy, hence
\begin{equation}\label{eq:rotenergy}
  \begin{aligned}
    0=E(Q')-E(Q)
    &=\int_B\bigl(|\nabla Z|^2+2\nabla Q:\nabla Z\bigr)\dd x\\
    &=\int_B\bigl(|\nabla Z|^2-|\nabla Q|^2|Z|^2\bigr)\dd x .
  \end{aligned}
\end{equation}

The potential in the last integral depends on the unknown minimizer. Replacing it by the
potential of $Q_*$ introduces an error paired with $|Z|^2$ in $L^2(B)$, which explains the need
for the following quartic estimate.

For every $W\in H^1_0(B;\Szero)$,
\begin{equation}\label{eq:four-norm}
  \|W\|_4^4\leqslant\frac{\|W\|_2\|\nabla W\|_2^3}{2\pi^2}
  \leqslant\frac{\|\nabla W\|_2^4}{2\pi^3}
  \leqslant\frac1{36}\|\nabla W\|_2^4 .
\end{equation}
The bound with $1/36$ suffices for comparing minimizers. The smaller constant $1/(2\pi^3)$ will
be used in \eqref{ca:cubic}.

To obtain the constants, extend $|W|$ by zero to $\R^3$ and introduce one more variable. For
$a>0$, set $F(x,y)=|W(x)|v_a(y)$ on $\R^4$, with $v_a(y)=1/\cosh(ay)$. The change of variable
$s=\tanh(ay)$ gives
\begin{equation}\label{eq:sech}
  \int_\R v_a^4\dd y=\frac4{3a},\qquad \int_\R v_a^2\dd y=\frac2a,\qquad
  \int_\R |v_a'|^2\dd y=\frac{2a}3 .
\end{equation}
In dimension four, Talenti's sharp Sobolev inequality with $p=2$ reads~\cite{Talenti}
\begin{equation}\label{eq:talenti-sharp}
  \|F\|_{L^4(\R^4)}^4\leqslant\frac{3}{32\pi^2}\|\nabla F\|_{L^2(\R^4)}^4.
\end{equation}
The product form of $F$, together with $|\nabla|W||\leqslant|\nabla W|$, separates the variables
in both norms and gives
\begin{equation}\label{eq:4d-lift}
  \frac4{3a}\|W\|_4^4
  \leqslant
  \frac3{32\pi^2}\left(\frac2a\|\nabla W\|_2^2+
  \frac{2a}3\|W\|_2^2\right)^2 .
\end{equation}
For $W\ne0$, take $a=\|\nabla W\|_2/\|W\|_2$. Substitution in \eqref{eq:4d-lift} yields the
first bound of \eqref{eq:four-norm}. For the second, apply Poincar\'e's inequality with the
first Dirichlet eigenvalue $\pi^2$ of the unit ball (see Section~\ref{sec:calproof}). The last
bound follows from $\pi>3$, and all three bounds hold for $W=0$.

\subsection{A boundary gradient estimate}

The potential difference in \eqref{eq:rotenergy} factors as $(\nabla Q+\nabla
Q_*):\nabla(Q-Q_*)$. Localization will make the second factor small in $L^2$. We need the first
factor bounded uniformly, even if $|\nabla Q|$ attains its maximum on the boundary. The
following lemma uses only the harmonic map equation, the prescribed trace, and proximity to a
Lipschitz map.

\begin{lemma}[Gradient estimate on the unit ball]\label{lem:ball-gradient}
Let $Q\in C^2(\overline B;\mathbb{S}^4)$ satisfy $-\Delta Q=|\nabla Q|^2Q$ in $B$, with trace
$g$. Suppose $P\in W^{1,\infty}(B;\Szero)$ has the same trace and satisfies
\begin{equation}\label{eq:grad-hyp}
  \|\nabla P\|_\infty\leqslant5,\qquad
  \|\nabla(Q-P)\|_2\leqslant1/100 .
\end{equation}
Then $\|\nabla Q\|_\infty<40$.
\end{lemma}

\begin{proof}[Proof of Lemma~\ref{lem:ball-gradient}]
We center a ball where $|\nabla Q|$ is largest. Such a ball may cross $\partial B$, so we first
extend the zero-trace field $Q-H_g$ across the sphere (Figure~\ref{fig:kelvin}). The energy of
the extension is small at a fixed radius by \eqref{eq:grad-hyp}. A differential inequality
preserves that smallness at smaller radii, where harmonic replacement will bound the gradient at
the center.

\begin{figure}[t]
\centering
\begin{tikzpicture}[>=Stealth,scale=.79]
 \coordinate (O) at (0,0);
 \fill[black!5] (O) circle (2);
 \draw[thick,black!85] (O) circle (2);
 \draw[densely dashed,black!50] (O) circle (2.5);
 \node[black!60] at (-2.45,1.95) {$B_{1+d}$};
 \node at (-0.9,-0.6) {$B$};
 \coordinate (X0) at ({2*cos(40)},{2*sin(40)});
 \draw[semithick,academicblue,fill=blue!8,fill opacity=0.85] (X0) circle (0.3);
 \fill[academicblue] (X0) circle (1.2pt);
 \node[academicblue] (lab) at ($(X0)+(1.25,0.75)$) {$B_s(x_0)$};
 \draw[thin,academicblue] (lab.south west) -- ($(X0)+(0.22,0.2)$);
 \coordinate (P) at ({2.3*cos(-25)},{2.3*sin(-25)});
 \coordinate (Pi) at ({(4/2.3)*cos(-25)},{(4/2.3)*sin(-25)});
 \draw[thin,black!55] (O) -- ($(O)!1.22!(P)$);
 \fill[winfull] (P) circle (1.3pt) node[above right=1pt] {$x$};
 \fill[winfull] (Pi) circle (1.3pt) node[below left=1pt] {$\iota(x)$};
 \draw[->,winfull,semithick] ($(P)+(0.05,0.12)$) to[bend right=50] ($(Pi)+(0.05,0.12)$);
 \fill (O) circle (1pt) node[below left] {$0$};
\end{tikzpicture}
\caption{Spherical inversion across $\partial B$. Reflecting $Q-H_g$ gives an extension on the
whole test ball $B_s(x_0)$ even when $x_0\in\partial B$. The collar width is
exaggerated.}\label{fig:kelvin}
\end{figure}
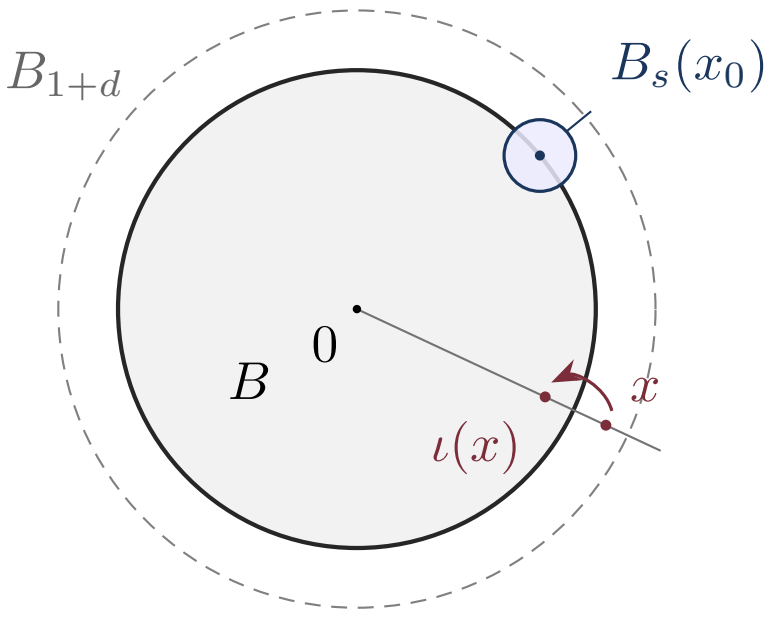

\noindent\emph{1. Reflection across the sphere.}
The harmonic quadratic $H_g$ in \eqref{eq:harmonic-lift} accounts for the nonzero boundary
values. For $x,Y\in\R^3$, its directional derivative is $DH_g(x)Y=\sqrt{3/2}\,(Y\otimes
x+x\otimes Y-\tfrac23(x\cdot Y)I)$. Taking the squared Frobenius norm, then summing over an
orthonormal basis of directions, gives
\begin{equation}\label{eq:lifting-derivative}
  |DH_g(x)Y|^2=3|x|^2|Y|^2+(x\cdot Y)^2,\qquad
  |DH_g(x)|^2=10|x|^2 .
\end{equation}
In particular, $\|DH_g(x)\|_{\mathrm{op}}\leqslant 2$ and $|DH_g(x)|\leqslant\sqrt{10}$ on
$\overline B$.

Both $u=Q-H_g$ and $v=P-H_g$ have zero trace. Keep $u_e=u$ and $v_e=v$ on $\overline B$. For
$r=|x|>1$, let $\iota(x)=x/r^2$ and set
\begin{equation}\label{eq:odd-inversion}
  u_e(x)=-u(\iota(x)),\qquad v_e(x)=-v(\iota(x)).
\end{equation}
The minus sign matches the radial derivatives, since $\partial_r u_e(r\omega)=r^{-2}\partial_r
u(r^{-1}\omega)$. The tangential derivatives vanish on the sphere from both sides because $u=0$
there. Thus $u_e$ is $C^1$ across $\partial B$ and piecewise $C^2$. Its distributional Laplacian
has no surface term. The reflected comparison field $v_e$ is Lipschitz.

Inversion has differential $D\iota=r^{-2}O$, where $O=I-2(x\otimes x)/r^2$ is an orthogonal
reflection, and $\Delta\iota=-2x/r^4$. Using the harmonicity of $H_g$ and \eqref{eq:QEL}, the
chain rule gives, with $y=\iota(x)$ outside $B$,
\begin{equation}\label{eq:reflected-laplace}
  \Delta u=-|\nabla Q|^2Q\quad\text{in } B,\qquad
  \Delta u_e(x)=r^{-4}|\nabla Q(y)|^2 Q(y)-Du(y)\Delta\iota(x)\quad(r>1).
\end{equation}
The radial energy identity below involves the contraction $(Du_eY):\Delta u_e$. Estimating the
two factors separately would produce a cubic power of $Du_e$. The sphere constraint removes one
power. Indeed, $Q:DQY=0$ implies $Q:DuY=-Q:DH_gY$. Inside $B$ the contraction is therefore
bounded by $2|Y|(|Du|+\sqrt{10})^2$ by \eqref{eq:lifting-derivative}. Outside $B$, the conformal
factor and \eqref{eq:lifting-derivative} give
\begin{equation}\label{eq:inverted-scale}
  |Du(y)|=r^2|Du_e(x)|,\qquad
  |\nabla Q(y)|\leqslant r^2|Du_e(x)|+\sqrt{10}/r .
\end{equation}
In the first term of \eqref{eq:reflected-laplace} the same cancellation gives
$|Q(y):Du_e(x)Y|\leqslant 2r^{-2}|Y|$. Multiplying by $r^{-4}|\nabla Q(y)|^2$ and using
\eqref{eq:inverted-scale} bounds its contribution by $2|Y|(|Du_e|+\sqrt{10})^2$. The other term
contributes at most $|Du_e||Y|\,r^2|Du_e|\,2r^{-3}\leqslant2|Y||Du_e|^2$. Consequently, on
either side of the sphere,
\begin{equation}\label{eq:refl-stress}
  |(Du_eY):\Delta u_e|
  \leqslant
  |Y|\big[2(|Du_e|+\sqrt{10})^2+2|Du_e|^2\big]
  \leqslant |Y|(6|Du_e|^2+40),
\end{equation}
using $(a+b)^2\leqslant 2a^2+2b^2$ in the last step.

\medskip
\noindent\emph{2. Scaled energy on small balls.}
Take any $x_0\in\overline B$, and write $d=1/100$ and $c=|B|^{1/2}=\sqrt{4\pi/3}>2$. To compare
radii $0<s\leqslant d$, divide the energy of the extension on $B_s(x_0)$ by $s$,
\begin{equation}\label{eq:morrey-energy}
  e(s)=\frac1s\int_{B_s(x_0)}|Du_e|^2\dd x ,
\end{equation}
so that $e(s)$ is the energy of $y\mapsto u_e(x_0+sy)$ on the unit ball. We first estimate
$e(d)$. In the exterior shell $1<r<1+d$, the change of variable $y=\iota(x)$ contributes $r^6$
to volume and $r^{-4}$ to the squared derivative of a reflected field. Thus the exterior energy
of $u_e-v_e$ is at most $(1+d)^2$ times the interior energy of $u-v=Q-P$. Since $1+(1+d)^2<9/4$,
the hypotheses \eqref{eq:grad-hyp} and the derivative bound \eqref{eq:lifting-derivative} yield
\begin{subequations}\label{eq:reflnear}
\begin{align}
  \|D(u_e-v_e)\|_{L^2(B_{1+d})}
  &\leqslant\sqrt{1+(1+d)^2}/100<3/200,\\
  \|Dv_e\|_{L^\infty(B_{1+d})}
  &\leqslant5+\sqrt{10}<9 .
\end{align}
\end{subequations}
On $B_d(x_0)$ the $L^2$ norm of $Dv_e$ is at most $9cd^{3/2}$. Add the $L^2$ error from
\eqref{eq:reflnear} and divide by $c\sqrt d$ to obtain
\begin{equation}\label{eq:reflinitial}
  \frac{\sqrt{e(d)}}{c}\leqslant
  9d+\frac{3}{200c\sqrt d}<\frac16 .
\end{equation}

To transfer \eqref{eq:reflinitial} to smaller balls, take $Y=x-x_0$. Differentiation on either
side of $\partial B$ gives the stress-energy identity
\begin{equation}\label{eq:stress-div}
  \operatorname{div}\!\left(|Du_e|^2Y-2(Du_e)^TDu_eY\right)
  =|Du_e|^2-2(Du_eY):\Delta u_e .
\end{equation}
Integrating \eqref{eq:stress-div} over $B_s(x_0)$ makes the interface fluxes cancel by
continuity of $Du_e$. On $\partial B_s(x_0)$ one has $Y=s\nu$, where $\nu$ is the outer unit
normal. Using $s^2 e'(s)=s\int_{\partial B_s(x_0)}|Du_e|^2\dd S-\int_{B_s(x_0)}|Du_e|^2\dd x$
for almost every $s$, we find
\begin{equation}\label{eq:refl-pohozaev}
  s^2e'(s)=
  2s\int_{\partial B_s(x_0)}|\partial_\nu u_e|^2\dd S
  -2\int_{B_s(x_0)}(Du_eY):\Delta u_e\dd x .
\end{equation}
The boundary term in \eqref{eq:refl-pohozaev} is nonnegative. Applying \eqref{eq:refl-stress} to
the volume integral gives
\begin{equation}\label{eq:stress-differential}
  s^2 e'(s)\geqslant -2s\int_{B_s(x_0)}\big(6|Du_e|^2+40\big)\dd x
  =-12s^2 e(s)-80c^2 s^4,
\end{equation}
or equivalently $e'(s)+12e(s)\geqslant-80c^2s^2$. Multiply by $e^{12s}$ and integrate from $s$
to $d$. Since $e^{12d}\leqslant(1-12d)^{-1}=25/22<6/5$, the initial bound \eqref{eq:reflinitial}
gives
\begin{equation}\label{eq:reflsmall}
  \frac{e(s)}{c^2}<
  \frac65\left(\frac1{36}+\frac{80d^3}{3}\right)<\frac1{25}
  \qquad (0<s\leqslant d).
\end{equation}

\medskip
\noindent\emph{3. Harmonic replacement.}
Let $K=\max_{\overline B}|\nabla Q|$ and choose $x_0$ where the maximum is attained. If
$K\geqslant40$, the radius $s=1/(3K)$ lies below $d$, so \eqref{eq:reflsmall} holds there. At
the center, $|Du_e(x_0)|\geqslant K-\sqrt{10}>9K/10$. In $B$ we have $|\Delta u|\leqslant K^2$.
Outside $B$, \eqref{eq:reflected-laplace} adds at most $2(K+\sqrt{10})$ to this bound. Hence
\begin{equation}\label{eq:refl-large-laplace}
  \|\Delta u_e\|_{L^\infty(B_s(x_0))}\leqslant
  K^2+2(K+4)\leqslant\frac{11}{10}K^2 .
\end{equation}

Let $h$ be the componentwise harmonic extension of $u_e|_{\partial B_s(x_0)}$. The harmonic part
and the remainder $u_e-h$ admit different estimates. The Dirichlet principle gives
$\int_{B_s(x_0)}|Dh|^2\dd x\leqslant s\,e(s)$. As $|Dh|^2$ is subharmonic, the mean-value
inequality yields $|Dh(x_0)|\leqslant\sqrt{e(s)}/(cs)$.

For the remainder, use its zero trace and $\Delta(u_e-h)=\Delta u_e$. At the center of the ball
the gradient of its Dirichlet Green function in the first variable has magnitude
$(r^{-2}-r/s^3)/(4\pi)$ at distance $r$ from $x_0$. Its integral over the ball is
$\int_0^s(1-r^3/s^3)\dd r=3s/4$. Differentiating the Green representation therefore gives
$|D(u_e-h)(x_0)|\leqslant(3s/4)\|\Delta u_e\|_{L^\infty(B_s(x_0))}$. Adding the two estimates at
$s=1/(3K)$ and inserting \eqref{eq:reflsmall} and \eqref{eq:refl-large-laplace} gives
\begin{equation}\label{eq:refl-large}
  \frac9{10}K<|Du_e(x_0)|
  \leqslant\frac{\sqrt{e(s)}}{cs}+\frac{3s}{4}\|\Delta u_e\|_{L^\infty(B_s(x_0))}
  <
  \left(\frac35+\frac{11}{40}\right)K=\frac78 K ,
\end{equation}
contradicting $7/8<9/10$. Hence $\|\nabla Q\|_\infty<40$.
\end{proof}

\section{The weighted moment and the comparison map}\label{sec:input}

We want to compare any minimizer with a single axial map $Q_*$ whose axis is $\R\bm{e}_3$. The
choice of coordinates matters because the admissible class contains the entire rotation orbit of
each minimizer. To choose a frame from the map, we associate with $Q$ a symmetric matrix $M_Q$
that rotates by conjugation. We can then align a principal direction of $M_Q$ with $\bm{e}_3$
before estimating the distance to $Q_*$. At this stage no symmetry of $Q$ is assumed.

\subsection{The weighted moment}

Use the radial function $w$ to take a weighted average. For $Y\in L^2(B;\Szero)$ define
\begin{equation}\label{eq:weight}
  X=|x|^2,\qquad w(x)=1-X,\qquad
  M_Y=\frac{\int_B wY\dd x}{\int_B w^2\dd x}.
\end{equation}
The denominator makes $M_{wA}=A$ for every constant tensor $A$. The same definition applies
componentwise to real and complex scalar fields, with $M_w=1$. Since the weight and the ball are
invariant under rotations, changing variables in \eqref{eq:weight} gives
\begin{equation}\label{eq:moment-action}
  M_{G\cdot Y}=G M_Y G^T .
\end{equation}
By choosing an oriented eigenbasis of $M_Q$ we may take $M_Q$ diagonal, with a largest
eigenvalue in the $\bm{e}_3$ direction. This choice is possible even for a repeated eigenvalue.
A rotation about $\bm{e}_3$ can change the upper $2\times2$ block, but $\bm{e}_3$ remains an
eigenvector of the rotated moment. By \eqref{eq:moment-action}, the difference $Z=\mathcal
T_\theta Q-Q$ consequently satisfies
\begin{equation}\label{eq:moment-tilt}
  (M_Z)_{13}=(M_Z)_{23}=0 .
\end{equation}
These are exactly the two conditions in the coercivity estimate below. The particular weight $w$
also has an analytic advantage. Its squared normalized overlap with the lowest radial Dirichlet
eigenfunction exceeds $0.98$ by \eqref{ca:overlap}. Removing the $w$ moment raises the Dirichlet
quotient for inversion-even fields to at least $33$ by \eqref{ca:even33}, above the potential
bound $|\nabla Q_*|^2\leqslant23$. Finally, $-\Delta w=6$, and $-\Delta(wp)=14p$ for every
homogeneous harmonic quadratic $p$. These identities give the two weights in the residual
estimate \eqref{eq:dual-tension} via the ground-state identity \eqref{eq:positive-division}.

\subsection{Rotation weights and ordered eigenvalues}

In the chosen frame a rotation about $\bm{e}_3$ distinguishes three kinds of tensor component.
The component along $E_0=g(\bm{e}_3)=\operatorname{diag}(-1,-1,2)/\sqrt6$ is fixed. To describe
the remaining components, complete $E_0$ to a Frobenius-orthonormal basis of $\Szero$ by setting
\begin{subequations}\label{eq:fixed-basis}
\begin{align}
  E_1&=(\bm{e}_1\otimes\bm{e}_3+\bm{e}_3\otimes\bm{e}_1)/\sqrt2,&
  E'_1&=(\bm{e}_2\otimes\bm{e}_3+\bm{e}_3\otimes\bm{e}_2)/\sqrt2,\\
  E_2&=(\bm{e}_1\otimes\bm{e}_1-\bm{e}_2\otimes\bm{e}_2)/\sqrt2,&
  E'_2&=(\bm{e}_1\otimes\bm{e}_2+\bm{e}_2\otimes\bm{e}_1)/\sqrt2 .
\end{align}
\end{subequations}
The pair $E_1,E'_1$ measures the entries coupling $\bm{e}_3$ to its perpendicular plane.
Conjugation by $R_\theta$ rotates this pair through $\theta$, since only the horizontal factor
of either tensor rotates. Both factors in $E_2,E'_2$ are horizontal, and expanding the products
in \eqref{eq:fixed-basis} gives a rotation through $2\theta$. Equivalently, on the
complexification,
\begin{equation}\label{eq:tensor-weights}
  R_\theta E_0R_\theta^T=E_0,\qquad
  R_\theta(E_j\mp iE'_j)R_\theta^T
  =e^{\pm ij\theta}(E_j\mp iE'_j)
  \quad(j=1,2).
\end{equation}
The integers $0$, $\pm1$, and $\pm2$ in these phases are the rotation weights of the tensor
values. In Section~\ref{sec:calproof} they combine with rotation in the spatial variable to
decompose the quadratic form. In Section~\ref{sec:frame} they determine the angular energy on
each horizontal circle.

A diagonal moment has only its $E_0$ and $E_2$ components. Number its eigenvalues so that
$\lambda_3\geqslant\lambda_1\geqslant\lambda_2$, with $\lambda_i$ in the $\bm{e}_i$ direction.
Taking inner products with $E_0$ and $E_2$, and using $\lambda_1+\lambda_2=-\lambda_3$, gives
\begin{equation}\label{eq:ordered-moment}
  M_Q=\mu E_0+\sqrt3\,\nu E_2,\qquad
  \mu=\sqrt{3/2}\,\lambda_3,\quad \nu=(\lambda_1-\lambda_2)/\sqrt6,\quad 0\leqslant \nu\leqslant\mu .
\end{equation}
Thus $|M_Q|^2=\mu^2+3\nu^2$. The horizontal edge $\nu=0$ corresponds to $\lambda_1=\lambda_2$
and the sloping edge $\nu=\mu$ to $\lambda_1=\lambda_3$. Away from the origin these are the two
uniaxial cases. For instance, a positive multiple of $E_0$ lies on the horizontal edge and its
largest eigenvalue is simple. Interior points have three distinct eigenvalues, while the origin
represents the zero tensor. The energy comparison in Section~\ref{subsec:moment-local} will
restrict the moments of minimizers to the triangle in Figure~\ref{fig:momentchamber}. In
particular, \eqref{ca:simple-axis} will exclude a repeated largest eigenvalue, so the line
selected from a minimizer is intrinsic.

\subsection{Estimates for the comparison map}

The map $Q_*$ is given by inverse stereographic projection in \eqref{ca:trial}. It is smooth on
$\overline B$, has trace $g$, is even under $x\mapsto-x$, and is axial about $\bm{e}_3$. Write
$V_*=|\nabla Q_*|^2$ for its energy density. Section~\ref{sec:mainproof} uses two properties of
this particular map. The first places each minimizer near $Q_*$ after a rotation. The second
controls a variation once the two entries in \eqref{eq:moment-tilt} vanish.

\Needspace{6\baselineskip}
\begin{lemma}[Localization and coercivity in a principal frame]\label{lem:cal-input}
Let $Q_*$ be the comparison map in \eqref{ca:trial}, with energy density $V_*=|\nabla Q_*|^2$.
\begin{enumerate}
\renewcommand{\theenumi}{\textup{(\roman{enumi})}}\renewcommand{\labelenumi}{\theenumi}
\item\label{cal:align} Every unrestricted minimizer can be rotated into a map $Q$ for which $M_Q$ is diagonal and
\begin{equation}\label{eq:loc-bridge}
  \|\nabla(Q-Q_*)\|_2<1/100 .
\end{equation}
\item\label{cal:coercive} If $Z\in H^1_0(B;\Szero)$ satisfies $(M_Z)_{13}=(M_Z)_{23}=0$, then
\begin{equation}\label{eq:coer-bridge}
  \frac1{10}\|\nabla Z\|_2^2\leqslant
  \int_B\left(|\nabla Z|^2-V_*|Z|^2+
  60\,|Q_*:Z|^2\right)\dd x .
\end{equation}
\end{enumerate}
\end{lemma}

The normal penalty in \eqref{eq:coer-bridge} is important. For $Z$ equal to the difference of
two sphere-valued maps, $Z$ is perpendicular to their pointwise midpoint. If both maps are close
to $Q_*$, this observation makes the pairing $Q_*:Z$ small. Section~\ref{sec:mainproof} combines
this fact with \eqref{eq:rotenergy} to compare minimizers. We describe here the finite estimates
from which Section~\ref{sec:calproof} proves the lemma.

Set $\alpha=9/10$. Subtracting the left-hand side of \eqref{eq:coer-bridge} from its right-hand
side leaves the fraction $\alpha$ of the Dirichlet energy. For an inversion-even field of zero
moment, the Dirichlet quotient is at least $33$. Since $V_*\leqslant23$, the difference between
the two bounds is
\begin{equation}\label{eq:cal-gap}
  b=33\alpha-23=\frac{67}{10}>0 .
\end{equation}
To control the remaining low modes, the test in \eqref{ca:rank-one} uses
$\ell=(33+\Delta)w=33w-6$, the function that occurs in the scalar rank-one bound
\eqref{ca:rank-one-scalar}. The weight-two test in \eqref{ca:temple} retains the positive
penalty in the normal direction $Q_*$.

Separate a prescribed moment $A$ from a field by subtracting $TA$, where
\begin{equation}\label{eq:moment-lift}
  T(x)=w(x)\left(\frac76-\frac X2\right).
\end{equation}
The function $T$ vanishes on $\partial B$, satisfies $-\Delta T=10w$, and is normalized by
$\int_B wT\dd x=\int_B w^2\dd x$. Thus $M_{TA}=A$. Moreover, $TA$ is Dirichlet-orthogonal to
every zero-trace field of zero moment, by integration by parts. These two properties permit the
estimate \eqref{ca:schur}, in which $\kappa=(4/5)33=132/5$ accounts for the one fifth of the
Dirichlet energy set aside in \eqref{eq:schur-split}.

For the lower bounds at fixed moment, let $P_wY=Y-wM_Y$ denote the componentwise
$L^2$-orthogonal projection off $w$. For a real $p\in L^\infty(B)$ and a scalar or tensor-valued
$F\in H^2(B)$, write $L_pF=-\Delta F-pF$. Each multiplier below satisfies $p\leqslant30$. In the
inversion-even subspace with zero moment the gap is then at least $33-30=3$. In the subspace odd
in one coordinate and even in the other two, the \emph{second} Dirichlet eigenvalue exceeds $48$
by \eqref{ca:radial-eigen}, so the second eigenvalue of $L_p$ in this subspace is at least
$48-30=18$.

The three parts of the proposition record successively the error in the harmonic map equation
for $Q_*$, the tests for the quadratic forms, and the four lower bounds on the energy at a fixed
moment.

\begin{proposition}[Finite inequalities for the comparison map]\label{prop:certificate}
Let $Q_*\in C^\infty(\overline B;\mathbb{S}^4)$ be the axial map of~\eqref{ca:trial}, with trace
$g$. Write $V_*=|\nabla Q_*|^2$ and $\tau=\Delta Q_*+V_*Q_*$ for its energy density and its
residual in the harmonic map equation~\eqref{eq:QEL}. The following inequalities hold.
\begin{enumerate}
\renewcommand{\theenumi}{\textup{(\alph{enumi})}}\renewcommand{\labelenumi}{\theenumi}
\item\label{cert:profile} \emph{Size, moment, and equation error.} The function $V_*$ is even in each coordinate and satisfies $V_*\leqslant 23$ on $\overline B$. On each coordinate half-ball $B\cap\{x_i>0\}$, the positive zero-boundary function $\phi_i$ of~\eqref{ca:halfwitness} satisfies
\begin{equation}\label{eq:half-supersolution}
  -(4/5)\Delta\phi_i\geqslant V_*\phi_i\qquad (x\in B,\ x_i>0,\ i=1,2,3).
\end{equation}
Moreover,
\begin{equation}\label{eq:profile-tests}
  \frac{E(Q_*)}{2\pi}<\frac{23}3,\qquad
  M_{Q_*}=m_*E_0,\qquad 1.025<m_*<1.03,
\end{equation}
and the weighted equation residual obeys
\begin{equation}\label{ca:tension}
  \int_B w\left(\frac{|\tau:E_0|^2}{6}+
  \frac{|\tau|^2-|\tau:E_0|^2}{14}\right)\dd x<\frac1{2500^2}.
\end{equation}
\item\label{cert:forms} \emph{Tests for the quadratic forms.} For $x\in B$, let $C_x H=(33\alpha-V_*(x))H+60(Q_*(x):H)Q_*(x)$ for $H\in\Szero$. This linear operator is positive definite by part~\ref{cert:profile}, and
\begin{align}
  \frac{\alpha}{(36/7)|B|}\int_B \ell^2 E_0:C_x^{-1}E_0\dd x &<1,\label{ca:rank-one}\\
  \frac1{|B|}\int_B\left(V_*T^2+
  \frac{(V_*T-14w)^2}{\kappa-V_*}\right)\dd x&<\frac{24}7.\label{ca:schur}
\end{align}
For $f\in H^2(B;\Szero\otimes\C)\cap H^1_0(B;\Szero\otimes\C)$, write $\mathcal L
f=-\alpha\Delta f-V_*f+60(Q_*:f)Q_*$, extending the real tensor contraction bilinearly. The even
test field $f$ defined by~\eqref{ca:spinbasis}--\eqref{ca:spincoeff} has rotation weight two
($\mathcal T_\theta f=e^{2i\theta}f$) and satisfies
\begin{equation}\label{ca:temple}
  b\int_B\overline f:\mathcal L f\dd x-\int_B|\mathcal L f|^2\dd x>0 .
\end{equation}
\item\label{cert:rows} \emph{Four lower bounds at a fixed moment.} For $j=1,\ldots,4$, take the scalar multiplier $p_j\leqslant 30$ and tensor lifting $F_j(\mu,\nu)$ specified in Appendix~\ref{app:cert}. Each $p_j$ is even in each coordinate, and each $F_j(\mu,\nu)$ is inversion-even with trace $g$ and moment $\mu E_0+\sqrt3\,\nu E_2$. With $f_i(x)=x_iw(x)(5-3X)$, they satisfy
\begin{align}
  18\int_B f_iL_{p_j} f_i\dd x-\int_B|L_{p_j}f_i|^2\dd x&>0
  \quad (i=1,2,3),\label{ca:oddtest}\\
  \frac1{2\pi}\int_B\left[p_j+|\nabla F_j|^2-p_j|F_j|^2
  -\tfrac13|P_w L_{p_j}F_j|^2\right]\dd x&\geqslant q_j(\mu,\nu)
  \quad (0\leqslant \nu\leqslant\mu).\label{ca:trialrow}
\end{align}
Here $q_j(\mu,\nu)$ is the scalar product of row $j$ below with $(1,\mu,\nu,\mu^2+3\nu^2)$:
\begin{equation}\label{ca:rows}
  \begin{array}{c|rrrr}
    j&1&\mu&\nu&\mu^2+3\nu^2\\ \hline
    1&7.2226&0.6715&0.1241&-0.2401\\
    2&7.3915&0.6499&0.2862&-0.3804\\
    3&6.4480&0.7852&1.5215&0.1013\\
    4&7.3746&0.5870&1.4036&-0.5538
  \end{array}
\end{equation}
\end{enumerate}
\end{proposition}

Appendix~\ref{app:cert} verifies the inequalities of Proposition~\ref{prop:certificate} by exact
rational arithmetic. We first use Lemma~\ref{lem:cal-input} to prove symmetry and uniqueness up
to rotation. Section~\ref{sec:calproof} then derives the lemma from the proposition.

\section{Proof of Theorem A}\label{sec:mainproof}\phantomsection\label{proof:assembly}

\subsection{Comparison of two minimizers}
Let $Q$ be a minimizer written in the principal frame furnished by Lemma~\ref{lem:cal-input}. A
rotation about $\bm{e}_3$ sends $Q$ to another minimizer at the same distance from $Q_*$. To
prove axial symmetry we must show that these two maps agree. The argument only uses their
proximity to $Q_*$ and two entries of their moments. It will therefore also compare two
independently chosen minimizers.

\begin{lemma}[Comparison in a principal frame]\label{lem:comparison}
Let $Q,Q'\in\mathcal A_1$ be global minimizers, and let $Q_*$ be the map of
Proposition~\ref{prop:certificate}. Assume that
\begin{equation}\label{eq:pair-hyp}
  \max\{\|\nabla(Q-Q_*)\|_2,\|\nabla(Q'-Q_*)\|_2\}<1/100,
  \qquad (M_{Q'-Q})_{13}=(M_{Q'-Q})_{23}=0 .
\end{equation}
Then $Q'=Q$.
\end{lemma}
\begin{proof}
The difference $Z=Q'-Q$ has zero boundary trace. The moment condition in \eqref{eq:pair-hyp}
lets us apply the coercivity inequality \eqref{eq:coer-bridge} to $Z$. We estimate the two terms
in that inequality separately. Equality of the two energies controls the term with $V_*$. The
geometry of the target sphere controls the normal component $Q_*:Z$.

For the latter estimate, introduce the midpoint $S=(Q+Q')/2$. By the triangle inequality and
\eqref{eq:pair-hyp},
\begin{equation}\label{eq:chord-small}
  \|\nabla(S-Q_*)\|_2
  \leqslant\tfrac12\big(\|\nabla(Q-Q_*)\|_2+\|\nabla(Q'-Q_*)\|_2\big)
  <1/100.
\end{equation}
For the potential term we need a uniform gradient bound on just one endpoint.
Section~\ref{sec:smoothness} gives smoothness and the harmonic map equation~\eqref{eq:QEL} for
$Q$. Proposition~\ref{prop:certificate}\,\ref{cert:profile} gives $\|\nabla
Q_*\|_\infty\leqslant\sqrt{23}<5$. The proximity assumption in \eqref{eq:pair-hyp} now gives
$\|\nabla Q\|_\infty<40$ by Lemma~\ref{lem:ball-gradient}. Factor the difference of the energy
densities as
\begin{equation}\label{eq:gradient-product}
  |\nabla Q|^2-|\nabla Q_*|^2=(\nabla Q+\nabla Q_*):\nabla(Q-Q_*)
\end{equation}
The energy identity \eqref{eq:rotenergy} expresses the quadratic part at $Q_*$ entirely in terms
of this difference. H\"older's inequality, followed by the $L^4$ bound \eqref{eq:four-norm},
gives
\begin{equation}\label{eq:chord-pot}
  \begin{aligned}
    \int_B (|\nabla Z|^2-V_*|Z|^2)\dd x
    &=\int_B (|\nabla Q|^2-|\nabla Q_*|^2)|Z|^2\dd x \\
    &\leqslant 45\|\nabla(Q-Q_*)\|_2\,\|Z\|_4^2
    \leqslant \tfrac3{40}\|\nabla Z\|_2^2 .
  \end{aligned}
\end{equation}
To estimate the normal component, observe that the chord $Z(x)$ joining two unit tensors is
perpendicular to its midpoint, since $2S:Z=|Q'|^2-|Q|^2=0$. Thus $Q_*:Z=(Q_*-S):Z$. Both $Q_*-S$
and $Z$ have zero boundary trace, so \eqref{eq:four-norm} applies to both factors. In view of
\eqref{eq:chord-small},
\begin{equation}\label{eq:chord-pen}
  \|Q_*:Z\|_2
  \leqslant\|Q_*-S\|_4\|Z\|_4
  \leqslant
  \frac1{600}\|\nabla Z\|_2 .
\end{equation}
Suppose $\|\nabla Z\|_2>0$. Substituting \eqref{eq:chord-pot} and \eqref{eq:chord-pen} into
\eqref{eq:coer-bridge} and cancelling $\|\nabla Z\|_2^2$ would give
\begin{equation}\label{eq:strict-absorb}
  \frac1{10}\leqslant
  \frac3{40}+\frac{60}{600^2}<\frac1{12},
\end{equation}
which is impossible. Hence $Z$ is constant, and its zero boundary trace gives $Q'=Q$.
\end{proof}

\subsection{Axial symmetry and uniqueness up to rotation}
\begin{proof}[Proof of Theorem~\ref{thm:original}]
\emph{\hyperref[main:exist]{(i) Existence}.}
Section~\ref{sec:smoothness} gives a minimizer on $B$ by the direct method. The dilation in
\eqref{eq:dilate} transfers a minimizer to every ball $B_R$.

\smallskip\noindent
\emph{\hyperref[main:sym]{(ii) Axial symmetry}.}
Work first on $B$. Rotate a given minimizer into the frame of
Lemma~\ref{lem:cal-input}\,\ref{cal:align} and call the rotated field $Q$. For any
$\theta\in\T$, put $Q'=\mathcal T_\theta Q$. The simultaneous rotation preserves the boundary
datum and the energy. Moreover, $\mathcal T_\theta Q_*=Q_*$, so the rotation isometry
\eqref{eq:action} preserves the distance to the comparison map, giving
\begin{equation}
  \|\nabla(Q'-Q_*)\|_2
  =\|\nabla(Q-Q_*)\|_2
  <1/100 .
\end{equation}
Although the full moment may change under this rotation, $\bm{e}_3$ remains an eigenvector of
both moments. Consequently \eqref{eq:moment-tilt} gives $(M_{Q'-Q})_{13}=(M_{Q'-Q})_{23}=0$.
Lemma~\ref{lem:comparison} yields $\mathcal T_\theta Q=Q$ for every $\theta$. Undoing the change
of frame and using \eqref{eq:dilate} proves \eqref{eq:main-equiv} on $B_R$.

\smallskip\noindent
\emph{\hyperref[main:values]{(iii) A prescribed axis}.}
For a prescribed $\bm{e}\in\mathbb{S}^2$, rotate the axis from part~\ref{main:sym} onto
$\R\bm{e}$. The rotated map lies in both restricted classes and has the unrestricted minimum
energy $R\,m$. Inclusion in $\mathcal A_R$ gives the opposite inequality for their minima. In
particular $m=m_{C_3}=m_{\ax}$ for $R=1$ and $\bm{e}=\bm{e}_3$.
\end{proof}

The same comparison identifies the complete set of minimizers.
\begin{corollary}[Uniqueness up to simultaneous rotations]\label{cor:orbit}
For any $R>0$ and any two global minimizers $Q_1,Q_2\in\mathcal A_R$, there exists $G\in
SO(3)$ such that $Q_2=G\cdot Q_1$.
\end{corollary}
\begin{proof}
By \eqref{eq:dilate} we can take $R=1$. Choose $G_1,G_2\in SO(3)$ by
Lemma~\ref{lem:cal-input}\,\ref{cal:align}, so that $G_i\cdot Q_i$ has diagonal moment and
satisfies \eqref{eq:loc-bridge}. The difference of the two moments is diagonal as well.
Lemma~\ref{lem:comparison} gives $G_1\cdot Q_1=G_2\cdot Q_2$, hence $G=G_2^{-1}G_1$ has the
required property.
\end{proof}

\subsection{Proof of Corollary A.1}\label{subsec:tori}
Two facts determine the geometry of the level sets of $\beta_Q$. The boundary datum forces $Q$
to attain an oblate tensor, while axial symmetry keeps every such tensor away from the axis.
\begin{proof}[Proof of Corollary~\ref{cor:toroidal-levels}]
For a unit traceless symmetric tensor $A$, the characteristic polynomial is
$s^3-s/2-\tr(A^3)/3$. Its three real roots give a nonnegative discriminant
$\tfrac12-3(\tr(A^3))^2$. Thus $|\sqrt6\,\tr(A^3)|\leqslant1$, with equality exactly when two
eigenvalues coincide. In that case the trace and norm determine the spectrum, giving $A=g(n)$ or
$A=-g(n)$ for a unit vector $n$ by \eqref{eq:datum}. The invariant is $+1$ at $g(n)$ and $-1$ at
$-g(n)$. Only in the second case is the largest eigenvalue repeated.

Consider the axial diameter. By the regularity from Section~\ref{sec:smoothness}, equivariance
holds pointwise there. At a point fixed by all rotations about $\bm{e}$, the tensor $Q$ commutes
with those rotations. The only unit tensors with this property are $\pm g(\bm{e})$. The diameter
is connected and its pole values are $g(\bm{e})$, so $Q=g(\bm{e})$ along the diameter. In
particular $\beta_Q=1$ both there and on $\partial B_R$.

If $Q$ avoided every oblate value, the largest eigenvalue would be simple throughout
$\overline{B_R}$. Its eigenline would then give a continuous map
$\overline{B_R}\to\mathbb{RP}^2$. Since the ball is simply connected, the eigenline admits a
continuous unit lift $\bm{n}:\overline{B_R}\to\mathbb{S}^2$. The boundary condition
\eqref{eq:originalclass} imposes $\bm{n}(R\omega)=\pm\omega$ with constant sign on the connected
boundary sphere. Either sign has nonzero degree, whereas a map extending continuously to the
ball has degree zero. Hence $\beta_Q$ takes the value $-1$ at an interior point off the axis.
Rotating that point gives a full circle of oblate values. Along a path to the boundary,
$\beta_Q$ takes every value between $-1$ and $1$.

Fix a regular value $b\in(-1,1)$ and cut the ball by an open half-plane with edge $\R\bm{e}$.
The level $\beta_Q^{-1}(b)$ stays a positive distance from the axis and the boundary, so its
intersection with the half-plane is compact. Axial symmetry makes the angular derivative of
$\beta_Q$ zero. The nonzero derivative at a regular point therefore restricts to a nonzero
derivative in the half-plane. The level in the half-plane is a compact smooth one-dimensional
manifold without boundary, hence a finite disjoint union of embedded circles. Each orbit meets
the half-plane once. Rotating each circle about the axis gives an embedded torus, and together
these tori exhaust $\beta_Q^{-1}(b)$.
\end{proof}

\section{Proof of the localization and coercivity estimates}\label{sec:calproof}
The comparison lemma uses two different consequences of Proposition~\ref{prop:certificate}. We
first establish coercivity by isolating the few angular modes on which the Dirichlet energy
alone may be too small (Section~\ref{subsec:coercive}). To prove localization we use the upper
bound $E(Q)\leqslant E(Q_*)$ twice. It confines the weighted moment to a small triangle in
Section~\ref{subsec:moment-local}. A bound on the error in the harmonic map equation then
converts moment control into Dirichlet norm control in Section~\ref{subsec:distance}.
\subsection{Scalar Dirichlet estimates}
Two scalar arguments recur in the proof. The first converts a positive supersolution into a
bound for the Dirichlet form, even when the supersolution vanishes at the boundary. On an open
set $\Omega\subset\R^3$, take $\psi\in C^2(\Omega)$ positive and write $u=\psi(u/\psi)$ for
$u\in C_c^\infty(\Omega;\R)$. Expanding the gradient gives $|\nabla
u|^2=\psi^2|\nabla(u/\psi)|^2+\nabla\psi\cdot\nabla(u^2/\psi)$. Integration by parts gives the
ground-state identity
\begin{equation}\label{eq:positive-division}
  \int_\Omega|\nabla u|^2\dd x-\int_\Omega
  \frac{-\Delta\psi}{\psi}\,u^2\dd x
  =\int_\Omega\psi^2|\nabla(u/\psi)|^2\dd x .
\end{equation}
If $-\Delta\psi/\psi\geqslant V\geqslant0$, density and Fatou's lemma give $\int_\Omega Vu^2\dd
x\leqslant\int_\Omega|\nabla u|^2\dd x$ for every $u\in H^1_0(\Omega;\R)$. We will apply this
inequality on half-balls and on sectors between two nodal planes.

The second argument tests the sign of a first eigenvalue once the second eigenvalue has a
positive lower bound. Let $L$ be a lower semibounded self-adjoint operator with compact
resolvent, and order its eigenvalues $\lambda_1\leqslant\lambda_2\leqslant\cdots$ with
multiplicities. Suppose $\lambda_2\geqslant b>0$. Expanding $f\in D(L)$ in an orthonormal
eigenbasis with coefficients $c_j$ gives the identity
\begin{equation}\label{eq:temple-principle}
  b\int_B\overline f:Lf\dd x-\|Lf\|_2^2
  =\sum_j |c_j|^2\lambda_j(b-\lambda_j)
\end{equation}
on the scalar or tensor spaces considered below. Every term with $j\geqslant2$ is nonpositive.
If the left side is positive for a single $f$, the first term must be positive, which forces
$0<\lambda_1<b$. This test applies to the Dirichlet operators below since their bounded
self-adjoint potentials preserve compact resolvent, also on the invariant subspaces in question.

Consider the scalar Dirichlet Laplacian on $B$. Spherical harmonics of degree $j$ have spherical
eigenvalue $j(j+1)$ and inversion parity $(-1)^j$. Orthogonality separates both the $L^2$ norm
and the Dirichlet integral according to degree. Write $\lambda_{j,n}$ for the $n$th radial
eigenvalue at degree $j$. We shall use the bounds.
\begin{equation}\label{ca:radial-eigen}
  \lambda_{1,1}>20,\qquad \lambda_{2,1}>33,\qquad
  \lambda_{3,1}>48,\qquad \lambda_{1,2}>48 .
\end{equation}
\begin{proof}[Proof of \eqref{ca:radial-eigen}]
At angular degree $j$, the numerator of the Rayleigh quotient is
$\int_0^1(r^2|u'|^2+j(j+1)|u|^2)\dd r$ and the denominator is $\int_0^1r^2|u|^2\dd r$. A
positive Dirichlet supersolution at energy $c_j$ bounds the first eigenvalue from below. To
construct one, set $X=r^2$, $w=1-X$ and $b_j(r)=r^jP_j(w)$ with $P_j(0)=0$. With
$S_j=-4XP_j''(w)+(4j+6)P_j'(w)-c_jP_j(w)$, differentiation gives
\begin{equation}\label{ca:barrier-id}
  -(r^2b_j')'+j(j+1)b_j-c_jr^2b_j=r^{j+2}S_j .
\end{equation}
In each row of the following table the coefficients of $P_j$ are listed in ascending powers
starting with $w$. Thus $b_j$ and its residual $S_j$ are both strictly positive for $0<r<1$.
\begin{equation}\label{ca:barrier-table}
  \begin{array}{c|c|c|l}
    j&c_j&P_j\ \text{coefficients}& S_j\\ \hline
    1&20&(4,5,2,1)&4wX(3X^3+2wX^2+w^3)\\
    2&33&(16,28,20,7,3)&w^2(60X^3+8wX^2+55w^2X+8w^3)\\
    3&48&(4,9,8,4,2)&4wX(3X^3+12wX^2+2w^2X+17w^3).
  \end{array}
\end{equation}
Multiply \eqref{ca:barrier-id} by a positive first radial eigenfunction $u$ and integrate by
parts. The Dirichlet traces at $1$ and regularity at $0$ eliminate both boundary terms. The
resulting identity $(\lambda_{j,1}-c_j)\int_0^1 r^2 b_j u\dd r=\int_0^1 r^{j+2}S_j u\dd r>0$
proves the first three inequalities.

For the second eigenvalue at degree one, impose $u(3/5)=0$. Point evaluation here is continuous
on the radial form domain by local $H^1$ regularity, so this condition has codimension one. On
$(0,3/5)$ scaling gives the lower bound $20/(3/5)^2$. On $(3/5,1)$, both endpoint traces vanish,
and $|(ru)'|^2-r^2|u'|^2=(r|u|^2)'$ gives equality of the two derivative integrals. Dropping the
nonnegative angular term and applying the interval Poincar\'e inequality to $ru$ gives the lower
bound $\pi^2/(2/5)^2$. Both bounds exceed $48$. The min--max principle on the codimension-one
subspace gives $\lambda_{1,2}>48$.

The angular term makes the Rayleigh quotient nondecreasing in $j$. For odd functions under
inversion the possible degrees are $1,3,\ldots$, so the lowest eigenvalue exceeds $20$. We will
also use parity under the individual coordinate reflections. For a function odd in $x_i$ and
even in the other two coordinates (a singly odd function), the only degree-one spherical
harmonic is proportional to $x_i/|x|$. Every eigenvalue after the first then exceeds $48$ by the
bounds on $\lambda_{1,2}$ and $\lambda_{3,1}$. A function odd in all three coordinates (a triply
odd function) has no degree-one component, so the same threshold holds already for its first
eigenvalue.
\end{proof}

For even functions under inversion, the difficulty lies entirely in the first radial mode. We can suppress that mode by requiring a zero moment against $w=1-|x|^2$, or retain the mode and bound
its contribution by the square of a single linear functional. Precisely, every inversion-even
$v\in H^1_0(B;\R)$ satisfies
\begin{align}
  \int_B wv\dd x=0 \quad&\Longrightarrow\quad
  \int_B|\nabla v|^2\dd x\geqslant33\int_B v^2\dd x ,
  \label{ca:even33}\\
  \frac1{|B|}\int_B (|\nabla v|^2-33v^2)\dd x
  &\geqslant -\frac{7}{36}
  \left(\frac1{|B|}\int_B \ell v\dd x\right)^2 .
  \label{ca:rank-one-scalar}
\end{align}
Here $\ell=33w+\Delta w=33w-6$.

\begin{proof}[Proof of \eqref{ca:even33} and \eqref{ca:rank-one-scalar}]
Write $v=v_0+v_1$, with $v_0(r)=(4\pi)^{-1}\int_{\mathbb{S}^2}v(rn)\dd\sigma(n)$ the spherical
mean and $\dd\sigma$ the area measure. The two parts are orthogonal for the $L^2$ and Dirichlet
inner products. Since $v_1$ is even and contains no degree-zero component, all its angular
degrees are at least two. The bound for $\lambda_{2,1}$ in \eqref{ca:radial-eigen} gives
\begin{equation}\label{ca:even-mean-free}
  \int_B|\nabla v_1|^2\dd x
  \geqslant33\int_B v_1^2\dd x .
\end{equation}

For the radial part, $u(r)\mapsto ru(r)$ transforms the eigenvalue equation into the
one-dimensional Dirichlet problem on $(0,1)$. The first two radial eigenvalues are $\pi^2$ and
$4\pi^2$. Let $e$ be the $L^2(B)$-normalized first eigenfunction, proportional to $\sin(\pi
r)/r$. Its squared overlap with the normalized weight $w/\|w\|_2$ is
\begin{equation}\label{ca:overlap}
  \gamma=\frac{\bigl(\int_0^1 r(1-r^2)\sin(\pi r)\dd r\bigr)^2}
  {\int_0^1\sin^2(\pi r)\dd r\,\int_0^1 r^2(1-r^2)^2\dd r}
  =\frac{(6/\pi^3)^2}{(1/2)(8/105)}=\frac{945}{\pi^6}.
\end{equation}
If $\int_B wv\dd x=0$, then $v_0$ too is orthogonal to $w$. Only the projection of $e$ onto
$w^\perp$ contributes to $\int_B e v_0\dd x$, so its square is at most $(1-\gamma)\|v_0\|_2^2$.
At least a fraction $\gamma$ of the squared norm of $v_0$ thus lies above the first radial
eigenvalue. Consequently $\|\nabla v_0\|_2^2\geqslant\pi^2(1+3\gamma)\|v_0\|_2^2$. By
\eqref{ca:overlap}, $\pi^2(1+3\gamma)=\pi^2+2835/\pi^4>9+2835/100>33$. Adding
\eqref{ca:even-mean-free} proves \eqref{ca:even33}.

For the second estimate, let $a(v,u)=\int_B(\nabla v\cdot\nabla u-33vu)\dd x$.
Inequality~\eqref{ca:even33} shows that $a$ is nonnegative on a codimension-one subspace of even
functions. Hence $a$ has at most one negative direction. We can identify such a direction
explicitly. Integration by parts gives $a(w,u)=-\int_B\ell u\dd x$, and radial integration using
\eqref{eq:weight} gives
\begin{equation}\label{ca:w-negative}
  \frac1{|B|}\int_B \ell w\dd x
  =33\frac8{35}-6\frac25=\frac{36}7 .
\end{equation}
In particular $a(w,w)<0$. Choose $t=\int_B\ell v\dd x/\int_B\ell w\dd x$ and write
$v=v_\perp+tw$. The choice of $t$ gives $a(v_\perp,w)=0$. If $a(v_\perp,v_\perp)<0$, the span of
$w$ and $v_\perp$ would be a two-dimensional negative subspace. Thus $a(v,v)\geqslant
t^2a(w,w)$, which is \eqref{ca:rank-one-scalar} by \eqref{ca:w-negative}.
\end{proof}

If $u\in H^1_0(B;\R)$ and $\int_B wu\dd x=0$, then
\begin{equation}\label{ca:zero-moment}
  \int_B V_*u^2\dd x
  \leqslant
  \tfrac45\int_B|\nabla u|^2\dd x .
\end{equation}
Indeed, the inversion-even part retains the zero moment. Apply \eqref{ca:even33} and use
$V_*\leqslant23$ and $23/33<4/5$. For the odd part, decompose further by parity under each
coordinate reflection. Every resulting summand has zero trace on some plane $x_i=0$. On $x_i>0$
the supersolution $\phi_i$ of \eqref{eq:half-supersolution} allows us to apply
\eqref{eq:positive-division} with potential $5V_*/4$. Reflection gives the identical estimate on
the other half. The energy and potential integrals add across parity classes because $V_*$ is
even in each coordinate.

\subsection{Coercivity in a principal frame}\label{subsec:coercive}\phantomsection\label{proof:coercive}
\begin{proof}[Proof of Lemma~\ref{lem:cal-input}\,\ref{cal:coercive}]
Subtracting $\|\nabla Z\|_2^2/10$ from the right-hand side of \eqref{eq:coer-bridge} leaves the
quadratic form of $\mathcal L$ from Proposition~\ref{prop:certificate}\,\ref{cert:forms}. We
must show that this form is nonnegative. By \eqref{ca:trial}, $Q_*$ is inversion-even and axial,
so inversion and the circle action $\mathcal T_\theta$ preserve the form. After
complexification, Fourier projection separates fields into weights $j\in\mathbb{Z}$,
characterized by $\mathcal T_\theta Z=e^{ij\theta}Z$. Distinct weights are orthogonal for the
invariant Hermitian form as well as for the $L^2$ and Dirichlet products. For a real field the
components of opposite weight are conjugates.

An inversion-odd field has zero moment because $w$ is even. For the even components of weights
$\pm1$, equivariance of the moment gives precisely the corresponding projections of $M_Z$ onto
the complexified plane spanned by $E_1,E'_1$. Both projections vanish since
$(M_Z)_{13}=(M_Z)_{23}=0$. On all these components \eqref{ca:zero-moment} bounds the potential
by four fifths of the Dirichlet energy. The remaining Dirichlet coefficient $\alpha-4/5$ and the
normal penalty are nonnegative.

On the even space of weight $2$, the moment takes values in a single complex line. Its kernel
has codimension at most one. On that kernel \eqref{ca:even33} applies to each scalar component,
so the form of $\mathcal L$ is bounded below by $(33\alpha-23)\|Z\|_2^2$, using $V_*\leqslant23$
and the nonnegative penalty. Min--max thus gives $\lambda_2(\mathcal L)\geqslant b=33\alpha-23$
in this weight space. The test field in \eqref{ca:temple} makes the left-hand side of
\eqref{eq:temple-principle} positive, hence $\lambda_1(\mathcal L)>0$. Complex conjugation gives
the same conclusion for weight $-2$.

Let $Y$ be the sum of the remaining even components of a real $Z$, namely those of weight zero
and $|j|\geqslant3$. The radial integral $\int_B\ell Y\dd x$ respects weights, and the space of
constant tensors has no weights with $|j|\geqslant3$. The integral must therefore be a real
multiple of $E_0$. Write the form on $Y$ as $\alpha\int_B(|\nabla Y|^2-33|Y|^2)\dd x+\int_B
Y:C_xY\dd x$, with $C_x$ as in Proposition~\ref{prop:certificate}\,\ref{cert:forms}. Applying
\eqref{ca:rank-one-scalar} componentwise leaves a possible loss in the $E_0$ direction alone.
Cauchy--Schwarz applied to $C_x^{-1/2}\ell E_0$ and $C_x^{1/2}Y$, followed by
\eqref{ca:rank-one}, bounds that loss by
\begin{equation}\label{eq:projection-use}
  \begin{aligned}
    \frac{\alpha}{(36/7)|B|}\left|\int_B\ell E_0:Y\dd x\right|^2
    &\leqslant
    \frac{\alpha\int_B\ell^2 E_0:C_x^{-1}E_0\dd x}{(36/7)|B|}
    \int_B Y:C_xY\dd x\\
    &\leqslant\int_B Y:C_xY\dd x .
  \end{aligned}
\end{equation}
The second integral in the form thus covers the entire possible loss from the first. Summing the
orthogonal components proves \eqref{eq:coer-bridge}.
\end{proof}
\subsection{Energy bounds at fixed moment}
We now turn to localization. The energy of a minimizer is at most $E(Q_*)$, so a moment is
excluded as soon as the energy lower bound at that moment exceeds $E(Q_*)$. Since $|Q|=1$, the
integral of $p(1-|Q|^2)$ is zero for every bounded real multiplier $p$. Adding it to the energy
lets us choose the quadratic form against which we compare $Q$.

Fix $Q\in\mathcal A_1$ and an inversion-even $p\in L^\infty(B;\R)$ with
$\operatorname{ess\,sup}_B p<33$. Assume the quadratic form $\int_B(|\nabla o|^2-po^2)\dd x$ is
nonnegative for every inversion-odd $o\in H^1_0(B;\R)$. Choose an even lifting $F\in
H^2(B;\Szero)$ with the boundary trace and weighted moment of $Q$. The even and odd parts
$d_{\mathrm{e}},d_{\mathrm{o}}$ of $Q-F$ have zero boundary trace. The even part also has zero
moment because the odd part integrates to zero against $w$. Thus the linear term in
$d_{\mathrm{e}}$ pairs only with the projected residual $f=P_w L_pF$.

Expand the modified energy around $F$. Parity cancels all even--odd cross terms. We discard the
nonnegative odd contribution and apply \eqref{ca:even33} to $d_{\mathrm{e}}$. Integration by
parts in the linear term and completion of the square give
\begin{equation}\label{ca:fixed-moment}
  \begin{aligned}
    E(Q)-\int_B(p+|\nabla F|^2-p|F|^2)\dd x
    &\geqslant \int_B \big(2f:d_{\mathrm{e}}+(33-\operatorname{ess\,sup}_B p)|d_{\mathrm{e}}|^2\big)\dd x\\
    &\geqslant -\frac{\int_B |f|^2\dd x}{33-\operatorname{ess\,sup}_B p}.
  \end{aligned}
\end{equation}

Apply this bound to the four multipliers $p_j$ from
Proposition~\ref{prop:certificate}\,\ref{cert:rows}. Each is even in all three coordinates and
bounded above by $30$. In a singly odd parity class, \eqref{ca:radial-eigen} and min--max give
$\lambda_2(L_{p_j})\geqslant48-30=18$. The test \eqref{ca:oddtest} with
\eqref{eq:temple-principle} gives a positive first eigenvalue. In the triply odd class the same
threshold $48-30$ already bounds the first eigenvalue. The odd nonnegativity required in
\eqref{ca:fixed-moment} follows by adding the four parity classes. Take $F=F_j(\mu,\nu)$ in the
ordered frame. Since $33-\sup_B p_j\geqslant3$, the residual estimate \eqref{ca:trialrow} yields
the simultaneous bounds
\begin{equation}\label{eq:four-energy-bounds}
  E(Q)/(2\pi)\geqslant
  q_j(\mu,\nu),\qquad 1\leqslant j\leqslant4 .
\end{equation}

A fifth bound will exclude all moments of small norm. A radial multiplier gives a bound in terms
of $|M_Q|$ alone. For $X=|x|^2$ and $w=1-X$, use
\begin{subequations}\label{eq:radial-trials}
\begin{gather}
  p=19+10X-30X^2,\qquad T_0=w(22X^2-55X+48)/33,\\
  F(x)=X(1+3w/4+3w^2/2)g(x/|x|)\qquad(x\ne0).
\end{gather}
\end{subequations}
The tensor $Xg(x/|x|)$ is the harmonic quadratic $H_g(x)$ from \eqref{eq:harmonic-lift}. Setting
$F(0)=0$ therefore makes $F$ smooth, with trace $g$ and zero spherical mean on each sphere. In
particular $M_F=0$. All remaining radial integrals reduce to the identity
\begin{equation}\label{ca:radmonomial}
  \frac1{|B|}\int_B X^j\,\dd x
  =\frac3{2j+3}.
\end{equation}
Formula~\eqref{ca:radmonomial} gives $\int_B wT_0\dd x=\int_B w^2\dd x$ and $|B|^{-1}\int_B p\dd
x=85/7$. Since $T_0$ vanishes on the boundary, $F+T_0 M_Q$ has the required trace and moment.
The maximum $119/6$ of $p$ is below $20$, the odd Dirichlet threshold in
\eqref{ca:radial-eigen}. Thus \eqref{ca:fixed-moment} applies with denominator bounded below by
$13$. The summands $F$ and $T_0M_Q$ have degrees two and zero, respectively, and their mixed
integrals vanish by spherical orthogonality.

For these two summands the energy and residual integrals satisfy
\begin{equation}\label{ca:radial-table}
  \begin{array}{c|cc}
    b& |B|^{-1}\int_B(|\nabla b|^2-p|b|^2)\dd x&
    |B|^{-1}\int_B|P_wL_pb|^2\dd x\\ \hline
    F&>3/4&<8/5\\
    T_0&>-25/12&<1/9
  \end{array}
\end{equation}
For completeness, write $c(X)$ for the radial coefficient of either summand in
\eqref{eq:radial-trials}, using $F$ or the scalar $T_0$. If $k$ denotes the corresponding
degree, $2$ or $0$, the spherical averages of $|\nabla b|^2$ and $|L_pb|^2$ are
\begin{equation}\label{ca:radial-rule}
  4X(c')^2+k(k+1)c^2/X,\qquad
  \big[-4Xc''-6c'+k(k+1)c/X-pc\big]^2,
\end{equation}
respectively. The residual $L_pF$ has degree two and is already orthogonal to $w$. For $T_0$,
the projection $P_w$ minimizes the residual over additions of a multiple of $w$, so
$\|P_wL_pT_0\|_2\leqslant\|L_pT_0+9w\|_2$. Substitution in \eqref{ca:radial-rule}, using this
last residual for $T_0$, gives \eqref{ca:radial-table} by the monomial formula
\eqref{ca:radmonomial}.

Substitution of \eqref{ca:radial-table} in \eqref{ca:fixed-moment} and the normalization
$|B|/(2\pi)=2/3$ give
\begin{equation}\label{ca:radialrow}
  \frac{E(Q)}{2\pi}
  >
  \frac23\left[\frac{85}{7}+\frac34-\frac8{65}
  -\left(\frac{25}{12}+\frac1{117}\right)|M_Q|^2\right].
\end{equation}
The bracket decreases with $|M_Q|$. At $|M_Q|=7/9$ it is still larger than $23/2$, since
$85/7+3/4-8/65-23/2>19/15>(25/12+1/117)(7/9)^2$. We obtain the implication
\begin{equation}\label{ca:radial-exclude}
  E(Q)/(2\pi)\leqslant23/3 \quad\Longrightarrow\quad |M_Q|>7/9 .
\end{equation}

\subsection{Localization of the moment}\label{subsec:moment-local}
\begin{figure}[htbp]
\centering
\begin{tikzpicture}[x=7.6cm,y=6.4cm,>=Stealth,font=\footnotesize]
 \coordinate (O) at (0,0);
 \coordinate (A) at ({7/9},0); \coordinate (B) at ({14/15},0);
 \coordinate (C) at ({13/12},0); \coordinate (D) at ({4/3},0);
 \coordinate (E) at ({15/14},{33/196});
 \coordinate (F) at ({19/20},{69/280});
 \coordinate (G) at ({12/23},{12/23}); \coordinate (H) at ({1/3},{1/3});
 \coordinate (K) at ({2/3},{1/6}); \coordinate (L) at ({21/20},{1/18});
 \path[draw=black!45,fill=black!4] (O)--(A)--(K)--(H)--cycle;
 \path[draw=black!45,fill=academicblue!7] (H)--(K)--(F)--(G)--cycle;
 \path[draw=black!45,fill=black!9] (A)--(B)--(L)--(E)--(F)--(K)--cycle;
 \path[draw=black!45,fill=academicblue!12] (C)--(D)--(E)--(L)--cycle;
 \path[draw=winfull,thick,fill=wintrade!65] (B)--(C)--(L)--cycle;
 \draw[thin,->,black!70] (O)--(1.43,0) node[right,black] {$\mu$};
 \draw[thin,->,black!70] (O)--(0,.58) node[above,black] {$\nu$};
 \node[black!60,rotate=41] at (0.2,0.235) {$\nu=\mu$};
 \foreach \p in {O,A,B,C,D,E,F,G,H,K,L}{\fill (\p) circle(1.1pt);}
 \node[below left] at (O) {$O$};
 \node[below] at (A) {$A$}; \node[below] at (B) {$B_0$};
 \node[below] at (C) {$C$}; \node[below] at (D) {$D_0$};
 \node[above right] at (E) {$E$}; \node[above right] at (F) {$F_0$};
 \node[above] at (G) {$G$}; \node[above left] at (H) {$H$};
 \node[below left] at (K) {$K$}; \node[above left] at (L) {$L$};
 \node at (0.33,0.13) {$|M_Q|\leqslant\frac79$};
 \node at (0.65,0.35) {$q_4$};
 \node at (0.86,0.13) {$q_2$};
 \node at (1.19,0.05) {$q_1$};
\end{tikzpicture}
\caption{The ordered eigenvalues of $M_Q$ in the coordinates \eqref{eq:ordered-moment}. The
radial bound \eqref{ca:radial-exclude} excludes $OAKH$. In the three polygons marked $q_j$, the
polynomial $q_j$ exceeds $23/3$ by \eqref{ca:polygon-tests}. A minimizing moment must lie in the
shaded triangle $B_0CL$.}\label{fig:momentchamber}
\end{figure}
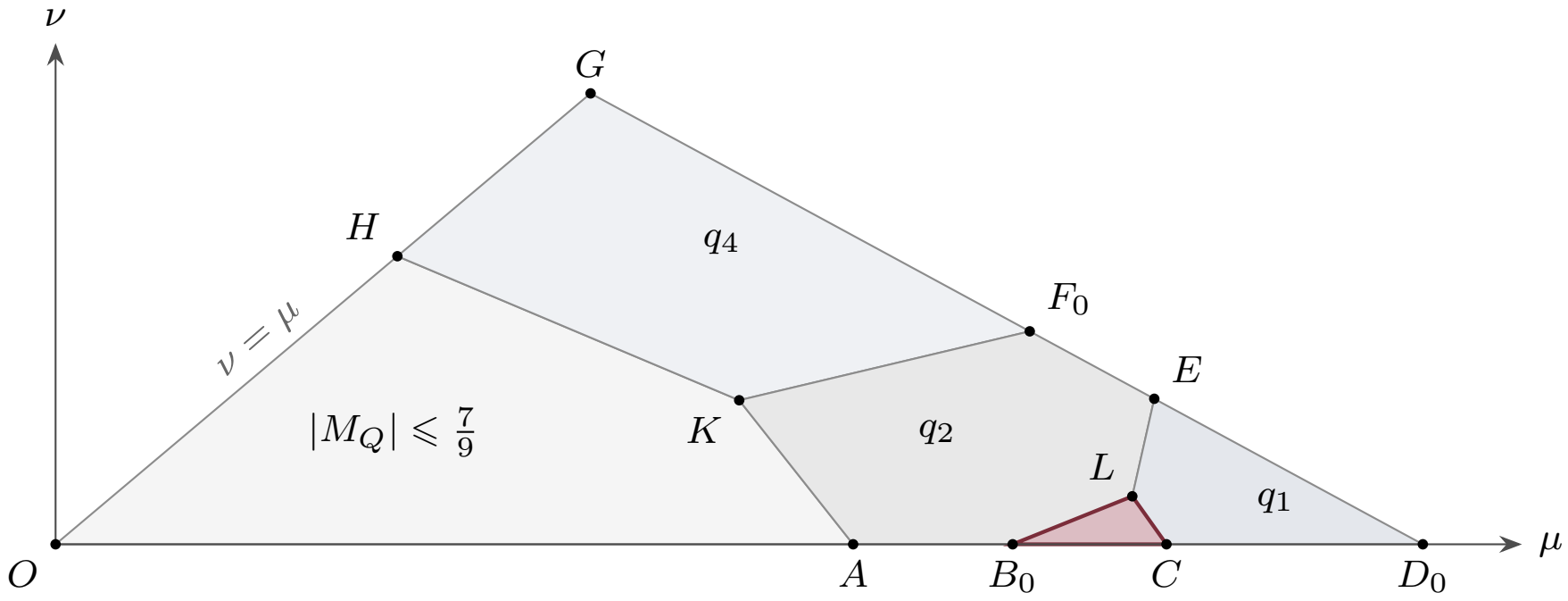

Write $M_Q$ in the ordered coordinates $(\mu,\nu)$ of \eqref{eq:ordered-moment} and suppose
$E(Q)/(2\pi)\leqslant23/3$. The four polynomials $q_j$ in \eqref{ca:rows} must then satisfy
$q_j(\mu,\nu)\leqslant23/3$. Together with the radial exclusion \eqref{ca:radial-exclude}, these
inequalities place the moment in the shaded triangle of Figure~\ref{fig:momentchamber}. In
particular, for every $m_*\in[1.025,1.03]$ we have
\begin{equation}\label{ca:momentellipse}
  (\mu-m_*)^2+3\nu^2<1/100 .
\end{equation}
First, $q_3$ increases along every ray in the nonnegative quadrant and exceeds $23/3$ along the
line segment $9\mu+14\nu=12$ in the ordered sector, by \eqref{ca:roof}. The moment lies in the
triangle cut out by this line and the two boundary rays of the sector. The rational vertices in
\eqref{ca:chamber-points} subdivide this triangle into the five convex polygons in
Figure~\ref{fig:momentchamber}. To verify coverage, take the counterclockwise vertex lists in
Appendix~\ref{app:polygon}. Interior edges cancel in pairs and the outer edges trace the
boundary of the triangle once. Away from the edges, the sum of the winding numbers is therefore
one throughout the triangle. The polygons are closed, so they also cover the edges.

On $OAKH$, the convex function $\mu^2+3\nu^2$ is at most its vertex maximum $(7/9)^2$. This
contradicts \eqref{ca:radial-exclude}. On the next three polygons the indicated polynomial
$q_4$, $q_2$ or $q_1$ exceeds $23/3$ at every vertex by \eqref{ca:polygon-tests}. Each
polynomial is concave, so its vertex minimum bounds it from below throughout the polygon. This
excludes all three polygons by \eqref{eq:four-energy-bounds}. On the remaining triangle $B_0CL$,
the left-hand side of \eqref{ca:momentellipse} is convex jointly in $(\mu,\nu,m_*)$. Its maximum
on $B_0CL\times[1.025,1.03]$ is therefore attained at one of the six vertices. The last row of
\eqref{ca:polygon-tests} gives the required strict bound at each.

\subsection{Localization in the Dirichlet norm}\label{subsec:distance}\phantomsection\label{proof:align}
\begin{proof}[Proof of Lemma~\ref{lem:cal-input}\,\ref{cal:align}]
Rotate a global minimizer $Q$ into the principal frame of \eqref{eq:ordered-moment}. By
minimality and \eqref{eq:profile-tests}, $E(Q)\leqslant E(Q_*)<2\pi(23/3)$. Set $d=Q-Q_*\in
H^1_0(B;\Szero)$. The weighted moment of $Q_*$ is $m_*E_0$, so \eqref{ca:momentellipse} gives
\begin{equation}\label{ca:md}
  |M_d|^2=(\mu-m_*)^2+3\nu^2
  <\tfrac1{100},
  \qquad (M_d)_{13}=(M_d)_{23}=0 .
\end{equation}
The same estimate identifies the principal axis. The ordered eigenvalues of $M_Q$ differ from
those of $m_*E_0$ by at most $|M_d|$ by min--max. For $m_*E_0$ the gap between the largest
eigenvalue and the two equal lower eigenvalues is $\sqrt{3/2}\,m_*$. Using
\eqref{eq:profile-tests} and \eqref{ca:md} yields
\begin{equation}\label{ca:simple-axis}
  \lambda_3-\lambda_1\geqslant\sqrt{3/2}\,m_*-2|M_d|
  >0 .
\end{equation}
Thus the largest eigenvalue of $M_Q$ is simple, and its eigenline is determined even when the
other two eigenvalues coincide.

To pass from the moment of $d$ to its Dirichlet norm, we need to test the equation error
$\tau=\Delta Q_*+V_*Q_*$ against $d$. We claim that every $Y\in H^1_0(B;\Szero)$ satisfies
\begin{equation}\label{eq:dual-tension}
  \left|\int_B\tau:Y\dd x\right|
  \leqslant
  \tfrac1{2500}\|\nabla Y\|_2 .
\end{equation}
For the $E_0$ component, \eqref{eq:positive-division} with $\psi=w$ bounds the weighted square
with weight $6/w$ by the scalar Dirichlet integral. The other four components admit the stronger
weight $14/w$. Indeed, by \eqref{ca:trial}, their components of $\tau$ have factors
$x_1z,x_2z,x_1^2-x_2^2,2x_1x_2$, respectively, times smooth functions of $x_1^2+x_2^2$ and
$z^2$. Each factor $p$ is odd under reflection in either of its two perpendicular nodal planes.
Project the corresponding component of $Y$ onto the functions odd under both reflections. This
projection preserves the pairing with $\tau$ and contracts the Dirichlet norm. The projected
function has zero trace on both planes. Inside each sector between them the positive function
$w|p|$ satisfies $-\Delta(w|p|)=14|p|$, since $p$ is harmonic and homogeneous of degree two.
Applying \eqref{eq:positive-division} on the sectors gives the claimed weight $14/w$.
Cauchy--Schwarz in the five weighted integrals, together with the reciprocal weights in
\eqref{ca:tension}, proves \eqref{eq:dual-tension}.

Write $G=\|\nabla d\|_2$ and $J(d)=\int_B(|\nabla d|^2-V_*|d|^2)\dd x$. We first bound $G$ in
terms of the two quantities we control, $M_d$ and $J(d)$. Remove the moment by subtracting the
lifting $TM_d$ of \eqref{eq:moment-lift}, and decompose the remainder into its inversion-even
and inversion-odd parts $d_{\mathrm{e}},d_{\mathrm{o}}$. Both have zero moment. The three fields
$TM_d,d_{\mathrm{e}},d_{\mathrm{o}}$ are orthogonal in the Dirichlet inner product, by parity
and the identity $-\Delta T=10w$. In the potential term parity eliminates all mixed terms
involving $d_{\mathrm{o}}$.

Reserve one fifth of $G^2$. In the remaining form $J(d)-G^2/5$, the odd part has nonnegative
contribution by \eqref{ca:zero-moment}. For the even part \eqref{ca:even33} gives coefficient
$\kappa=(4/5)33$. Since $\int_B wd_{\mathrm{e}}\dd x=0$, we may subtract $14w$ from the
coefficient $V_*T$ in the single surviving cross term. The resulting bound is
\begin{equation}\label{eq:schur-split}
  \begin{aligned}
    J(d)-\tfrac15 G^2
    &\geqslant
    |M_d|^2\int_B(\tfrac45|\nabla T|^2-V_*T^2)\dd x\\
    &\quad+\int_B\big[(\kappa-V_*)|d_{\mathrm{e}}|^2-2(V_*T-14w)M_d:d_{\mathrm{e}}\big]\dd x .
  \end{aligned}
\end{equation}
The coefficient $\kappa-V_*$ is positive. Completing the square in $d_{\mathrm{e}}$ bounds the
second integral from below by $-|M_d|^2\int_B (V_*T-14w)^2/(\kappa-V_*)\dd x$. This explains the
residual appearing in \eqref{ca:schur}. Radial integration gives $|B|^{-1}\int_B|\nabla T|^2\dd
x=16/7$. The estimate \eqref{ca:schur} now bounds the total loss, with coefficient
$5[24/7-(4/5)(16/7)]=8$. Rearranging gives
\begin{equation}\label{ca:sep}
  G^2\leqslant8|B|\,|M_d|^2+5J(d).
\end{equation}
To estimate $J(d)$, expand $E(Q_*+d)$ and integrate the cross term by parts. The equal endpoint
lengths give $2Q_*:d=-|d|^2$. The remaining term involves only the equation error, so minimality
of $Q$ and \eqref{eq:dual-tension} yield
\begin{equation}\label{ca:ch}
  J(d)=E(Q)-E(Q_*)+2\int_B\tau:d\dd x
  \leqslant G/1250 .
\end{equation}

Substituting the moment bound \eqref{ca:md} and the energy estimate \eqref{ca:ch} in
\eqref{ca:sep} gives a preliminary Dirichlet bound. Since $|B|=4\pi/3<21/5$, we obtain
\begin{equation}\label{ca:first-bootstrap}
  G^2<\frac{42}{125}+\frac G{250},
  \qquad G<\frac35 .
\end{equation}
Indeed, $s^2-s/250$ exceeds $42/125$ at $s=3/5$ and increases thereafter. To sharpen this bound,
apply coercivity directly to $d$ using the two vanishing moment entries in \eqref{ca:md}. Since
$Q_*:d=-|d|^2/2$, the normal penalty in \eqref{eq:coer-bridge} is exactly $15\|d\|_4^4$. With
\eqref{ca:ch} and the bound $\|d\|_4^4\leqslant G^4/(2\pi^3)$ from \eqref{eq:four-norm}, this
gives
\begin{equation}\label{ca:cubic}
  \frac1{10}G^2
  \leqslant\frac{G}{1250}+15\|d\|_4^4
  \leqslant\frac{G}{1250}+\frac{G^4}{4}.
\end{equation}
For $G>0$ division by $G$ yields
\begin{equation}\label{ca:bootstrap-end}
  (1/10-G^2/4)G\leqslant1/1250 .
\end{equation}
The function $s\mapsto(1/10-s^2/4)s$ is concave on $[0,\infty)$. At $s=1/100$ its value is
$1/1000-1/(4\cdot100^3)>1/1250$, and at $s=3/5$ it equals $3/500>1/1250$. Concavity excludes
every $G\in[1/100,3/5]$ from \eqref{ca:bootstrap-end}. Since \eqref{ca:first-bootstrap} has
already given $G<3/5$, we conclude $G<1/100$. This also holds if $G=0$, proving
\eqref{eq:loc-bridge}.
\end{proof}

\section{Proof of Theorem B}\label{sec:frame}
Fix the vertical axis $\bm{e}_3$. On a horizontal circle an axial tensor rotates with the
spatial point. To construct an axial competitor, we therefore take the circle mean in a frame
that rotates through the same angle. Averaging alone shortens the tensor. The proof of
Lemma~\ref{thm:fold} restores the missing length in a tensor component whose angular energy is
bounded by the energy of the discarded modes. Lemma~\ref{thm:rigidity} then uses the equality
conditions to recover the symmetry of the original minimizer. This circle comparison follows the
approach of Di Fratta, Slastikov and Zarnescu for vector-valued maps~\cite{DFSZ}. The two
rotation weights of a tensor enter explicitly here.
\subsection{The rotating frame and the circle mean}\label{sec:moments}
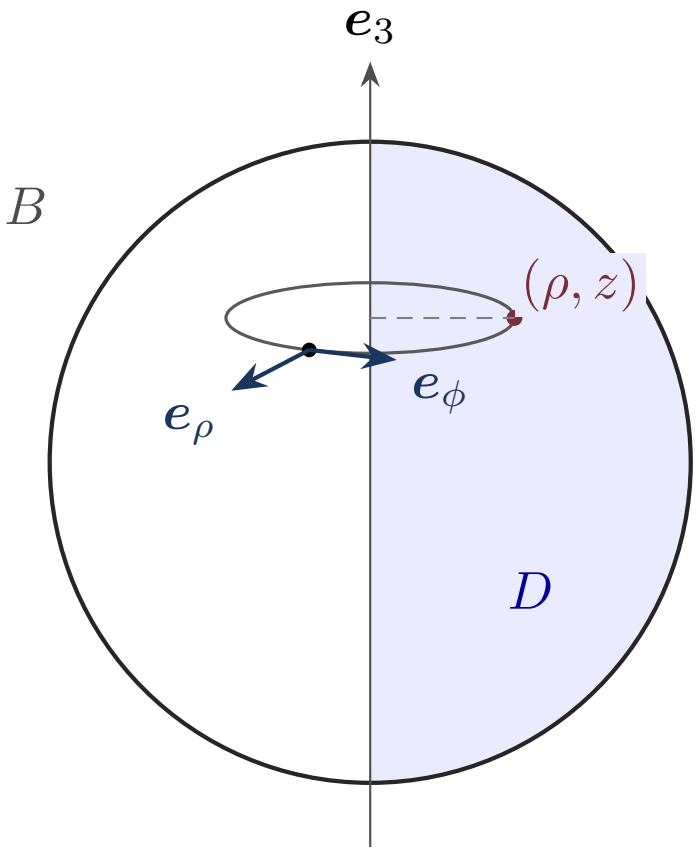
\begin{figure}[tb]
\centering
\begin{tikzpicture}[>=Stealth,scale=1.06]
 \fill[blue!8] (0,-2) arc (-90:90:2) -- cycle;
 \draw[thick,black!85] (0,0) circle (2);
 \draw[thin,->,black!70] (0,-2.4) -- (0,2.5) node[above,black] {$\bm{e}_3$};
 \coordinate (Cz) at (0,0.9);
 \draw[semithick,black!65] (Cz) ellipse (0.9 and 0.22);
 \coordinate (M) at (0.9,0.9);
 \fill[winfull] (M) circle (1.4pt);
 \node[above right=0pt,winfull,fill=blue!8,inner sep=1pt] at (M) {$(\rho,z)$};
 \draw[densely dashed,black!50] (Cz) -- (M);
 \coordinate (P) at ({0.9*cos(-115)},{0.9+0.22*sin(-115)});
 \fill[black] (P) circle (1.3pt);
 \draw[->,thick,academicblue] (P) -- ($(P)!0.55cm!($(P)+({cos(-115)},{0.244*sin(-115)})$)$) node[below left=-1pt] {$\bm{e}_\rho$};
 \draw[->,thick,academicblue] (P) -- ($(P)!0.55cm!($(P)+({sin(115)},{0.244*cos(115)})$)$) node[below right=-1pt] {$\bm{e}_\phi$};
 \node[blue!60!black] at (1.0,-0.8) {$D$};
 \node[black!70] at (-2.15,1.6) {$B$};
\end{tikzpicture}
\caption{The meridional half-disk $D$ and the horizontal circle through a point $(\rho,z)\in D$.
The moving profile records the tensor in the frame $(\bm{e}_\rho,\bm{e}_\phi,\bm{e}_3)$, which
rotates with the point along the circle.}\label{fig:frame}
\end{figure}

Figure~\ref{fig:frame} shows the circle with radius $\rho$ at height $z$. We use two
descriptions of its tensor values, one for measuring departure from axial symmetry and the other
for computing angular energy.
\begin{definition}[Profile in the rotating frame]
Let $D$ be the meridional half-disk in \eqref{eq:intro-mean} and write
$\dD=(\partial_\rho,\partial_z)$. The volume element in the ball is $\rho\dd\rho\dd z\dd\phi$.

For $Q\in H^1(B;\Szero)$ define its \emph{moving profile} by
\begin{equation}
  q:D\times\T\longrightarrow\Szero,\qquad
  q(\rho,z,\phi)=R_\phi^T Q(\rho\cos\phi,\rho\sin\phi,z)R_\phi .
\end{equation}
\end{definition}
At angle $\phi$, the columns of $R_\phi$ are $\bm{e}_\rho=R_\phi\bm{e}_1$,
$\bm{e}_\phi=R_\phi\bm{e}_2$ and $\bm{e}_3$. Thus $q$ is the matrix of $Q$ in the moving basis.
The rotation $\mathcal T_\theta$ of \eqref{eq:action} acts on $q$ by the translation
$\phi\mapsto\phi-\theta$. Consequently, axial symmetry means exactly that $q$ is constant on
almost every circle. Throughout Sections~\ref{sec:frame} and~\ref{sec:gap}, angular averages use
the probability measure $\mathrm{d}\phi/(2\pi)$.

The action of $R_\phi$ takes a simple form if we group the five real coordinates of a tensor
$T\in\Szero$ in the basis \eqref{eq:fixed-basis} into the triple
\begin{equation}
  s=\sqrt{3/2}\,T_{33},\qquad u=\sqrt2(T_{13}+iT_{23}),\qquad
  v=(T_{11}-T_{22}+2iT_{12})/\sqrt2.
\end{equation}
This identification preserves the norm, $|T|^2=s^2+|u|^2+|v|^2$. The Frobenius inner product
$T:T'$ becomes the real part of the Hermitian inner product of the triples. When $q=(s,u,v)$ is
the moving profile, conjugation by $R_\phi$ gives the Cartesian triple
\begin{equation}\label{eq:physframe}
  (s,e^{i\phi}u,e^{2i\phi}v)\in\R\oplus\C\oplus\C .
\end{equation}
The scalar coordinate has weight zero. The two complex coordinates acquire one and two factors
of $e^{i\phi}$, respectively. Substituting the radial datum \eqref{eq:datum} on the outer arc
$\rho^2+z^2=1$ gives the real triple
\begin{equation}\label{eq:trace}
  q_b(\rho,z)=\big((3z^2-1)/2,\ \sqrt3\,\rho z,\ \sqrt3\,\rho^2/2\big).
\end{equation}
In the meridional derivatives $\partial_\rho$ and $\partial_z$, the factors in
\eqref{eq:physframe} are constant. Angular differentiation also differentiates the frame, giving
\begin{equation}\label{eq:angular-derivative}
  \partial_\phi(s,e^{i\phi}u,e^{2i\phi}v)
  =
  (\partial_\phi s,e^{i\phi}(\partial_\phi u+iu),
  e^{2i\phi}(\partial_\phi v+2iv)).
\end{equation}
The cylindrical formula for the Dirichlet integral and \eqref{eq:angular-derivative} now yield
\begin{equation}\label{eq:energy}
  \begin{aligned}
    \frac{E(Q)}{2\pi}
    &=\int_D\int_0^{2\pi}|\dD q|^2\,\frac{\mathrm{d}\phi}{2\pi}\dm \\
    &\quad+\int_D\frac{1}{\rho^2}\int_0^{2\pi}
    \bigl(|\partial_\phi s|^2+|\partial_\phi u+iu|^2
    +|\partial_\phi v+2iv|^2\bigr)\,\frac{\mathrm{d}\phi}{2\pi}\dm .
  \end{aligned}
\end{equation}
Even an axial tensor can vary in Cartesian coordinates along the circle. For its
angle-independent moving profile $p=(s,u,v)$, the angular integrand in \eqref{eq:energy} is
$|u|^2+4|v|^2$, before the factor $\rho^{-2}$.

To compare a general map with an axial one, expand each moving coordinate $q_0=s$, $q_1=u$,
$q_2=v$ in angular Fourier modes,
\begin{subequations}\label{eq:coeff}
\begin{align}
  c_{j,k}(\rho,z)&=\int_0^{2\pi}q_j(\rho,z,\phi)e^{-ik\phi}\,\frac{\mathrm{d}\phi}{2\pi},\qquad k\in\mathbb{Z},\\
  q_j(\rho,z,\phi)&=\sum_{k\in\mathbb{Z}}c_{j,k}(\rho,z)e^{ik\phi}\quad\text{in }L^2(\T;\C).
\end{align}
\end{subequations}
The reality of $s$ gives $c_{0,-k}=\overline{c_{0,k}}$. There is no corresponding restriction on
the individual complex functions $u$ and $v$. An angular mode $e^{ik\phi}$ in coordinate $j$
becomes $e^{i(k+j)\phi}$ in Cartesian coordinates. Thus Parseval's identity applied to
\eqref{eq:energy} gives
\begin{equation}\label{eq:parseval}
  \frac{E(Q)}{2\pi}=\int_D\sum_{j=0}^2\sum_{k\in\mathbb{Z}}
  \left(|\dD c_{j,k}|^2+\frac{(k+j)^2}{\rho^2}|c_{j,k}|^2\right)\dm .
\end{equation}
Two different averages occur in the comparison. The moving mean keeps $k=0$ in every coordinate.
The Cartesian mean keeps $k+j=0$, since integration eliminates every nonconstant Cartesian mode.
In the fixed basis its transverse part is therefore given by
\begin{align}
  M(\rho,z):=\int_0^{2\pi} Q(\rho\cos\phi,\rho\sin\phi,z)\,\frac{\mathrm{d}\phi}{2\pi}
  &=(c_{0,0},c_{1,-1},c_{2,-2}),\label{eq:cartmean}\\
  h=\proj_{E_0^\perp}M&=(0,c_{1,-1},c_{2,-2}).                     \label{eq:h}
\end{align}
\subsection{Construction of the axial competitor}\label{sec:replacement}

Write the moving profile as its mean plus a fluctuation. By \eqref{eq:parseval}, each Fourier
coefficient of the fluctuation contributes $(k+j)^2$ times its squared amplitude to the angular
energy. The only possible zero factors occur in the two components of $h$. If $h=0$, every
fluctuation costs at least one unit of angular energy per unit of squared amplitude. The
imaginary part of $u$ costs exactly one and has zero boundary value by \eqref{eq:trace}. We use
this component to restore the length lost in averaging.

\begin{lemma}[Axial replacement]\label{thm:fold}
Let $Q\in H^1(B;\Szero)$ have trace $g$ and $h_Q=0$ almost everywhere on $D$. Suppose its moving
profile satisfies
\begin{equation}\label{eq:unitcircle}
  \int_0^{2\pi}|q(\rho,z,\phi)|^2\,\frac{\mathrm{d}\phi}{2\pi}=1
  \qquad\text{for almost every }(\rho,z)\in D .
\end{equation}
Then there exists $Q^\sharp\in\mathcal A_1$, axial about $\bm{e}_3$, with $E(Q^\sharp)\leqslant
E(Q)$.
\end{lemma}
\begin{proof}
Let $p$ be the circle mean of $q$ in the moving frame and write $p=(s_*,a+ib,v_*)$ with
$s_*,a,b$ real. The fluctuation $T_*=q-p$ has zero mean. To retain both its mean square length
and the contribution of the old imaginary component $b$, put
\begin{subequations}\label{eq:foldprofile}
\begin{align}
  \bm{F}&=(b,T_*),\qquad p^\sharp=(s_*,a+iH,v_*),\\
  H&=\|\bm{F}\|=\left(b^2+\int_0^{2\pi}|T_*|^2\,\frac{\mathrm{d}\phi}{2\pi}\right)^{1/2}.
\end{align}
\end{subequations}
Here $\bm{F}$ takes values in $\R\oplus L^2(\T;\Szero)$, with normalized circle measure.
Orthogonality to the mean gives $|p|^2+\|T_*\|_2^2=1$ by \eqref{eq:unitcircle}. Replacing $b$ by
$H$ therefore gives $|p^\sharp|=1$. At the outer boundary, \eqref{eq:trace} gives $p=q_b$, $b=0$
and $T_*=0$. In particular the real part $a$ still takes the prescribed value $\sqrt3\,\rho z$
on both hemispheres. Rotating $p^\sharp$ back by \eqref{eq:physframe} defines an axial field
$Q^\sharp$ off the axis.

For each $\ell\in\{\rho,z\}$, the derivative $\partial_\ell T_*$ again has zero mean. Splitting
the meridional energy orthogonally and applying the Sobolev chain rule to $H=\|\bm{F}\|$ gives
\begin{equation}\label{eq:foldnorm}
  \int_0^{2\pi}|\partial_\ell q|^2\,\frac{\mathrm{d}\phi}{2\pi}-|\partial_\ell p^\sharp|^2
  =
  \|\partial_\ell\bm{F}\|^2-|\partial_\ell H|^2
  \geqslant0.
\end{equation}
For the angular term, the replacement formula \eqref{eq:foldprofile} gives the exact cost
\begin{equation}
  |a+iH|^2+4|v_*|^2
  =
  |a+ib|^2+4|v_*|^2+\int_0^{2\pi}|T_*|^2\,\frac{\mathrm{d}\phi}{2\pi}.
\end{equation}
The first two terms are the cost of the old mean $p$. For every nonzero coefficient of $T_*$ we
have $k\ne0$, and $h=0$ excludes $k+j=0$ by \eqref{eq:h}. Hence $(k+j)^2\geqslant1$ on the
Fourier support of $T_*$. The angular energy of the fluctuation in \eqref{eq:parseval} covers
the last term. Integrating the angular estimate and \eqref{eq:foldnorm} gives the required
energy bound off the axis.

To justify the boundary values, restrict first to an outer boundary patch with $\rho$ bounded
away from zero. The circle mean is linear and bounded in $L^2(\T)$, and the map
$\bm{F}\mapsto\|\bm{F}\|$ is Lipschitz. Both operations preserve the $L^2$ limits along slices
approaching the boundary. The traces computed above are therefore the Sobolev traces of the
replacement. The two omitted poles have surface measure zero.

Finally, $Q^\sharp$ is bounded and its weak derivatives off the axis are square integrable.
Integrate by parts against a smooth compactly supported test outside $\{\rho\leqslant\delta\}$.
The boundary term on the cylinder is $O(\delta)$ by boundedness of the field and the area of its
support on the cylinder. Letting regular radii $\delta$ decrease to zero identifies the weak
derivatives on all of $B$. Thus $Q^\sharp\in\mathcal A_1$. We shall use the same extension
argument for bounded finite-energy fields below.

\end{proof}

The projection in the circle criterion is essential to its formulation. Averaging
\eqref{eq:trace} in Cartesian coordinates leaves $(3z^2-1)E_0/2$ on the boundary, so the full
Cartesian mean cannot vanish on almost every circle. The compatible requirement is
\begin{equation}\label{eq:meancond}
  \proj_{E_0^\perp}\int_0^{2\pi}Q(\rho\cos\phi,\rho\sin\phi,z)\dd\phi=0
  \quad\text{for almost every }(\rho,z)\in D .
\end{equation}
Indeed, the Cartesian tensor obtained by rotating $p$ has circle mean $c_{0,0}E_0$. Subtracting
that mean from \eqref{eq:cartmean} shows that the Cartesian mean of $R_\phi T_*R_\phi^T$ is
exactly $h$.

\subsection{The equality case}\label{sec:rigidity}

At energy $m_{\ax}$ there is no energy to spare in either part of the replacement. Equality in
the angular bound limits the fluctuation to a few Fourier modes. Equality in the meridional
bound ties those modes to one angular function. We show that the outer boundary values force
this function to vanish.
\begin{lemma}[Rigidity of the axial replacement]\label{thm:rigidity}
Let $Q\in\mathcal A_1$ satisfy $h_Q=0$ almost everywhere on $D$ and $E(Q)=m_{\ax}$. Then $Q$ is
axial about $\bm{e}_3$.
\end{lemma}
\begin{proof}
Lemma~\ref{thm:fold} and the definition of $m_{\ax}$ give $m_{\ax}\leqslant E(Q^\sharp)\leqslant
E(Q)=m_{\ax}$. Both the meridional and the angular energy differences are integrals of
nonnegative quantities. Their integrands must therefore vanish almost everywhere on $D$.

\emph{Angular equality.} In \eqref{eq:parseval}, a nonzero coefficient of $T_*$ can survive
equality only if $(k+j)^2=1$. Solving this equation for $k\ne0$ gives
\begin{equation}\label{eq:resonance}
  s:\{-1,1\},\qquad u:\{-2\},\qquad v:\{-3,-1\}.
\end{equation}

\emph{Meridional equality.} When $H=0$ almost everywhere, \eqref{eq:foldprofile} gives $T_*=0$
and the proof is complete. Suppose $H$ is nonzero. We first show that division by $H$ is
legitimate locally in $D$. For any real $\eta\in C_c^\infty(D)$, normalize
$p^\sharp+\varepsilon(0,i\eta,0)$ to unit length. The normalized variation is axial and
preserves the trace. Its derivative at zero is $(0,i\eta,0)-H\eta p^\sharp$. Since $Q^\sharp$
minimizes in the axial class, differentiating \eqref{eq:energy} gives, weakly in $D$,
\begin{equation}\label{eq:foldEL}
  -\rho^{-1}\operatorname{div}(\rho\,\dD H)+\rho^{-2}H=V^\sharp H,
  \qquad V^\sharp=|\dD p^\sharp|^2+\rho^{-2}(|a+iH|^2+4|v_*|^2).
\end{equation}
The potential $V^\sharp$ is locally integrable and $0\leqslant H\leqslant1$. After
multiplication by $\rho$, equation~\eqref{eq:foldEL} says that $-\operatorname{div}(\rho\,\dD
H)+\rho^{-1}H\geqslant0$. On disks compactly contained in $D$, the leading coefficient is
uniformly elliptic and the zero-order coefficient is bounded. The weak Harnack
inequality~\cite[Theorem~8.18]{GT} gives a positive essential lower bound on a smaller disk
whenever $H$ is positive on a set of positive measure there. Overlapping disks propagate this
lower bound, locally, throughout the connected half-disk.

We can now write $\bm{F}=H(\bm{F}/H)$ on each such disk. Differentiating $\|\bm{F}/H\|^2=1$
makes the radial and tangential derivative terms orthogonal, so for $\ell\in\{\rho,z\}$,
\begin{equation}
  \|\partial_\ell\bm{F}\|^2-|\partial_\ell H|^2
  =H^2\|\partial_\ell(\bm{F}/H)\|^2.
\end{equation}
The left side vanishes by \eqref{eq:foldnorm}. Hence $\bm{F}/H$ has zero weak gradient, and
connectedness gives a single constant vector in $\R\oplus L^2(\T;\Szero)$. Its function
component is a fixed $\psi$ such that $T_*=H\psi$. By \eqref{eq:resonance}, $\psi$ is a
trigonometric polynomial with zero mean.

\emph{The boundary determines $\psi$.} Pointwise unit length now gives $|p+H\psi|^2=1$. Subtract
the circle mean to eliminate the terms independent of $\phi$ and divide by $H$. For the real
inner product of the triples we obtain
\begin{equation}\label{eq:foldtrace}
  2p\cdot\psi(\phi)+H\left(|\psi(\phi)|^2-\int_0^{2\pi}|\psi(\theta)|^2\,\frac{\mathrm{d}\theta}{2\pi}\right)=0.
\end{equation}
Division took place only in the open half-disk. In \eqref{eq:foldtrace} the coefficients are now
affine functions of $p$ and $H$, so each Fourier coefficient has a trace on the outer arc away
from the poles. Substituting $p=q_b$ and $H=0$ gives $q_b(\rho,z)\cdot\psi(\phi)=0$ there. The
resulting identity is continuous in the latitude and angle and hence holds everywhere on the
open arc.

As $z$ ranges over $(-1,1)$, the real triples $q_b$ span $\R^3$. Indeed, their $u$-coordinate is
a nonzero odd function of $z$, while $3z^2-1$ and $1-z^2$ are linearly independent even
polynomials. Orthogonality to these triples gives $\psi_s=\re\psi_u=\re\psi_v=0$. The two
remaining polynomials $\psi_u$ and $\psi_v$ are purely imaginary, so their Fourier coefficients
satisfy $d_{-k}=-\overline{d_k}$. Their support in \eqref{eq:resonance} is strictly negative.
Pairing each negative frequency with its missing positive partner gives $\psi_u=\psi_v=0$. Thus
$T_*=0$ and the moving profile is independent of $\phi$.
\end{proof}

\phantomsection\label{proof:circle}
\begin{proof}[Proof of Theorem~\ref{thm:circle}]
Pointwise unit length implies \eqref{eq:unitcircle}. When $h_Q=0$, Lemma~\ref{thm:fold} supplies
the axial competitor, and Lemma~\ref{thm:rigidity} identifies the equality case. In particular,
if $Q$ minimizes without a symmetry constraint, the inclusion of the axial class gives
\begin{equation}
  m_{\ax}\leqslant E(Q)
  =m\leqslant m_{\ax}.
\end{equation}
Finally, suppose $\mathcal T_{2\pi/3}Q=Q$. Changing variables in the Cartesian circle mean shows
that its two transverse coordinates are fixed by multiplication by $e^{2\pi i/3}$ and $e^{4\pi
i/3}$, respectively. Neither multiplier is one, so $h_Q=0$ and the preceding conclusion applies.
\end{proof}

\section{Relaxation of the unit-length constraint}\label{sec:gap}
The proof of Lemma~\ref{thm:fold} used two properties of a competitor on each circle. Its mean
square length fixed the length of the replacement, and its vanishing transverse mean paid for
the angular derivative. We now relax pointwise unit length and examine the two conditions
separately. The distinction matters because a field can satisfy all the length constraints below
while retaining a nonzero transverse mean.

\subsection{The three-moment constraint}\label{subsec:relax}
\emph{Choice of axis.} A simultaneous rotation conjugates $\int_B Q\dd x$ and preserves the
energy and trace. Before relaxing the unit constraint, we can therefore arrange that $\bm{e}_3$
is an eigenvector of this matrix for an eigenvalue of largest absolute value. We allow ties and
retain this convention in the relaxed class. If $Q$ is invariant under $\mathcal T_{2\pi/3}$,
its integral commutes with $R_{2\pi/3}$. By \eqref{eq:physframe}, both complex coordinates of
the integral vanish. The integral is then a multiple of $E_0$, so $\bm{e}_3$ already satisfies
the convention. The same applies to every axial field. The moment used in this section is the
unweighted integral. Theorem~\ref{thm:original} selects its axis using the weighted moment
\eqref{eq:weight}.

On each circle, $|q|^2=1$ prescribes all the Fourier coefficients of the squared length. We
retain only the constant coefficient and the next two. The constant coefficient prescribes the
total squared length, while the two others relate modes separated by one or two frequencies.

\begin{definition}[Three-moment relaxation]
A relaxed competitor is a field $Q\in H^1(B;\Szero)$ with trace $g$, oriented according to the
preceding eigenvector convention, whose moving profile satisfies, for almost every $(\rho,z)\in
D$,
\begin{equation}\label{eq:mom}
  \int_0^{2\pi}|q(\rho,z,\phi)|^2 e^{-in\phi}\,\frac{\mathrm{d}\phi}{2\pi}
  =\begin{cases}1,&n=0,\\0,&n=1,2.\end{cases}
\end{equation}
Let $m_{\rel}$ be the infimum of $E$ over these fields.
\end{definition}
The first and second moments are complex, so \eqref{eq:mom} imposes five real scalar conditions.
The quantity $|q|=|Q|$ is independent of the frame. For either variational problem, write $C_3$
as a subscript when we impose $\mathcal T_{2\pi/3}Q=Q$, and $h=0$ when we require the transverse
mean \eqref{eq:intro-mean} to vanish almost everywhere. Every unit competitor can be rotated
into the prescribed frame. Since axial symmetry implies threefold symmetry, we obtain
\begin{equation}\label{eq:classes}
  m_{\rel}\leqslant m
  \leqslant m_{C_3}\leqslant m_{\ax}.
\end{equation}
For an axial relaxed competitor, $|q|^2$ is constant in $\phi$, so its circle mean is its
pointwise value. In particular, an axial relaxed minimizer would lie in $\mathcal A_1$ and give
equality throughout \eqref{eq:classes}.

The direct method gives minimizers in each of these classes. Indeed, the zeroth moment gives
$\|Q\|_2^2=|B|$, so a minimizing sequence is bounded in $H^1(B)$ and converges strongly in
$L^2(B)$ along a subsequence. Its squared lengths converge in $L^1(B)$. Multiplying by
$e^{-in\phi}$ and averaging therefore passes each moment to the limit in $L^1(D,\rho\dd\rho\dd
z)$. The tensor integrals also converge, and the eigenvector convention is closed, including at
ties. The symmetry and zero-mean conditions are closed in $L^2(B)$, while the trace passes to
the weak $H^1$ limit. Weak lower semicontinuity of the energy gives attainment.

The axis convention implies $\int_D c_{1,-1}\dm=0$ because the $13$ and $23$ entries of
$\int_BQ\dd x$ vanish. This global cancellation gives no pointwise constraint on either
coefficient of $h$. The higher moments in \eqref{eq:mom} hold separately on almost every circle.
Expanding $|q|^2$ gives the two relations
\begin{equation}
  \sum_{j,k}c_{j,k+n}\overline{c_{j,k}}=0,\qquad n=1,2.
\end{equation}
Cauchy--Schwarz bounds the sum of absolute values by the product of the $\ell^2$ norms of the
shifted and unshifted coefficient sequences, so both identities are well defined.

For two restricted classes, the replacement already identifies the relaxed minimum exactly,
\begin{equation}\label{eq:relaxedequalities}
  m_{\rel,C_3}=m_{C_3}=m_{\ax}=m_{\rel,h=0}=m_{h=0}.
\end{equation}
To see both inequalities in \eqref{eq:relaxedequalities}, first observe that every unit axial
map belongs to all five classes. Conversely, threefold symmetry implies $h=0$, and the zeroth
moment supplies \eqref{eq:unitcircle}. Hence Lemma~\ref{thm:fold} replaces any member of any of
the classes by a unit axial map of no greater energy. In the three pointwise-unit classes,
Lemma~\ref{thm:rigidity} also identifies every minimizer as axial about $\bm{e}_3$.

\subsection{Energy of the replacement at nonzero mean}

Suppose $q$ still satisfies \eqref{eq:unitcircle}, but allow $h$ to be nonzero. The profile
$p^\sharp$ in \eqref{eq:foldprofile} remains well defined off the axis. The modes in $h$ have
zero Cartesian frequency, so transferring their squared amplitude into the weight-one coordinate
adds $|h|^2$ to the angular cost. Taking the norm of $\bm{F}$ can save meridional energy, and
transferring modes with $|k+j|\geqslant2$ saves angular energy. Write the two savings as
\begin{equation}\label{eq:foldsavings}
  A=\sum_{\ell=\rho,z}\big(\|\partial_\ell\bm{F}\|^2-|\partial_\ell H|^2\big),
  \qquad
  S_+=\sum_{\substack{j\in\{0,1,2\},\ k\ne0\\ |k+j|\geqslant2}}
  \big((k+j)^2-1\big)|c_{j,k}|^2 .
\end{equation}
Both terms are nonnegative by \eqref{eq:foldnorm} and the restriction on the sum. To keep all
integrals finite at this stage, let $D_\delta=D\cap\{\rho>\delta\}$ and denote by $E_\delta$ the
energy over $B\cap\{\rho>\delta\}$, for $0<\delta<1$. Subtraction in \eqref{eq:parseval} and
\eqref{eq:foldnorm} gives
\begin{equation}\label{eq:balance}
  \frac{E_\delta(Q)-E_\delta(Q^\sharp)}{2\pi}
  =
  \int_{D_\delta}\left[A+\frac{S_+-|h|^2}{\rho^2}\right]\dm .
\end{equation}
For $k\ne0$ the difference in angular cost per unit of squared amplitude is $(k+j)^2-1$. The
terms with $|k+j|=1$ disappear, while the two modes in \eqref{eq:h} contribute $-|h|^2$.

The following condition ensures that the replacement has energy at most $E(Q)$ on the entire ball.
\begin{equation}\label{eq:needed}
  \int_D\frac{|h|^2}{\rho^2}\dm
  \ \leqslant\ \int_D\left(A+\frac{S_+}{\rho^2}\right)\dm .
\end{equation}
The right-hand side is bounded by the energy of $Q$, up to its normalization in
\eqref{eq:parseval}. If \eqref{eq:needed} holds, the negative term is integrable as well.
Letting $\delta\downarrow0$ in \eqref{eq:balance} gives finite energy and $E(Q^\sharp)\leqslant
E(Q)$. Boundedness then yields the extension across the axis as in Lemma~\ref{thm:fold}. For a
smooth field with $h(0,z)\ne0$ on an axial interval, the left-hand side instead contains a
divergent integral of $\mathrm{d}\rho/\rho$.

The next example locates the obstruction away from the axis, where both integrals are finite. A
fluctuation that is constant in the Cartesian frame acquires positive angular energy under
replacement.
\begin{example}[A finite-energy replacement of higher energy]
There is a smooth $Q\in\mathcal A_1$ satisfying the axis convention of
Section~\ref{subsec:relax} for which both sides of \eqref{eq:needed} are finite and
$E(Q)<E(Q^\sharp)$.
\end{example}
\begin{proof}
We first construct a smooth axial map equal to $E_0$ on a large inner ball. Take a smooth
$\chi:[0,1]\to[0,1]$ equal to zero on $[0,9/10]$ and one near $1$. For $r=|x|>0$ and $n=x/r$,
define
\begin{equation}
  P(x)=\frac{(1-\chi(r))E_0+\chi(r)g(n)}
  {|(1-\chi(r))E_0+\chi(r)g(n)|},\qquad P(0)=E_0.
\end{equation}
Since $E_0:g(n)=(3n_3^2-1)/2\geqslant-1/2$, the interpolated tensors are never opposite and the
denominator stays positive. Thus $P$ is smooth, axial, and has trace $g$. Its moving coordinates
are real. Its integral is a multiple of $E_0$ by axial symmetry, and the multiple is positive
because $P=E_0$ on a fraction $(9/10)^3>1/2$ of the ball and $|P|=1$ elsewhere.

Choose a nonzero $\eta\in C_c^\infty(D\cap\{\rho^2+z^2<(4/5)^2\})$ with $\eta\geqslant0$. In the
ball $r<9/10$ prescribe the moving profile
\begin{equation}
  q(\rho,z,\phi)=\big(\sqrt{1-\varepsilon^2\eta^2},\,0,\,
  \varepsilon\eta e^{-2i\phi}\big);
\end{equation}
and retain $P$ outside. For sufficiently small $\varepsilon>0$, the profile gives a smooth unit
field $Q$ with trace $g$. By \eqref{eq:physframe}, the perturbation is diagonal in Cartesian
coordinates. Thus $\bm{e}_3$ remains an eigenvector of the integral, and the strict gap in
absolute eigenvalue at $\varepsilon=0$ persists for small $\varepsilon$.

The entire fluctuation lies in $(j,k)=(2,-2)$. Its amplitude is $\varepsilon\eta$ and its
direction in the Hilbert space of \eqref{eq:foldprofile} is fixed. Hence $A=S_+=0$ and
$|h|^2=\varepsilon^2\eta^2$. Both maps have finite energy since the perturbation is supported
away from the axis. The identity \eqref{eq:balance} now reduces to
\begin{equation}
  E(Q)-E(Q^\sharp)
  =
  -2\pi\varepsilon^2\int_D\frac{\eta^2}{\rho^2}\dm
  <0 .
\end{equation}
\end{proof}

A single relaxed minimizer satisfying \eqref{eq:needed} would imply $m_{\ax}\leqslant m_{\rel}$
by replacement, and \eqref{eq:classes} would give $m_{\rel}=m=m_{\ax}$. For the pointwise-unit
problem, Theorem~\ref{thm:original} already provides an axis with $h=0$ for every unrestricted
minimizer. Equality $m_{\rel}=m$ for the full three-moment relaxation remains open here.

For the rigidity statement, minimal energy matters even among pointwise-unit maps with $h=0$.
\begin{remark}[Threefold symmetry of competitors]
Start from the radial extension $g(x/|x|)$ and multiply its moving $v$-coordinate by
$\exp(i\chi(\rho,z)\sin3\phi)$, where $\chi\in C_c^\infty(D;\R)$ is nonzero. This change
preserves length and trace. It also preserves finite energy, since it is smooth and supported
away from the axis and the outer boundary. The new profile has period $2\pi/3$, so the field is
threefold equivariant and $h=0$. Wherever $\chi\ne0$, its $v$-coordinate depends on $\phi$
because the original radial $v$-coordinate is nonzero for $\rho>0$. Hence the field is not axial
about $\bm{e}_3$. Lemma~\ref{thm:rigidity} uses the energy equality to exclude precisely such
angular dependence.
\end{remark}

One can also try to separate the inexpensive modes from the Fourier tail. Let $L$ be the sum of
the modes $|k|\leqslant2$ in \eqref{eq:coeff}, let $d=\|q-L\|_{L^2(\T)}$ with normalized
measure, and denote the energy of a profile from \eqref{eq:energy} by $E_{\mathrm{rot}}$. Since
$0\leqslant j\leqslant2$, we have $|k+j|\geqslant1$ throughout the tail. Parseval's identity and
norm contraction in the meridional derivatives give
\begin{equation}\label{eq:tail}
  \frac{E(Q)}{2\pi}\geqslant
  \frac{E_{\mathrm{rot}}(L)}{2\pi}+\int_D (|\dD d|^2+\rho^{-2}d^2)\dm .
\end{equation}
The difficulty is already present in $L$, which contains both coefficients of $h$. Moreover,
truncation can change the higher moments in \eqref{eq:mom}. To see the size of the change, write
$p$ for the mean of $q$ and expand $|q|^2=|L|^2+2L:(q-L)+|q-L|^2$ in the moving frame. For
$n=1,2$ the contribution of $p:(q-L)$ vanishes by the Fourier support of the tail. The $n$th
Fourier coefficient of $|L|^2$ is thus bounded in absolute value by $2d\|L-p\|_{L^2(\T)}+d^2$,
by Cauchy--Schwarz and \eqref{eq:mom}.
\subsection{The quadratic form at an axial minimizer}\label{sec:spectral}

The replacement compares each competitor with an axial map built from its own profile. A
complementary comparison fixes one axial minimizer $P$ and measures the energy of the difference
$Q-P$. We shall see that every nonzero Cartesian frequency of the difference has nonnegative
quadratic energy.

Let $P\in H^1(B;\mathbb{S}^4)$ minimize in the pointwise-unit axial class. Its energy density
$V=|\nabla P|^2\in L^1(B)$ is independent of $\phi$ by equivariance. Although $P$ was obtained
by axial minimization, it satisfies the weak harmonic map equation
\begin{equation}\label{eq:axialEL}
  -\Delta P=VP .
\end{equation}
Indeed, average an arbitrary test $\Phi\in C_c^\infty(B;\Szero)$ under $\mathcal T_\theta$ to
obtain an axial test $\overline\Phi$. Normalizing $P+t\overline\Phi$ to unit length gives an
admissible variation, whose derivative at zero is the projection of $\overline\Phi$ onto the
tangent space at $P$. The first variation gives \eqref{eq:axialEL} against $\overline\Phi$. Both
sides of the weak equation are invariant under rotation of the test, so their values on $\Phi$
equal their values on $\overline\Phi$.

For a pointwise-unit or three-moment competitor $Q$, let $W=Q-P\in H^1_0(B;\Szero)$. Pointwise
unit length would give $2P:W=-|W|^2$. The zeroth moment of the relaxed constraint still gives
the averaged identity
\begin{equation}\label{eq:unitcross}
  2\int_0^{2\pi}P:W\,\frac{\mathrm{d}\phi}{2\pi}
  =
  -\int_0^{2\pi}|W|^2\,\frac{\mathrm{d}\phi}{2\pi}.
\end{equation}
In circle integrals, tensor fields are evaluated at $(\rho\cos\phi,\rho\sin\phi,z)$ with
$(\rho,z)$ fixed. The normalized $L^2$ norm of $W$ on each circle is at most two, by the
triangle inequality and the unit mean square lengths of $P$ and $Q$. Consequently $V|W|^2$ is
integrable over $B$. The same circle bound makes the rotation average of $W$ a bounded
zero-trace test. Approximate the average in $H^1_0$ and almost everywhere by uniformly bounded
smooth tests in \eqref{eq:axialEL}. This passes to the limit because $VP\in L^1$. Rotational
invariance gives the same cross term $\int_B\nabla P:\nabla W\dd x$ as for the original $W$.
Upon expanding the energy, \eqref{eq:unitcross} and the angle independence of $V$ therefore
yield
\begin{equation}\label{eq:exact}
  E(Q)-E(P)=
  \int_B\big(|\nabla W|^2-V|W|^2\big)\dd x .
\end{equation}

To separate the angular contributions in \eqref{eq:exact}, define the form for a scalar
Cartesian Fourier coefficient $f$ of frequency $n\in\mathbb{Z}$ by
\begin{equation}\label{eq:scalarform}
  \form_n(f)=2\pi\int_D\left(|\dD f|^2+n^2\rho^{-2}|f|^2-V|f|^2\right)\dm .
\end{equation}
For a tensor coefficient we sum the form over coordinates. If $W_n$ denotes the $n$th Cartesian
coefficient of $W$, Parseval's identity gives $E(Q)-E(P)=\sum_n\form_n(W_n)$. Indeed, the
nonnegative gradient terms sum to $\|\nabla W\|_2^2$, and the potential terms sum absolutely
because the circle mean of $|W|^2$ is at most four and $V\in L^1(B)$.

In particular, for $n\ne0$ the energy controls both $\dD W_n$ and $W_n/\rho$ in the weighted
$L^2$ space on $D$. Each coefficient has zero outer trace and is bounded by two by the circle
estimate. The extension argument from Lemma~\ref{thm:fold} now gives $W_ne^{i\phi}\in H^1_0(B)$
componentwise. Thus all nonzero modes are admissible tests for the following single estimate at
frequency one.

A real amplitude inserted into the imaginary part of the weight-one coordinate has angular cost
$\rho^{-2}|f|^2$. The freedom to use this component in an axial comparison implies positivity of
the corresponding scalar form.
\begin{lemma}[Nonzero Cartesian frequencies]\label{lem:positive}
For every bounded scalar amplitude $f:D\to\C$ such that $f(\rho,z)e^{i\phi}\in H^1_0(B;\C)$, one
has $\form_1(f)\geqslant0$. Consequently,
\begin{equation}
  \form_n(f)\geqslant2\pi(n^2-1)\int_D|f|^2\rho^{-2}\dm\qquad(|n|\geqslant1).
\end{equation}
\end{lemma}
\begin{proof}
Since $\form_n$ splits over real and imaginary parts, take $f$ real. Write the moving profile of
$P$ as $(s,a+ib,v)$ with $s,a,b$ real. Adjoin a new real entry $tf$ of weight one and normalize
by $(1+t^2f^2)^{1/2}$. To return to five tensor coordinates, replace the pair $(b,tf)$ by its
Euclidean length. The resulting axial unit competitor has moving profile
\begin{equation}
  (1+t^2f^2)^{-1/2}\big(s,\ a+i\sqrt{b^2+t^2f^2},\ v\big).
\end{equation}
Both $b$ and $f$ have zero trace on the outer arc, so the trace of the competitor is $g$. Taking
the length of $(b,tf)$ after normalization decreases its meridional derivative cost and
preserves its squared weight-one amplitude. For the enlarged vector the differentiation of the
normalization uses $|P|=1$ and $P:\partial_\ell P=0$. Substitution in \eqref{eq:energy}
therefore bounds its energy, and axial minimality gives
\begin{equation}\label{eq:liftenergy}
  E(P) \leqslant
  \int_B\left[\frac{V}{1+t^2f^2}
  +\frac{t^2|\dD f|^2}{(1+t^2f^2)^2}
  +\frac{t^2 f^2}{\rho^2(1+t^2f^2)}\right]\dd x .
\end{equation}
Subtract $E(P)=\int_BV\dd x$ and divide by $t^2$. The resulting terms are dominated by
$V\|f\|_\infty^2$, $|\dD f|^2$, and $|f|^2/\rho^2$, all integrable by hypothesis. Letting
$t\to0$ in \eqref{eq:liftenergy} proves $\form_1(f)\geqslant0$. Subtracting the definitions of
$\form_n$ and $\form_1$ in \eqref{eq:scalarform} gives the stated bound.
\end{proof}

By \eqref{eq:exact}, the inequality $E(Q)\geqslant E(P)$ is now equivalent to
\begin{equation}\label{eq:spectralgap}
  -\form_0(W_0)\ \leqslant\ \sum_{n\ne0}\form_n(W_n).
\end{equation}
The Cartesian mean $W_0$ includes its component along $E_0$ as well as its transverse part. For
pointwise-unit $Q$, Theorem~\ref{thm:original} gives $E(P)=m_{\ax}=m$, hence
\eqref{eq:spectralgap}. For relaxed $Q$, Lemma~\ref{lem:positive} supplies the sign of the
individual summands on the right. To compare their sum with the zero mode one must also use the
constraints relating the coefficients.

A negative test at frequency zero shows exactly why positivity of the nonzero modes leaves a
question about admissible competitors.

\begin{lemma}[A negative direction at frequency zero]\label{lem:negative}
There exists a bounded scalar axisymmetric $f\in H^1_0(B;\R)$ for which $\form_0(f)<0$.
\end{lemma}
\begin{proof}
Argue by contradiction. If the zero-frequency form were also nonnegative, the full scalar form
would be nonnegative. Applying it to the length of a difference of rotated maps will force that
difference to have a fixed tensor direction, which the boundary values exclude.

Suppose $\form_0$ is nonnegative on bounded axisymmetric tests in $H^1_0(B;\R)$. Cartesian
Fourier expansion and Lemma~\ref{lem:positive} then give
\begin{equation}\label{eq:scalarpositive}
  \form(f)=\int_B(|\nabla f|^2-Vf^2)\dd x\geqslant0
\end{equation}
for every bounded real $f\in H^1_0(B)$. Here the potential terms are summable because $V\in L^1$
and $f$ is bounded.

Choose the rotation $R$ through $120^\circ$ about $\bm{e}_1$, and let $P_R(x)=RP(R^Tx)R^T$. Both
maps have the same energy and trace. In particular $Z=P_R-P$ and $d=|Z|$ are bounded zero-trace
fields. Summing the scalar form over the tensor coordinates of $Z$ and using $|\nabla
d|\leqslant|\nabla Z|$ and \eqref{eq:exact}, we find
\begin{equation}
  0\leqslant\form(d)
  \leqslant\form(Z)
  =0.
\end{equation}
Suppose $d$ is nonzero. For each real $\eta\in C_c^\infty(B)$ the quadratic polynomial
$t\mapsto\form(d+t\eta)$ is nonnegative and vanishes at zero. Its linear coefficient is zero, so
$-\Delta d=Vd\geqslant0$ weakly. The weak Harnack inequality for nonnegative superharmonic
functions~\cite[Theorem~8.18]{GT} bounds $d$ away from zero on compact subsets in the
essential-infimum sense. The equality $\form(d)=\form(Z)$ now forces $d^2|\nabla(Z/d)|^2=0$
almost everywhere, by the same orthogonal derivative decomposition used in
Lemma~\ref{thm:rigidity}. Thus $Z=dA$ for a fixed unit tensor $A$. Since $|P+dA|=|P|=1$, we have
$P:A=-d/2$ almost everywhere. Taking traces gives $g(n):A=0$ on $\partial B$, first almost
everywhere and then everywhere by continuity. But $g(n):A=\sqrt{3/2}\,n^TAn$, so the symmetric
matrix $A$ has identically zero quadratic form. This contradicts $|A|=1$.

It follows that $d=0$ and hence $P_R=P$. The map is equivariant about both $\bm{e}_3$ and
$R\bm{e}_3$. The two axes are nonparallel, and their infinitesimal rotations together with their
commutator span the Lie algebra of $SO(3)$. Since the stabilizer of $P$ is closed, $P$
is equivariant under all rotations. On almost every sphere, one may take an equivariant
representative by group averaging. The stabilizer of $n$ fixes precisely the line spanned by
$g(n)$ in $\Szero$, and transitivity on the sphere then gives $P(rn)=a(r)g(n)$. Unit length
imposes $|a|=1$. On compact radial intervals away from zero, $a$ belongs to one-dimensional
$H^1$, so continuity makes its sign constant. The boundary trace fixes the sign to be positive.

We can evaluate the supposedly nonnegative form explicitly for this radial hedgehog. Its density is
\begin{equation}\label{eq:hedgedensity}
  V(x)=6/|x|^2\qquad (x\in B\setminus\{0\}),
\end{equation}
since each of the two unit tangential derivatives of $g$ on the unit sphere has squared norm
three. Taking the bounded zero-trace test $f(x)=1-|x|$ gives
\begin{equation}
  \form_0(f)=
  4\pi\int_0^1\big[r^2-6(1-r)^2\big]\dd r=-20\pi/3<0.
\end{equation}
This contradicts \eqref{eq:scalarpositive}.
\end{proof}
The lemma concerns free scalar tests. For \eqref{eq:spectralgap}, the mean difference must arise
from an admissible $Q$, and its accompanying Fourier modes also contribute to the energy.

\subsection{The equation for the transverse mean}

Return to an unrestricted minimizer $Q$ and fix a comparison axis $\bm{e}_3$. Denote the energy
density of $Q$ by $U=|\nabla Q|^2$, reserving $V=|\nabla P|^2$ for the axial minimizer. To
derive the equation satisfied by $h$, first average $U$ around each circle,
\begin{equation}
  \bar U(\rho,z)=\int_0^{2\pi} U(\rho,z,\phi)\,\frac{\mathrm{d}\phi}{2\pi},
  \qquad (\rho,z)\in D .
\end{equation}
Cartesian circle averaging commutes with the Laplacian, since it is an average of domain
rotations in the weak equation \eqref{eq:QEL}. In the right-hand side $UQ$, write $U=\bar
U+(U-\bar U)$ before projecting onto $E_0^\perp$. The first contribution is $\bar U h$, whereas
the second retains the angular correlation between the density and the tensor. The trace
\eqref{eq:trace} gives
\begin{subequations}\label{eq:projectedEL}
\begin{align}
  -\Delta h&=\bar U h+C,\qquad h|_{\partial B}=0,\\
  C&=\proj_{E_0^\perp}\int_0^{2\pi}(U-\bar U)Q\,\frac{\mathrm{d}\phi}{2\pi}.
\end{align}
\end{subequations}
We extend $h$ and $C$ constantly around each circle as Cartesian tensors. Then $h\in
H^1_0(B;E_0^\perp)$, and testing \eqref{eq:projectedEL} with $h$ gives the comparison with the
potential $V$,
\begin{equation}\label{eq:hcrit}
  \form_0(h)=
  \int_B(\bar U-V)|h|^2\dd x+\int_B C:h\dd x .
\end{equation}
One natural bound on the density $U$ follows from the second variation at $Q$,
\begin{equation}\label{eq:scalarstability}
  \int_B Uf^2\dd x\leqslant2\int_B|\nabla f|^2\dd x\qquad
  (f\in H^1_0(B;\R)).
\end{equation}
For its proof, take a real smooth compactly supported $f$ and an orthonormal basis
$(A_i)_{i=1}^5$ of $\Szero$. The fields $f(A_i-(A_i:Q)Q)$ are tangent to the sphere. Summing the
nonnegative second variations on these five fields gives $4\int_B|\nabla f|^2\dd x-2\int_B
Uf^2\dd x$. Density gives \eqref{eq:scalarstability} on $H^1_0(B)$. When $C=0$, the equation for
$h$ only gives $\int_B|\nabla h|^2\dd x=\int_B\bar U|h|^2\dd x$. Since $h$ is constant around
each circle, the latter integral equals $\int_B U|h|^2\dd x$. The factor two in
\eqref{eq:scalarstability} allows this equality for a nonzero $h$.

A threefold rotation isolates the size of $h$ especially simply. Set $R=R_{2\pi/3}$,
$Q_R=\mathcal T_{2\pi/3}Q$ and $Z=Q_R-Q$. Decompose this zero-trace difference as $Z=z_0+Y$,
where $z_0$ is its Cartesian circle mean and $Y$ has zero mean. Rotation leaves the weight-zero
coordinate of the mean fixed. On the other two coordinates it acts by the multipliers $e^{2\pi
i/3}$ and $e^{4\pi i/3}$. Both are at squared distance three from $1$. Thus $z_0\in E_0^\perp$
and
\begin{equation}\label{eq:rotmean}
  |z_0|^2=3|h|^2 .
\end{equation}
The midpoint $S=(Q_R+Q)/2$ is perpendicular to $Z$ pointwise. To exploit this relation on a
circle, let the least eigenvalue of the Gram matrix of the transverse components of $S$ be
\begin{equation}
  \gamma_{\mathrm{G}}(\rho,z)=\min_{\substack{A\in E_0^\perp\\|A|=1}}
  \int_0^{2\pi}(S:A)^2\,\frac{\mathrm{d}\phi}{2\pi}.
\end{equation}
Since $S:Z=0$, we have $S:z_0=-S:Y$ pointwise. Also $|S|\leqslant1$. Using $z_0$ as a constant
transverse test in the defining minimum gives
\begin{equation}\label{eq:gram}
  \begin{aligned}
    \gamma_{\mathrm{G}}|z_0|^2
    &\leqslant\int_0^{2\pi}(S:z_0)^2\,\frac{\mathrm{d}\phi}{2\pi}
    =\int_0^{2\pi}(S:Y)^2\,\frac{\mathrm{d}\phi}{2\pi}\\
    &\leqslant\int_0^{2\pi}|Y|^2\,\frac{\mathrm{d}\phi}{2\pi}.
  \end{aligned}
\end{equation}
The four-dimensional Gram matrix is positive semidefinite. Its entries are real analytic in $D$
by interior analyticity of $Q$ and integration over the compact circle. To show that its
determinant is not identically zero, examine the boundary latitude $z=1/\sqrt5$, where
$\rho=2z$. The trace gives $S=g$, and \eqref{eq:trace} gives the four transverse components as
$(2\sqrt3/5)(\cos\phi,\sin\phi,\cos2\phi,\sin2\phi)$. Orthogonality on the circle makes the Gram
matrix $(6/25)I_4$. Boundary continuity therefore gives an interior point with nonzero
determinant. The zero set of a nontrivial real analytic function has measure zero, so
$\gamma_{\mathrm{G}}>0$ almost everywhere. In particular, if $Y=0$, \eqref{eq:gram} forces
$z_0=0$ and hence $Z=0$. Thus $Q$ is threefold equivariant, and Theorem~\ref{thm:circle} gives
axial symmetry about $\bm{e}_3$.

The preceding argument also bounds the mean difference in terms of its fluctuation, with a
constant depending on the chosen minimizer.
\begin{remark}[A bound on the zero mode]
Let $K=\|\nabla Q\|_\infty$. The energy identity \eqref{eq:rotenergy} gives $\|\nabla
Z\|_2\leqslant K\|Z\|_2$. In the difference of the equations for $Q_R$ and $Q$, the difference
of energy densities is bounded by $2K|\nabla Z|$. Applying the Dirichlet Green bound
$1/(4\pi|x-y|)$ to the resulting equation gives
\begin{equation}\label{eq:green}
  \|\Delta Z\|_2\leqslant3K^2\|Z\|_2,\qquad
  \|Z\|_\infty\leqslant\|\Delta Z\|_2/\sqrt{2\pi}
  \leqslant L\|Z\|_2,\qquad L=3K^2/\sqrt{2\pi}.
\end{equation}
Indeed, the squared Newton kernel integrates to $1/(2\pi)$ on $|x-y|<2$. To use \eqref{eq:gram}
without a uniform lower bound on $\gamma_{\mathrm{G}}$, extend $\gamma_{\mathrm{G}}$ constantly
around the circles. Its almost-everywhere positivity allows us to choose $\eta>0$ with $|\{x\in
B:\gamma_{\mathrm{G}}(x)<\eta\}|\leqslant1/(2L^2)$. On this set use $|z_0|\leqslant\|Z\|_\infty$
and \eqref{eq:green}. On its complement integrate \eqref{eq:gram} with
$\gamma_{\mathrm{G}}\geqslant\eta$. Combining the bounds and using
$\|Z\|_2^2=\|z_0\|_2^2+\|Y\|_2^2$ gives
\begin{equation}\label{eq:rotbound}
  \|z_0\|_2^2\leqslant
  \tfrac12\|Z\|_2^2+\eta^{-1}\|Y\|_2^2,\qquad
  \|Z\|_2^2\leqslant 2(1+\eta^{-1})\|Y\|_2^2 .
\end{equation}
Dropping the nonnegative Dirichlet term from $\form_0(h)$ and using
$3|h|^2=|z_0|^2\leqslant\|Z\|_\infty^2$ bounds the contribution of the potential. Since
$\int_BV\dd x=E(P)$, we obtain
\begin{equation}
  \form_0(h)\geqslant
  -E(P)\|Z\|_\infty^2/3
  \geqslant
  -\tfrac23 L^2(1+\eta^{-1})E(P)\|Y\|_2^2 .
\end{equation}
The coefficient depends on $Q$ through $L$ and $\eta$. This estimate controls the transverse
mean of a minimizer's rotation difference. In the full three-moment problem,
\eqref{eq:spectralgap} also involves the scalar part of the mean of a general admissible
difference $Q-P$.
\end{remark}

\appendix
\section{Exact verification of Proposition~\ref{prop:certificate}}\label{app:cert}
The coefficients used below are rational. The pointwise inequalities are tested in the Bernstein
basis on a simplex, and integrals are bounded by integrating polynomials exactly.
Section~\ref{subsec:pointwise} constructs $Q_*$ and proves the pointwise bounds in
part~\ref{cert:profile}. Section~\ref{subsec:integrals} evaluates the integral bounds in
parts~\ref{cert:profile} and~\ref{cert:forms}. Section~\ref{subsec:witnesses} finishes
part~\ref{cert:forms} and proves part~\ref{cert:rows}. All the test polynomials are specified
below. A symbolic computer algebra system can verify each finite inequality by expansion,
differentiation and integration of monomials over the rationals. We give the polynomials, the
coefficient order and the inequalities to be checked.
\subsection{The comparison map and its pointwise bounds}\label{subsec:pointwise}

Inverse stereographic projection from $-E_0$ identifies $\C^2$ with
$\mathbb{S}^4\setminus\{-E_0\}$. It enforces unit length for every choice of the two complex
coordinates. In these coordinates the boundary values prescribe the coefficients of
$z(x_1+ix_2)$ and $(x_1+ix_2)^2$ on the sphere. Terms divisible by $1-|x|^2$ change their
interior profiles while preserving those boundary values.

For $x=(x_1,x_2,z)\in\overline B$ write $t=x_1^2+x_2^2$,
$s=z^2$, $w=1-t-s$, and $\zeta=x_1+i x_2\in\C$.
Define three real polynomials by
\begin{equation}
  A=2+wA_0/2000,\qquad C=1+wC_0/2000,\qquad
  D_*=1+3s+wD_0/2000.
\end{equation}
The coefficients of $A_0,C_0$ in order $s^{k-i}t^i$,
$0\leqslant i\leqslant k\leqslant4$, with $k$ increasing first by rows, are displayed below.
The third polynomial is $D_0=-92-2180s-67t$. The common denominator $2000$ specifies the
coefficient grid. It plays no role in the estimates once the three polynomials are fixed.
\begin{equation}
  \begin{array}{c|rrrrr}
    k&\multicolumn{5}{c}{A_0}\\\hline
    0&-1937\\1&158&-311\\2&86&605&249\\
    3&-71&-375&-334&-101\\4&20&108&120&153&5
  \end{array}
  \quad
  \begin{array}{c|rrrrr}
    k&\multicolumn{5}{c}{C_0}\\\hline
    0&-428\\1&-202&96\\2&59&-134&-24\\
    3&-7&-7&-119&-50\\4&-2&30&110&77&14
  \end{array} .
\end{equation}
In the fixed basis \eqref{eq:fixed-basis}, group the last four real coefficients into two
complex coefficients as in \eqref{eq:physframe} and put
\begin{equation}\label{ca:trial}
  y=\left(\sqrt3\,z\zeta A/D_*,\sqrt3\,\zeta^2 C/D_*\right)\in\C^2,
  \qquad Q_*(x)=\frac{(1-|y|^2,\,2y)}{1+|y|^2}.
\end{equation}
Expanding $2000D_*$ gives $1908+3912s+25t+2180s^2+2247st+67t^2$, so $D_*$ is
positive. Formula~\eqref{ca:trial} gives a smooth unit tensor, even under
$x\mapsto-x$ and axially equivariant. Substitution of $w=0$ gives its
boundary components $((3s-1)/2,\sqrt3 z\zeta,\sqrt3\zeta^2/2)$, which
are precisely $g$.

For $i=1,2,3$ use the positive comparison functions of
Proposition~\ref{prop:certificate}\,\ref{cert:profile},
\begin{equation}\label{ca:halfwitness}
  \phi_i(x)=x_iw\,\frac{5+2s+4t-3st}{3-2t+6s+8t^2+12st+3s^2}
  \qquad (x\in B,\ x_i>0).
\end{equation}
The fraction is positive on $s,t\geqslant0,\ s+t\leqslant1$, and $x_iw$ vanishes on the
half-ball boundary. Put
\begin{equation}\label{ca:denominators}
  K=D_*^2+3stA^2+3t^2C^2,\quad k=K^2,\quad N_V=kV_* .
\end{equation}
The conformal factor in \eqref{ca:trial} and the definition of $k$ in \eqref{ca:denominators} give
\begin{equation}\label{eq:stereo-metric}
  V_* =\frac{4|\nabla y|^2}{(1+|y|^2)^2}
  =\frac{4D_*^4|\nabla y|^2}{k}.
\end{equation}
Thus $N_V$ is a nonnegative polynomial in $t,s$, and $k\geqslant
D_*^4\geqslant(1908/2000)^4>4/5$. Write $d=3-2t+6s+8t^2+12st+3s^2$ for the positive denominator
in \eqref{ca:halfwitness}. The two polynomials to be tested are
\begin{equation}\label{ca:bernstein-gradient}
  \begin{aligned}
    &23k-N_V-18t(5t-2)^2,\\
    &\frac{d^3}{x_1}\big[-4k\Delta\phi_1-5N_V\phi_1\big].
  \end{aligned}
\end{equation}
The factor $x_1$ cancels since $\phi_1=x_1\psi(t,s)$ and
$\Delta(x_1\psi)/x_1=4t\psi_{tt}+4s\psi_{ss}+8\psi_t+2\psi_s$.
In the respective degrees $24$ and $30$, all the Bernstein coefficients of
\eqref{ca:bernstein-gradient} are strictly positive. To check this by symbolic arithmetic,
replace each monomial $t^us^v$ by its product with $(t+s+w)^{d'-u-v}$, for $d'=24$ or $30$. The
coefficients of the resulting homogeneous polynomial in $t,s,w$ have the same signs as the
Bernstein coefficients. On $s,t\geqslant0,\ s+t\leqslant1$ the Bernstein basis of degree $d$
consists of the functions
\begin{equation}\label{eq:bernstein}
  \frac{d!}{i!j!l!}\,t^is^j(1-t-s)^l,\qquad i,j,l\in\mathbb{N}_0,\quad i+j+l=d .
\end{equation}
They are nonnegative and sum to $(t+s+1-t-s)^d=1$. Every value of a polynomial is therefore a
convex combination of its Bernstein coefficients. The two coefficient bounds give
$V_*\leqslant23$ and \eqref{eq:half-supersolution} for $i=1$. Rotation gives $i=2$.

The supersolution test is evaluated for a horizontal coordinate. To obtain the vertical one,
write $\psi=\phi_i/x_i$ for the function specified by \eqref{ca:halfwitness}, extended smoothly
across $x_i=0$. Then the amplitude of $\Delta(x_3\psi)$ after division by $x_3$ differs from
that of $\Delta(x_1\psi)$ after division by $x_1$ by $-4(\partial_t\psi-\partial_s\psi)$.
Differentiation gives
\begin{equation}
  \begin{aligned}
    &(3-2t+6s+8t^2+12st+3s^2)^2(\partial_t\psi-\partial_s\psi)\\
    &\quad=w\big[46-11s-24s^2-9s^3
    +t(17-6t-8s-9s^2)+24t^2(t+s)\big]\geqslant0 .
  \end{aligned}
\end{equation}
In fact the first four terms in brackets sum to at least $2$, and $t\leqslant1-s$ gives
$17-6t-8s-9s^2\geqslant 11-2s-9s^2\geqslant0$. This proves the same supersolution inequality in
the vertical direction.

\subsection{Integration of polynomial bounds}\label{subsec:integrals}
For $x\ne0$ let $\vartheta\in[0,\pi]$ be the polar angle from $\bm{e}_3$. With the convention
$(-1)!!=1$, horizontal disk integration and spherical coordinates give, respectively, for
$i,j\in\mathbb{N}_0$,
\begin{equation}\label{ca:integration}
  \frac1{|B|}\int_B t^is^j\dd x=\frac{3\,2^ii!(2j-1)!!}{(2i+2j+3)!!},
  \qquad
  \frac1{|B|}\int_B |x|^{2i}\cos^{2j}\vartheta\dd x
  =\frac3{(2i+3)(2j+1)} .
\end{equation}
The second formula separates the radial power and the polar angle.
For polynomial bounds on $k^{-1}$, choose the following real polynomial $P$ in $t,s$:
\begin{equation}\label{eq:recip-input}
  100P=105-206s-23t+215s^2-80t^2-90s^3+104t^2s+48t^3 .
\end{equation}
For an integer $n\geqslant1$, put $\varepsilon=1-kP^4$, $L_n=P^4\sum_{j=0}^{2n-1}\varepsilon^j$
and $U_n=L_n+(5/4)\varepsilon^{2n}$. The finite geometric identity and $k>4/5$ give
\begin{equation}\label{ca:reciprocal}
  k^{-1}-L_n=\varepsilon^{2n}/k,\qquad
  L_n\leqslant k^{-1}\leqslant U_n .
\end{equation}
These inequalities require no approximation hypothesis. For the energy use $N_V L_3\leqslant
V_*\leqslant N_V U_3$. For the moment use $Q_*:E_0=2D_*^2/K-1$ and bound $wD_*^2K/k$ with
$L_2,U_2$. Integrating by \eqref{ca:integration} gives \eqref{eq:profile-tests}. For
\eqref{ca:tension} the polynomial numerators are $K^4|\tau|^2$ and $K^3(\tau:E_0)$, obtained by
differentiating \eqref{ca:trial}. Applying \eqref{ca:reciprocal} and integrating the polynomial
bound by \eqref{ca:integration} gives
\begin{equation}\label{eq:weighted-integral-check}
  \begin{aligned}
    \int_B \frac{w}{42}(3|\tau|^2+4|\tau:E_0|^2)\dd x
    &\leqslant
    \frac1{42}\int_B w\big[3K^2(K^4|\tau|^2)+4(K^3\tau:E_0)^2\big]U_1^3\dd x
    \\ &<\frac1{2500^2}.
  \end{aligned}
\end{equation}
For the volume factor use $|B|=4\pi/3<88/21$, since $\pi<22/7$.

To verify \eqref{ca:rank-one}, put $a=33\alpha$, $b=a-23$ and $c=1/(b+60)$. From
\eqref{ca:trial} and \eqref{ca:denominators}, the squared length of the projection of $E_0$ onto
$Q_*(x)^\perp$ is
\begin{equation}\label{eq:normal-component}
  n(x)=1-(Q_*(x):E_0)^2=
  \frac{4D_*^2(K-D_*^2)}{k}.
\end{equation}
On the line $\R Q_*(x)$ the inverse $C_x^{-1}$ has eigenvalue $1/(a+60-V_*)\leqslant c$. On its
orthogonal complement the eigenvalue is $1/(a-V_*)$. Since $a-\xi\geqslant b$ when
$0\leqslant\xi\leqslant23$, define the quadratic polynomial $p(\xi)=1/a+\xi/a^2+\xi^2/(a^2b)$.
Then
\begin{equation}\label{eq:reciprocal-quadratic}
  \frac1{a-\xi}=\frac1a+\frac{\xi}{a^2}+\frac{\xi^2}{a^2(a-\xi)}
  \leqslant p(\xi).
\end{equation}
The polynomial is increasing on $[0,\infty)$ and $p(0)>c$. The squared length of the normal
projection is $1-n$. Combining the contributions of the two eigenspaces, then applying
\eqref{eq:normal-component} and the upper bounds in \eqref{ca:reciprocal} and
\eqref{eq:reciprocal-quadratic}, gives
\begin{equation}\label{eq:integrand-projection}
  \begin{aligned}
    E_0:C_x^{-1}E_0
    &\leqslant
    c+n\,[p(V_*)-c]\\
    &\leqslant
    c+4D_*^2(K-D_*^2)U_1[p(N_V U_1)-c] .
  \end{aligned}
\end{equation}
Multiply the last polynomial by $\alpha\ell^2/((36/7)|B|)$ and integrate by
\eqref{ca:integration}. The result is less than $19/20$, which proves \eqref{ca:rank-one}.

For \eqref{ca:schur}, take $p_0=(4+14t-s)/100$. Completing a square gives
\begin{equation}\label{eq:schur-recip}
  \frac1{\kappa-\xi}=2p_0-(\kappa-\xi)p_0^2+
  \frac{[1-(\kappa-\xi)p_0]^2}{\kappa-\xi}\qquad(\xi\leqslant23).
\end{equation}
At $\xi=V_*$ the denominator in the remainder is at least $\kappa-23$. Using
\eqref{ca:denominators}, we first clear the denominator in the squared numerator and then apply
\eqref{ca:reciprocal} to $k^{-2}$. This gives
\begin{equation}\label{eq:schur-numerator}
  [1-(\kappa-V_*)p_0]^2
  =\frac{[(1-\kappa p_0)k+p_0N_V]^2}{k^2}
  \leqslant[(1-\kappa p_0)k+p_0N_V]^2U_1^2 .
\end{equation}
For the other term use $V_*p_0^2\leqslant N_V U_1p_0^2$. Inserting these upper bounds into the
identity
\begin{equation}\label{eq:schur-integrand}
  V_*T^2+\frac{(V_*T-14w)^2}{\kappa-V_*}
  =28Tw-\kappa T^2+\frac{(\kappa T-14w)^2}{\kappa-V_*}
\end{equation}
reduces \eqref{ca:schur} to a polynomial integral. Evaluation by \eqref{ca:integration} gives
the required upper bound $24/7$.
\subsection{Test fields for coercivity and localization}\label{subsec:witnesses}
The weight-two field below supplies the last spectral test in part~\ref{cert:forms}. The four
liftings then give the lower bounds at fixed moment in part~\ref{cert:rows}.

In the complexification of $\Szero$, the following five fields have weight two:
\begin{equation}\label{ca:spinbasis}
  \begin{gathered}
    \bar\zeta^2 E_0,\qquad z\bar\zeta^3(E_1+iE'_1)/\sqrt3,\qquad
    z\bar\zeta(E_1-iE'_1)/\sqrt3,\\
    \bar\zeta^4(E_2+iE'_2)/\sqrt3,\qquad (E_2-iE'_2)/\sqrt3 .
  \end{gathered}
\end{equation}
Indeed, $\bar\zeta^m$ acquires the factor $e^{im\theta}$ under the pullback $x\mapsto
R_\theta^Tx$, while the constant tensor transforms by \eqref{eq:tensor-weights}. Multiply the
fields in \eqref{ca:spinbasis}, in order, by $wP_0,\ldots,wP_4$, and let $f$ be their sum. With
$u=1-t,\ v=1-s,\ \xi=t-s,\ h=1-2s$ and $X=t+s$, take
\begin{subequations}\label{ca:spincoeff}
\begin{align}
  P_0&=v(5u^2+\xi)+w(9w^2\xi+h^3)+2t^2u,&
  P_1&=v(9v^2w+X^3),\\
  P_2&=3v^4+5tu^2,&
  P_3&=9(wh)^2+v(h+2u),\\
  P_4&=-2(1+uv+4tw^3-2t^2s^2).
\end{align}
\end{subequations}
These real polynomials have degree at most four. Each term of $f$ is inversion-even and has zero
trace. The last term is nonzero at the origin since $P_4(0,0)=-4$. By completing the square,
\eqref{ca:temple} is equivalent to $\|(\mathcal L-b/2)f\|_2^2<(b/2)^2\|f\|_2^2$. To verify the
margin, multiply $(\mathcal L-b/2)f$ by $k$ from \eqref{ca:denominators}. Each component is
polynomial: both $kV_*$ and $kQ_*\otimes Q_*$ are polynomial. The squared norm is invariant
under axial rotations and inversion and is a polynomial in $t,s$. In its integral use the upper
bound $k^{-2}\leqslant U_2^2$ from \eqref{ca:reciprocal}, and evaluate numerator and denominator
by \eqref{ca:integration}. Exact arithmetic gives
\begin{equation}\label{eq:temple-margin}
  (b/2)^2-\frac{\|(\mathcal L-b/2)f\|_2^2}{\|f\|_2^2}>\frac25 .
\end{equation}

For \eqref{ca:oddtest}--\eqref{ca:trialrow}, write $Y_i=x_i^2$, $Y=(Y_1,Y_2,Y_3)$. For
$j=1,\ldots,4$, Table~\ref{tab:bern-controls} specifies the degree $n_j$, denominator $d_j$ and
integer coefficients $c^{(j)}_{i h l}$ of the multiplier
\begin{equation}\label{eq:four-multipliers}
  p_j(x)=\frac{1}{d_j}\sum_{i+h+l\leqslant n_j}
  c^{(j)}_{i h l}\frac{n_j!\,Y_1^iY_2^hY_3^l w^{n_j-i-h-l}}
  {i!\,h!\,l!\,(n_j-i-h-l)!},\qquad i,h,l\in\mathbb{N}_0 .
\end{equation}
Since the Bernstein basis is nonnegative and sums to one, $p_j\leqslant\max_{i,h,l} c^{(j)}_{i h
l}/d_j\leqslant30$. For $f_i=x_iw(5-3X)$, direct differentiation gives
$L_{p_j}f_i=x_i[80-84X-p_jw(5-3X)]$. Integrating \eqref{ca:oddtest} in polar coordinates with
the Cartesian monomial rule
\begin{equation}\label{eq:cart-mom}
  \frac1{|B|}\int_B Y_1^iY_2^jY_3^k\dd x
  =\frac{3(2i-1)!!(2j-1)!!(2k-1)!!}
  {(2i+2j+2k+3)!!}\qquad(i,j,k\in\mathbb{N}_0)
\end{equation}
gives a positive value in all twelve cases.

For a fixed row $j$, let $P_{j,0},\ldots,P_{j,5}\in\mathbb{Q}[Y_1,Y_2,Y_3]$ be the six
polynomials in Tables~\ref{tab:corr-1}--\ref{tab:corr-4}. The six base polynomials are
\begin{equation}\label{eq:lift-bases}
  ( (2Y_3-Y_1-Y_2)/2,\ (Y_1-Y_2)/2,\ x_1x_3,\ x_2x_3,\ x_1x_2,\ w ).
\end{equation}
For component $a=0,\ldots,5$, take $P=P_{j,a}$. Add $wP(Y)$ times the respective parity factor
$1,1,x_1x_3,x_2x_3,x_1x_2,1$ to each base. For the three factors equal to $1$, the tabulated
constant is zero. In these three components replace $P$ by $P-\int_Bw^2P\dd x/\int_Bw^2\dd x$.
Let $H_0,\ldots,H_4,T_j$ be the resulting polynomials for row $j$. In the order
$E_0,E_2,E_1,E'_1,E'_2$, take
\begin{equation}\label{ca:four-lifts}
  F_j(\mu,\nu)=(H_0+\mu T_j,\sqrt3(H_1+\nu T_j),
  \sqrt3 H_2,\sqrt3 H_3,\sqrt3 H_4).
\end{equation}
The factor $w$ preserves the boundary values of \eqref{eq:lift-bases}. Centering and parity
preserve their weighted moments, so $F_j$ has the claimed trace and moment. The integrand in
\eqref{ca:trialrow} is evaluated as a sum over tensor coordinates: the cross term $\mu \nu$
vanishes and the quadratic part is a multiple of $\mu^2+3\nu^2$. Substituting the four liftings
from \eqref{ca:four-lifts} and integrating the monomials by \eqref{eq:cart-mom} gives the four
componentwise lower bounds in each row of \eqref{ca:rows}. Every monomial
$1,\mu,\nu,\mu^2+3\nu^2$ is nonnegative in the ordered frame, so the componentwise lower bounds
give \eqref{ca:trialrow}. This completes the verification of Proposition~\ref{prop:certificate}.

\subsection{Coefficients of the moment test fields}\label{subsec:coefficients}
For the multipliers in \eqref{eq:four-multipliers}, read each row of
Table~\ref{tab:bern-controls} in increasing lexicographic order of $(i,h,l)$. Line breaks only
separate consecutive groups of entries. For the six correction polynomials the index order is
different: order the triples $(i,h,l)$ first by total degree $i+h+l$, then by $i$, then by $h$,
all increasing. Number the triples from zero. If $(i_N,h_N,l_N)$ is triple $N$ and
$a_{N,b}^{(j)}$ is the corresponding entry in column $b=0,\ldots,5$, then
\begin{equation}\label{eq:lift-table-convention}
  P_{j,b}(Y)=\frac{1}{D_j}\sum_{N=0}^{\binom{m_j+3}{3}-1}
  a_{N,b}^{(j)}Y_1^{i_N}Y_2^{h_N}Y_3^{l_N}.
\end{equation}
The degree $m_j$ and the denominator $D_j$ are given in each table caption.

\begin{table}[htbp]\centering
\caption{Integer Bernstein coefficients of the four scalar multipliers.}\label{tab:bern-controls}
{\footnotesize\setlength{\tabcolsep}{3.4pt}
\begin{tabular}{rrr|l}
$j$&$n_j$&$d_j$&$c_{i h l}^{(j)}$ in order\\\hline
1&5&1&$-2,\;6,\;6,\;4,\;7,\;6,\;21,\;0,\;16,\;5,\;6,\;30,\;6,\;10,\;6,\;30$\\
&&&$8,\;8,\;5,\;10,\;14,\;19,\;1,\;14,\;5,\;6,\;30,\;7,\;9,\;7,\;28,\;8$\\
&&&$8,\;5,\;10,\;14,\;30,\;6,\;10,\;6,\;26,\;8,\;8,\;6,\;10,\;13,\;23,\;10$\\
&&&$7,\;7,\;10,\;13,\;9,\;9,\;12,\;12$\\
\hline
2&4&10&$0,\;50,\;101,\;33,\;75,\;300,\;53,\;90,\;55,\;300,\;-53,\;131,\;209,\;124,\;31,\;269$\\
&&&$-43,\;182,\;20,\;300,\;19,\;92,\;143,\;112,\;62,\;283,\;86,\;54,\;97,\;101,\;86,\;70$\\
&&&$88,\;104,\;116$\\
\hline
3&3&1&$-2,\;-5,\;10,\;8,\;30,\;30,\;-13,\;30,\;-3,\;30,\;11,\;8,\;11,\;30,\;-11,\;20$\\
&&&$15,\;10,\;-4,\;10$\\
\hline
4&3&1&$9,\;1,\;11,\;8,\;30,\;30,\;-6,\;30,\;-13,\;30,\;12,\;8,\;9,\;30,\;-5,\;-4$\\
&&&$8,\;9,\;-3,\;10$\\
\end{tabular}}
\end{table}

\begin{table}[htbp]\centering
\caption{Numerators for the six correction polynomials in row 1 of \eqref{ca:trialrow}, with
$m_1=5$ and $D_1=100$.}\label{tab:corr-1}
{\scriptsize\setlength{\tabcolsep}{2.15pt}\renewcommand{\arraystretch}{1.05}
\begin{tabular}{r|rrrrrr@{\hspace{1.1em}}r|rrrrrr}
$N$&$0$&$1$&$2$&$3$&$4$&$5$&$N$&$0$&$1$&$2$&$3$&$4$&$5$\\\hline
0&0&0&106&110&216&0&28&-852&-654&1779&1835&1523&2559\\
1&80&1&-85&-97&-362&-65&29&4&645&-2802&-2858&-6674&-2222\\
2&-76&-110&337&337&435&267&30&-3637&1383&-72&-155&-6442&1260\\
3&-67&104&305&304&377&231&31&-1278&-100&2675&2749&2114&3634\\
4&-33&-3&109&137&677&19&32&-1132&1329&-59&-60&-2174&291\\
5&394&231&-1432&-1455&-2380&-1187&33&-858&567&1738&1794&1245&2260\\
6&-242&-235&-353&-358&-838&-228&34&-223&322&425&442&276&524\\
7&345&-209&-1297&-1309&-2084&-1046&35&25&2&-115&-132&-518&-51\\
8&-453&29&-688&-701&-1650&-471&36&-600&-302&867&872&1089&875\\
9&-214&204&-347&-352&-820&-245&37&-278&139&1745&1808&3838&1495\\
10&20&3&-235&-284&-1264&-50&38&866&948&566&612&2554&122\\
11&-1113&-520&2857&2910&4900&2473&39&562&564&-338&-337&135&-696\\
12&571&844&1588&1650&4324&1084&40&9&38&-120&-125&-164&-242\\
13&447&533&-277&-281&121&-446&41&-511&255&706&689&708&706\\
14&-994&445&2507&2526&4107&2131&42&-574&-188&3374&3473&7198&2856\\
15&1008&-137&3151&3271&8451&2231&43&2395&795&1758&1894&7625&544\\
16&1294&529&-834&-847&434&-1222&44&2182&1136&-1314&-1317&656&-2609\\
17&438&-717&1568&1606&4103&1140&45&48&136&-621&-653&-811&-1183\\
18&1247&-490&-775&-785&581&-1072&46&-350&-95&1543&1562&3239&1343\\
19&404&-491&-225&-232&251&-303&47&2165&-925&1794&1906&7539&733\\
20&-39&-3&278&325&1325&99&48&3147&90&-1897&-1895&1207&-3604\\
21&1372&663&-2634&-2671&-4097&-2430&49&131&152&-1306&-1366&-1600&-2293\\
22&-209&-792&-3026&-3146&-7458&-2320&50&629&-818&549&561&2398&299\\
23&-1366&-1491&71&38&-2016&667&51&2008&-1003&-1210&-1228&948&-2176\\
24&-215&-309&437&449&396&665&52&163&-16&-1329&-1389&-1529&-2198\\
25&1202&-559&-2230&-2221&-3167&-2028&53&490&-541&-317&-332&235&-491\\
26&-234&291&-5889&-6098&-14250&-4568&54&108&-134&-680&-715&-736&-1048\\
27&-3885&-1406&104&5&-6211&1656&55&29&-62&-140&-148&-144&-200\\
\end{tabular}}
\end{table}

\begin{table}[htbp]\centering
\caption{Numerators for the six correction polynomials in row 2 of \eqref{ca:trialrow}, with
$m_2=6$ and $D_2=1000$.}\label{tab:corr-2}
{\scriptsize\setlength{\tabcolsep}{2.15pt}\renewcommand{\arraystretch}{1.05}
\begin{tabular}{r|rrrrrr@{\hspace{1.1em}}r|rrrrrr}
$N$&$0$&$1$&$2$&$3$&$4$&$5$&$N$&$0$&$1$&$2$&$3$&$4$&$5$\\\hline
0&0&0&1167&1286&2375&0&42&-4625&896&40733&50453&165136&29367\\
1&887&28&-1193&-1424&-4247&-988&43&74619&42288&-48264&-43332&57363&-99752\\
2&-929&-1255&3587&3611&4240&2858&44&37042&29736&-84571&-84658&-82044&-126802\\
3&-704&1117&2825&2808&3003&2077&45&-1488&1002&-24926&-24343&-34228&-33714\\
4&-389&-37&1870&1969&6750&941&46&-8920&-10668&27877&33680&95808&24817\\
5&4695&2312&-12935&-13781&-20664&-10695&47&66357&-17276&-24770&-17010&106979&-68750\\
6&-2427&-2337&-4422&-4745&-8621&-2546&48&62148&16188&-115533&-114877&-98077&-175567\\
7&3441&-2047&-12200&-12955&-18753&-9442&49&-3447&1851&-49346&-48770&-69831&-66647\\
8&-4146&563&-8443&-9067&-16707&-5480&50&18980&-28352&-403&3139&51922&-12153\\
9&-1813&1628&-4042&-4346&-8071&-2813&51&44087&-17708&-67819&-66607&-45050&-104581\\
10&406&6&-3112&-3005&-10490&-1357&52&-3653&1436&-48220&-48083&-69186&-65098\\
11&-13814&-4219&22209&24945&45756&20710&53&11307&-13611&-14293&-13739&-5408&-22429\\
12&6163&11356&6940&8831&28802&1489&54&-1852&-214&-23211&-23286&-33258&-31324\\
13&4777&5625&-2764&-2394&427&-5746&55&-368&-463&-4392&-4420&-6185&-5921\\
14&-12083&3733&24884&27659&47401&21175&56&-348&-10&670&722&3330&437\\
15&10523&-275&23211&27463&71814&11889&57&4525&2331&-4507&-5298&-8965&-5820\\
16&13273&5856&-8666&-7632&1313&-15267&58&361&-3322&-6401&-8002&-27671&-4402\\
17&4643&-8630&15899&18255&42261&9864&59&-13212&-13550&7047&6557&-11080&16244\\
18&12156&-4646&-8152&-7125&2764&-12819&60&-9815&-9087&14086&14503&11781&23205\\
19&3678&-4731&-2285&-1924&1809&-3336&61&-709&-922&6976&7064&9131&10357\\
20&-1162&1&3449&3399&13323&1831&62&337&237&1180&1120&1679&1572\\
21&20196&6823&-24386&-28250&-57386&-25940&63&4397&-1802&-4183&-4942&-7330&-5525\\
22&-9536&-20157&-7270&-11023&-57581&2079&64&6762&662&-17911&-21872&-64855&-16156\\
23&-16026&-20498&20264&19342&7016&31155&65&-31974&-18587&10560&7398&-57851&34413\\
24&-2304&-3417&7421&7135&7967&10769&66&-40358&-27014&50779&51538&31897&85939\\
25&20700&-5810&-27899&-31940&-59466&-27739&67&-6071&-6357&34328&34888&44405&51549\\
26&-9251&-1687&-38788&-48231&-155665&-20361&68&2147&1073&6937&6701&10561&9377\\
27&-49702&-28124&46787&43118&-4763&77490&69&5629&1892&-10839&-13117&-35495&-11015\\
28&-8682&-7609&30583&29776&33663&41995&70&-23984&8178&78&-4728&-81470&19369\\
29&-726&15515&-30225&-35823&-95257&-21132&71&-59965&-13831&66238&65830&21918&115413\\
30&-49513&13988&31178&26396&-33580&59262&72&-16272&-10872&66535&67692&83474&100908\\
31&-12259&-2249&45786&44905&50184&60215&73&5465&1184&16967&16645&27184&23300\\
32&-16017&20206&4791&2770&-21458&13180&74&-5396&11887&-3298&-5422&-34399&1440\\
33&-7647&5359&29529&29049&31338&37486&75&-38345&15481&36685&35277&-4220&66142\\
34&-1771&3335&6907&6786&6855&8506&76&-19462&-3292&63405&64413&75461&96965\\
35&1166&14&-2231&-2314&-10270&-1403&77&7218&-612&22058&21925&36649&30766\\
36&-15052&-6402&16084&18822&37016&18985&78&-8930&11289&7144&6487&-6013&13475\\
37&5883&14715&11282&15032&65546&2918&79&-10861&5047&29650&29990&32483&45643\\
38&26935&28623&-23630&-22896&2910&-42698&80&5260&-1843&16037&16114&27278&22701\\
39&7684&9598&-22572&-22657&-23624&-33409&81&-2309&2902&5427&5445&5221&8393\\
40&-210&341&-4981&-4790&-6510&-6761&82&2018&-1055&6168&6251&10614&8850\\
41&-16243&5171&16476&19269&34977&19479&83&320&-172&978&997&1683&1420\\
\end{tabular}}
\end{table}

\begin{table}[htbp]\centering
\caption{Numerators for the six correction polynomials in row 3 of \eqref{ca:trialrow}, with
$m_3=3$ and $D_3=100$.}\label{tab:corr-3}
{\scriptsize\setlength{\tabcolsep}{2.15pt}\renewcommand{\arraystretch}{1.05}
\begin{tabular}{r|rrrrrr@{\hspace{1.1em}}r|rrrrrr}
$N$&$0$&$1$&$2$&$3$&$4$&$5$&$N$&$0$&$1$&$2$&$3$&$4$&$5$\\\hline
0&0&0&57&107&156&0&10&-1&3&-58&-76&-140&-37\\
1&39&5&-44&-127&-234&-69&11&-622&-136&27&132&193&337\\
2&-119&-130&458&521&572&375&12&-38&163&160&335&468&401\\
3&-30&59&126&91&48&55&13&130&128&94&158&186&77\\
4&16&-8&103&160&290&67&14&-92&46&-7&6&-90&13\\
5&588&216&-598&-770&-908&-707&15&-318&-377&132&342&527&662\\
6&-166&-156&-381&-531&-629&-371&16&256&54&303&438&564&340\\
7&131&-72&-91&-88&17&-97&17&-58&12&62&123&98&93\\
8&-124&272&-648&-802&-975&-677&18&220&-239&95&190&298&303\\
9&-50&16&-119&-154&-156&-120&19&32&-25&26&57&65&46\\
\end{tabular}}
\end{table}

\clearpage
\begin{table}[htbp]\centering
\caption{Numerators for the six correction polynomials in row 4 of \eqref{ca:trialrow}, with
$m_4=4$ and $D_4=100$.}\label{tab:corr-4}
{\scriptsize\setlength{\tabcolsep}{2.15pt}\renewcommand{\arraystretch}{1.05}
\begin{tabular}{r|rrrrrr@{\hspace{1.1em}}r|rrrrrr}
$N$&$0$&$1$&$2$&$3$&$4$&$5$&$N$&$0$&$1$&$2$&$3$&$4$&$5$\\\hline
0&0&0&120&201&235&0&18&129&-465&193&549&621&484\\
1&110&6&-139&-291&-376&-176&19&17&7&63&107&81&45\\
2&-173&-180&367&397&401&297&20&-54&-3&37&74&110&59\\
3&-55&82&-21&-126&-187&-83&21&228&186&-30&-113&-102&-123\\
4&-102&-10&198&344&466&221&22&112&-22&105&-53&-96&-50\\
5&705&338&-481&-678&-699&-600&23&-32&-221&171&65&23&152\\
6&-197&-194&-378&-544&-604&-309&24&-125&-128&34&-14&-31&58\\
7&51&-121&96&243&409&189&25&-17&-58&73&150&255&130\\
8&18&406&-567&-816&-869&-619&26&587&426&-132&-466&-483&-415\\
9&5&-51&-61&-48&4&-4&27&-30&-101&217&-144&-251&-44\\
10&113&6&-143&-244&-346&-174&28&-349&-172&166&40&-6&170\\
11&-899&-404&68&310&314&455&29&73&-86&23&48&157&68\\
12&-145&307&-81&238&339&280&30&331&390&-150&-551&-608&-431\\
13&329&334&82&223&277&-5&31&-252&-22&116&-84&-145&9\\
14&-42&127&-164&-295&-507&-250&32&34&-29&-30&-64&-18&-23\\
15&-864&-795&286&898&985&962&33&-14&139&-51&-203&-233&-142\\
16&628&164&1&357&474&232&34&-11&5&-17&-36&-30&-19\\
17&-101&112&33&44&-92&-36&&&&&&&\\
\end{tabular}}
\end{table}

\section{Vertex estimates for the weighted moment}\label{app:polygon}
Section~\ref{subsec:moment-local} reduces the localization estimate to inequalities at the
vertices of five polygons. We record the rational coordinates and verify the bounds used in
Figure~\ref{fig:momentchamber}. For $(\mu,\nu)$ in the ordered sector the radial estimate is
\eqref{ca:radial-exclude}, and $q_1,\ldots,q_4$ are the four rows of \eqref{ca:rows}.
First, row $3$ confines $(\mu,\nu)$ to the triangle $9\mu+14\nu\leqslant12$. Indeed, put
$u=(12-14\nu)/9$ on the sloping side. Substitution in that row and comparison of the constant,
linear and quadratic coefficients give
\begin{equation}\label{ca:roof}
  q_3(u,\nu)-23/3\ \geqslant\ 1/125-\nu/8+\nu^2/2
  =(\nu-1/8)^2/2+1/125-1/128>0\quad(\nu\geqslant0).
\end{equation}
Row $3$ increases along every ray in the nonnegative quadrant; every point beyond the side
therefore violates its energy bound.

Write $y(u)=(12-9u)/14$. The subdivision in Figure~\ref{fig:momentchamber} uses the following
vertices:
\begin{equation}\label{ca:chamber-points}
  \begin{array}{c|ccccc}
    &O&A&B_0&C&D_0\\ \hline
    (\mu,\nu)&(0,0)&(7/9,0)&(14/15,0)&(13/12,0)&(4/3,0)\\[4pt]
    &E&F_0&G&H&K\\ \hline
    (\mu,\nu)&(15/14,y(15/14))&(19/20,y(19/20))&
    (12/23,12/23)&(1/3,1/3)&(2/3,1/6)
  \end{array}
\end{equation}
The remaining vertex is $L=(21/20,1/18)$.

In counterclockwise order the five vertex lists are $OAKH$, $HKF_0G$, $AB_0LEF_0K$, $CD_0EL$,
and $B_0CL$. For each directed edge from $v_1$ to $v_2$, substitution from
\eqref{ca:chamber-points} gives $\det(v_2-v_1,v-v_1)\geqslant0$ at every vertex $v$ of the same
polygon. This proves convexity. Reading the lists also verifies the cancellation of interior
edges used in Section~\ref{sec:calproof}.

The maximum of $\mu^2+3\nu^2$ over the vertices of $OAKH$ is $(7/9)^2$, attained at $A$. For the
other four polygons, substitution of \eqref{ca:chamber-points} in the indicated function gives
\begin{equation}\label{ca:polygon-tests}
  \begin{array}{c|c|c|c}
    \text{vertices}&\text{function}&\text{minimum attained at}&\text{lower bound}\\ \hline
    H,K,F_0,G&q_4-23/3&F_0&>1/100\\
    A,B_0,L,E,F_0,K&q_2-23/3&B_0&>1/30000\\
    C,D_0,E,L&q_1-23/3&E&>1/5000\\
    B_0,C,L&1/100-(\mu-m_*)^2-3\nu^2&(L,1.025)&>1/10000
  \end{array}
\end{equation}
In the last row the six vertices are the products of $B_0,C,L$ with the endpoints of
$[1.025,1.03]$. For example, the least value in the second row is $q_2(14/15,0)-23/3=9/250000$.
This small margin explains the precision of the four decimal coefficients in \eqref{ca:rows}.

\section*{Acknowledgements}

\textsc{G.D.F.} is a member of GNAMPA--INdAM. He gratefully acknowledges partial financial
support from the GNAMPA Project CUP\_E53C25002010001, and from the University of Naples
Federico II through the FRA Project-B ``VarMoCry'' on \emph{Variational Analysis and Modeling
of Liquid Crystals}.

The work of \textsc{A.D.Z.} has been partially supported by the Basque Government through the
BERC 2022--2025 program and by the Spanish State Research Agency through BCAM Severo Ochoa
excellence accreditation Grant CEX2021-001142-S funded by MICIU/AEI/10.1039/501100011033 and
through project PID2023-146764NB-I00 funded by MICIU/AEI/10.13039/501100011033.
\textsc{A.D.Z.} was also partially supported by a grant of the Ministry of Research, Innovation
and Digitization, CNCS-UEFISCDI, project number PN-IV-P2-2.1-T-TE-2023-0219, within PNCDI IV.

\subsection*{Declarations}

\noindent\emph{AI Usage.}
The preparation of this work was partially AI-assisted. The mathematical framework and proof strategy were human-led; Claude and ChatGPT enabled us to revisit and explore ideas we had conceived in the past, which had quickly become prohibitive to carry out using just analytical methods because the computational complexity involved was too demanding. All arguments, calculations, and certificates were independently verified by the authors, who take full responsibility for the content of the manuscript.

\noindent\emph{Data Availability.}
This manuscript has no associated external data or repository. All coefficients and inequalities required for the computer-assisted step (Proposition~\ref{prop:certificate}) are recorded explicitly in Appendices~\ref{app:cert} and~\ref{app:polygon}, and can be independently verified in exact rational arithmetic using any standard computer algebra system.

\noindent\emph{Conflict of Interest.}
The authors declare that they have no conflicts of interest.

\noindent\emph{Author Contributions.}
All authors contributed equally to this work.


\begin{thebibliography}{99}
\bibitem{ABL16}
S.~Alama, L.~Bronsard, and X.~Lamy, \emph{Minimizers of the Landau--de Gennes energy around a
spherical colloid particle}, Arch. Ration. Mech. Anal. \textbf{222} (2016), 427--450.
\href{https://doi.org/10.1007/s00205-016-1005-z}{\nolinkurl{doi:10.1007/s00205-016-1005-z}}.

\bibitem{AL88}
F.~J.~Almgren, Jr., and E.~H.~Lieb, \emph{Singularities of energy minimizing maps from the ball
to the sphere: examples, counterexamples, and bounds}, Ann. of Math. (2) \textbf{128} (1988),
483--530. \href{https://doi.org/10.2307/1971434}{\nolinkurl{doi:10.2307/1971434}}.

\bibitem{Ball17}
J.~M.~Ball, \emph{Mathematics and liquid crystals}, Mol. Cryst. Liq. Cryst. \textbf{647} (2017),
no.~1, 1--27. \href{https://doi.org/10.1080/15421406.2017.1289425}{\nolinkurl{doi:10.1080/15421406.2017.1289425}}.

\bibitem{BZ11}
J.~M.~Ball and A.~Zarnescu, \emph{Orientability and energy minimization in liquid crystal
models}, Arch. Ration. Mech. Anal. \textbf{202} (2011), 493--535.
\href{https://doi.org/10.1007/s00205-011-0421-3}{\nolinkurl{doi:10.1007/s00205-011-0421-3}}.

\bibitem{BMP03}
B.~Breuer, P.~J.~McKenna, and M.~Plum, \emph{Multiple solutions for a semilinear boundary value
problem: a computational multiplicity proof}, J. Differential Equations \textbf{195} (2003),
243--269. \href{https://doi.org/10.1016/S0022-0396(03)00186-4}{\nolinkurl{doi:10.1016/S0022-0396(03)00186-4}}.

\bibitem{BCL}
H.~Brezis, J.-M.~Coron, and E.~H.~Lieb, \emph{Harmonic maps with defects}, Comm. Math. Phys.
\textbf{107} (1986), no.~4, 649--705. \href{https://doi.org/10.1007/BF01205490}{\nolinkurl{doi:10.1007/BF01205490}}.

\bibitem{dGP93}
P.-G.~de Gennes and J.~Prost, \emph{The physics of liquid crystals}, second ed., Clarendon
Press, Oxford, 1993. \href{https://doi.org/10.1093/oso/9780198520245.001.0001}{\nolinkurl{doi:10.1093/oso/9780198520245.001.0001}}.

\bibitem{DFSZ}
G.~Di Fratta, V.~V.~Slastikov, and A.~D.~Zarnescu, \emph{Sufficient conditions for the existence
of minimizing harmonic maps with axial symmetry in the small-average regime}, Nonlinear Anal.
Real World Appl. \textbf{78} (2024), 104076. \href{https://doi.org/10.1016/j.nonrwa.2024.104076}{\nolinkurl{doi:10.1016/j.nonrwa.2024.104076}}.

\bibitem{DMP1}
F.~Dipasquale, V.~Millot, and A.~Pisante, \emph{Torus-like solutions for the Landau--de Gennes
model. Part I: The Lyuksyutov regime}, Arch. Ration. Mech. Anal. \textbf{239} (2021), 599--678.
\href{https://doi.org/10.1007/s00205-020-01582-8}{\nolinkurl{doi:10.1007/s00205-020-01582-8}}.

\bibitem{DMP2}
F.~L.~Dipasquale, V.~Millot, and A.~Pisante, \emph{Torus-like solutions for the Landau--de
Gennes model. Part II: Topology of $\mathbb{S}^1$-equivariant minimizers}, J. Funct. Anal.
\textbf{286} (2024), no.~7, 110314. \href{https://doi.org/10.1016/j.jfa.2024.110314}{\nolinkurl{doi:10.1016/j.jfa.2024.110314}}.

\bibitem{Far12}
R.~T.~Farouki, \emph{The Bernstein polynomial basis: a centennial retrospective}, Comput. Aided
Geom. Design \textbf{29} (2012), 379--419. \href{https://doi.org/10.1016/j.cagd.2012.03.001}{\nolinkurl{doi:10.1016/j.cagd.2012.03.001}}.

\bibitem{GM99}
E.~C.~Gartland, Jr., and S.~Mkaddem, \emph{Instability of radial hedgehog configurations in
nematic liquid crystals under Landau--de Gennes free-energy models}, Phys. Rev. E \textbf{59}
(1999), 563--567. \href{https://doi.org/10.1103/PhysRevE.59.563}{\nolinkurl{doi:10.1103/PhysRevE.59.563}}.

\bibitem{GNN79}
B.~Gidas, W.-M.~Ni, and L.~Nirenberg, \emph{Symmetry and related properties via the maximum
principle}, Comm. Math. Phys. \textbf{68} (1979), 209--243. \href{https://doi.org/10.1007/BF01221125}{\nolinkurl{doi:10.1007/BF01221125}}.

\bibitem{GT}
D.~Gilbarg and N.~S.~Trudinger, \emph{Elliptic partial differential equations of second order},
reprint of the 1998 edition, Classics in Mathematics, Springer, Berlin, 2001.
\href{https://doi.org/10.1007/978-3-642-61798-0}{\nolinkurl{doi:10.1007/978-3-642-61798-0}}.

\bibitem{GS19}
J.~G\'omez-Serrano, \emph{Computer-assisted proofs in PDE: a survey}, SeMA J. \textbf{76}
(2019), 459--484. \href{https://doi.org/10.1007/s40324-019-00186-x}{\nolinkurl{doi:10.1007/s40324-019-00186-x}}.

\bibitem{Hal05}
T.~C.~Hales, \emph{A proof of the Kepler conjecture}, Ann. of Math. (2) \textbf{162} (2005),
1065--1185. \href{https://doi.org/10.4007/annals.2005.162.1065}{\nolinkurl{doi:10.4007/annals.2005.162.1065}}.

\bibitem{HKL86}
R.~Hardt, D.~Kinderlehrer, and F.-H.~Lin, \emph{Existence and partial regularity of static
liquid crystal configurations}, Comm. Math. Phys. \textbf{105} (1986), 547--570.
\href{https://doi.org/10.1007/BF01238933}{\nolinkurl{doi:10.1007/BF01238933}}.

\bibitem{HLP92}
R.~Hardt, F.-H.~Lin, and C.-C.~Poon, \emph{Axially symmetric harmonic maps minimizing a relaxed
energy}, Comm. Pure Appl. Math. \textbf{45} (1992), 417--459. \href{https://doi.org/10.1002/cpa.3160450404}{\nolinkurl{doi:10.1002/cpa.3160450404}}.

\bibitem{HM12}
D.~Henao and A.~Majumdar, \emph{Symmetry of uniaxial global Landau--de Gennes minimizers in the
theory of nematic liquid crystals}, SIAM J. Math. Anal. \textbf{44} (2012), 3217--3241.
\href{https://doi.org/10.1137/110856861}{\nolinkurl{doi:10.1137/110856861}}. \href{https://doi.org/10.1137/130928790}{Corrigendum}, \textbf{45}
(2013), 3872--3874.

\bibitem{HMP17}
D.~Henao, A.~Majumdar, and A.~Pisante, \emph{Uniaxial versus biaxial character of nematic
equilibria in three dimensions}, Calc. Var. Partial Differential Equations \textbf{56} (2017),
Art.~55. \href{https://doi.org/10.1007/s00526-017-1142-8}{\nolinkurl{doi:10.1007/s00526-017-1142-8}}.

\bibitem{HKW77}
S.~Hildebrandt, H.~Kaul, and K.-O.~Widman, \emph{An existence theorem for harmonic mappings of
Riemannian manifolds}, Acta Math. \textbf{138} (1977), 1--16. \href{https://doi.org/10.1007/BF02392311}{\nolinkurl{doi:10.1007/BF02392311}}.

\bibitem{INSZ15}
R.~Ignat, L.~Nguyen, V.~Slastikov, and A.~Zarnescu, \emph{Stability of the melting hedgehog in
the Landau--de Gennes theory of nematic liquid crystals}, Arch. Ration. Mech. Anal. \textbf{215}
(2015), no.~2, 633--673. \href{https://doi.org/10.1007/s00205-014-0791-4}{\nolinkurl{doi:10.1007/s00205-014-0791-4}}.

\bibitem{INSZ20}
R.~Ignat, L.~Nguyen, V.~Slastikov, and A.~Zarnescu, \emph{On the uniqueness of minimisers of
Ginzburg--Landau functionals}, Ann. Sci. \'Ec. Norm. Sup\'er. (4) \textbf{53} (2020), 589--613.
\href{https://doi.org/10.24033/asens.2429}{\nolinkurl{doi:10.24033/asens.2429}}.

\bibitem{JK79}
W.~J\"ager and H.~Kaul, \emph{Uniqueness and stability of harmonic maps and their Jacobi
fields}, Manuscripta Math. \textbf{28} (1979), 269--291. \href{https://doi.org/10.1007/BF01647975}{\nolinkurl{doi:10.1007/BF01647975}}.

\bibitem{Lam13}
X.~Lamy, \emph{Some properties of the nematic radial hedgehog in the Landau--de Gennes theory},
J. Math. Anal. Appl. \textbf{397} (2013), 586--594. \href{https://doi.org/10.1016/j.jmaa.2012.08.011}{\nolinkurl{doi:10.1016/j.jmaa.2012.08.011}}.

\bibitem{Lan82}
O.~E.~Lanford III, \emph{A computer-assisted proof of the Feigenbaum conjectures}, Bull. Amer.
Math. Soc. (N.S.) \textbf{6} (1982), 427--434. \href{https://doi.org/10.1090/S0273-0979-1982-15008-X}{\nolinkurl{doi:10.1090/S0273-0979-1982-15008-X}}.

\bibitem{Lop96}
O.~Lopes, \emph{Radial and nonradial minimizers for some radially symmetric functionals},
Electron.~J. Differential Equations \textbf{1996} (1996), no.~3, 1--14.
\href{https://ejde.math.txstate.edu/Volumes/1996/03/Lopes.pdf}{Journal archive}.

\bibitem{Lyu78}
I.~F.~Lyuksyutov, \emph{Topological instability of singularities at small distances in
nematics}, Sov. Phys. JETP \textbf{48} (1978), no.~1, 178--179.
\href{https://www.jetp.ras.ru/cgi-bin/e/index/e/48/1/p178?a=list}{Journal record}.

\bibitem{Maj12}
A.~Majumdar, \emph{The radial-hedgehog solution in Landau--de Gennes' theory for nematic liquid
crystals}, European J. Appl. Math. \textbf{23} (2012), 61--97. \href{https://doi.org/10.1017/S0956792511000295}{\nolinkurl{doi:10.1017/S0956792511000295}}.

\bibitem{MZ10}
A.~Majumdar and A.~Zarnescu, \emph{Landau--de Gennes theory of nematic liquid crystals: the
Oseen--Frank limit and beyond}, Arch. Ration. Mech. Anal. \textbf{196} (2010), no.~1, 227--280.
\href{https://doi.org/10.1007/s00205-009-0249-2}{\nolinkurl{doi:10.1007/s00205-009-0249-2}}.

\bibitem{MP10}
V.~Millot and A.~Pisante, \emph{Symmetry of local minimizers for the three-dimensional
Ginzburg--Landau functional}, J. Eur. Math. Soc. \textbf{12} (2010), 1069--1096.
\href{https://doi.org/10.4171/JEMS/223}{\nolinkurl{doi:10.4171/JEMS/223}}.

\bibitem{Mir96}
P.~Mironescu, \emph{Les minimiseurs locaux pour l'\'equation de Ginzburg--Landau sont \`a
sym\'etrie radiale}, C.~R. Acad. Sci. Paris S\'er. I Math. \textbf{323} (1996), 593--598.
\href{https://www.persee.fr/doc/cras_0764-4442_1996_num_323_6_25372}{Journal archive}.

\bibitem{MG00}
S.~Mkaddem and E.~C.~Gartland, Jr., \emph{Fine structure of defects in radial nematic droplets},
Phys. Rev. E \textbf{62} (2000), no.~5, 6694--6705. \href{https://doi.org/10.1103/PhysRevE.62.6694}{\nolinkurl{doi:10.1103/PhysRevE.62.6694}}.

\bibitem{Morrey}
C.~B.~Morrey, Jr., \emph{Multiple integrals in the calculus of variations}, Grundlehren der
mathematischen Wissenschaften, vol.~130, Springer, Berlin, 1966.
\href{https://doi.org/10.1007/978-3-540-69952-1}{Electronic reprint}.

\bibitem{MN14}
N.~J.~Mottram and C.~J.~P.~Newton, \emph{Introduction to $Q$-tensor theory}, preprint,
\href{https://arxiv.org/abs/1409.3542}{arXiv:1409.3542} (2014).

\bibitem{NPW19}
M.~T.~Nakao, M.~Plum, and Y.~Watanabe, \emph{Numerical verification methods and
computer-assisted proofs for partial differential equations}, Springer Series in Computational
Mathematics, vol.~53, Springer, Singapore, 2019. \href{https://doi.org/10.1007/978-981-13-7669-6}{\nolinkurl{doi:10.1007/978-981-13-7669-6}}.

\bibitem{Pal79}
R.~S.~Palais, \emph{The principle of symmetric criticality}, Comm. Math. Phys. \textbf{69}
(1979), 19--30. \href{https://doi.org/10.1007/BF01941322}{\nolinkurl{doi:10.1007/BF01941322}}.

\bibitem{PT89}
E.~Penzenstadler and H.-R.~Trebin, \emph{Fine structure of point defects and soliton decay in
nematic liquid crystals}, J. Phys. France \textbf{50} (1989), 1027--1040.
\href{https://doi.org/10.1051/jphys:019890050090102700}{\nolinkurl{doi:10.1051/jphys:019890050090102700}}.

\bibitem{Plum01}
M.~Plum, \emph{Computer-assisted enclosure methods for elliptic differential equations}, Linear
Algebra Appl. \textbf{324} (2001), 147--187. \href{https://doi.org/10.1016/S0024-3795(00)00273-1}{\nolinkurl{doi:10.1016/S0024-3795(00)00273-1}}.

\bibitem{Pol28}
G.~P\'olya, \emph{\"Uber positive Darstellung von Polynomen}, Vierteljahrsschr. Naturforsch.
Ges. Z\"urich \textbf{73} (1928), 141--145.
\href{https://ngzh.ch/wp-content/uploads/2024/07/73_4.pdf}{Journal archive}.

\bibitem{PR01}
V.~Powers and B.~Reznick, \emph{A new bound for P\'olya's theorem with applications to
polynomials positive on polyhedra}, J. Pure Appl. Algebra \textbf{164} (2001), 221--229.
\href{https://doi.org/10.1016/S0022-4049(00)00155-9}{\nolinkurl{doi:10.1016/S0022-4049(00)00155-9}}.

\bibitem{Rump10}
S.~M.~Rump, \emph{Verification methods: rigorous results using floating-point arithmetic}, Acta
Numer. \textbf{19} (2010), 287--449. \href{https://doi.org/10.1017/S096249291000005X}{\nolinkurl{doi:10.1017/S096249291000005X}}.

\bibitem{SU82}
R.~Schoen and K.~Uhlenbeck, \emph{A regularity theory for harmonic maps}, J. Differential Geom.
\textbf{17} (1982), 307--335. \href{https://doi.org/10.4310/jdg/1214436923}{\nolinkurl{doi:10.4310/jdg/1214436923}}.
\href{https://doi.org/10.4310/jdg/1214437667}{Correction}, \textbf{18} (1983), 329.

\bibitem{SU83}
R.~Schoen and K.~Uhlenbeck, \emph{Boundary regularity and the Dirichlet problem for harmonic
maps}, J. Differential Geom. \textbf{18} (1983), 253--268. \href{https://doi.org/10.4310/jdg/1214437663}{\nolinkurl{doi:10.4310/jdg/1214437663}}.

\bibitem{SU84}
R.~Schoen and K.~Uhlenbeck, \emph{Regularity of minimizing harmonic maps into the sphere},
Invent. Math. \textbf{78} (1984), 89--100. \href{https://doi.org/10.1007/BF01388715}{\nolinkurl{doi:10.1007/BF01388715}}.

\bibitem{SS87}
N.~Schopohl and T.~J.~Sluckin, \emph{Defect core structure in nematic liquid crystals}, Phys.
Rev. Lett. \textbf{59} (1987), 2582--2584. \href{https://doi.org/10.1103/PhysRevLett.59.2582}{\nolinkurl{doi:10.1103/PhysRevLett.59.2582}}.
\href{https://doi.org/10.1103/PhysRevLett.60.755.2}{Erratum}, \textbf{60} (1988), 755.

\bibitem{SKH95}
A.~Sonnet, A.~Kilian, and S.~Hess, \emph{Alignment tensor versus director: description of
defects in nematic liquid crystals}, Phys. Rev. E \textbf{52} (1995), 718--722.
\href{https://doi.org/10.1103/PhysRevE.52.718}{\nolinkurl{doi:10.1103/PhysRevE.52.718}}.

\bibitem{Talenti}
G.~Talenti, \emph{Best constant in Sobolev inequality}, Ann. Mat. Pura Appl. (4) \textbf{110}
(1976), 353--372. \href{https://doi.org/10.1007/BF02418013}{\nolinkurl{doi:10.1007/BF02418013}}.

\bibitem{Tuc99}
W.~Tucker, \emph{The Lorenz attractor exists}, C.~R. Acad. Sci. Paris S\'er. I Math.
\textbf{328} (1999), 1197--1202. \href{https://doi.org/10.1016/S0764-4442(99)80439-X}{\nolinkurl{doi:10.1016/S0764-4442(99)80439-X}}.
\end{thebibliography}
\end{document}